\documentclass[11pt,reqno]{amsart}

\usepackage[a4paper,margin=1in]{geometry}
\usepackage{amsmath,amssymb,amsthm,mathtools,bm}
\usepackage{graphicx,booktabs,array}
\usepackage{subcaption}
\usepackage{enumitem}
\usepackage[colorlinks=true,linkcolor=blue,citecolor=blue,urlcolor=blue]{hyperref}
\usepackage[nameinlink,noabbrev]{cleveref}
\usepackage{microtype}
\usepackage{algorithm}
\usepackage{algpseudocode}
\usepackage{float}
\graphicspath{{figures/}}
\numberwithin{equation}{section}

\newtheorem{theorem}{Theorem}[section]
\newtheorem{proposition}[theorem]{Proposition}
\newtheorem{lemma}[theorem]{Lemma}

\newtheorem{assumption}[theorem]{Assumption}
\newtheorem{remark}[theorem]{Remark}
\newtheorem{example}[theorem]{Example}

\newcommand{\R}{\mathbb R}
\newcommand{\E}{\mathbb E}

\newcommand{\eps}{\varepsilon}
\newcommand{\dd}{\,\mathrm d}

\newcommand{\norm}[1]{\left\lVert #1\right\rVert}
\newcommand{\abs}[1]{\left\lvert #1\right\rvert}

\newcommand{\BH}{B^{\scriptscriptstyle H}}

\newcommand{\Xe}{x^\varepsilon}

\newcommand{\bbar}{\bar b}

\allowdisplaybreaks[3] 

\title[Numerical approximation of slow-fast SDEs driven by fBm and sBm]{Numerical approximation of slow-fast SDEs driven by fractional Brownian motion and standard Brownian motion}
\author{Jie He}
\address{Department of Mathematics, Jiangsu Second Normal University, Nanjing 210013, China}
\email{jiehe2023@jssnu.edu.cn}

\author{Wei Mao}
\address{Department of Mathematics, Jiangsu Second Normal University, Nanjing 210013, China}
\email{mwzy365@126.com}

\author{Xiaobin Sun}
\address{School of Mathematics and Statistics/RIMS, Jiangsu Normal University, Xuzhou, 221116, China}
\email{xbsun@jsnu.edu.cn}

\author{Yingchao Xie}
\address{School of Mathematics and Statistics/RIMS, Jiangsu Normal University, Xuzhou, 221116, China}
\email{ycxie@jsnu.edu.cn}


\begin{document}

\begin{abstract}
This paper aims to study the numerical approximation for a class of slow-fast stochastic differential equations driven by mixed noises, in which the slow component is driven by multiplicative fractional Brownian motion with Hurst parameter $H>1/2$, while the fast component is driven by standard Brownian motion. Inspired by the heterogeneous multiscale method employed in \cite{ELV2005}, we first establish a strong averaging principle with an explicit optimal convergence rate $1/2$. To the best of our knowledge, this is the first result establishing the optimal convergence rate in this setting. 
We then construct a numerical scheme by combining a macro-solver modified Euler--Maruyama scheme for the averaged equation with micro-solver that approximates the exact averaged drift. Finally, we establish the strong convergence of the numerical solution to the exact solution with an explicit rate. 
This rate depends explicitly on the scale parameter $\varepsilon$, the Hurst parameter $H$, the macro-time  step size $\Delta_1$ and micro-time step size $\Delta_2$, and the number $M$ of micro time steps. Two  examples are taken to verify the theoretical results.
\end{abstract}

\maketitle

\tableofcontents

\section{Introduction}

\subsection{Background and motivation}\label{subsec1.1}
In this paper, we are concerned with the following slow-fast stochastic differential equations (SDEs):
\begin{equation}\label{eq:system}
\left\{
\begin{aligned}
 \dd x^\eps(t)
 &=b(x^\eps(t),y^\eps(t))\dd t
   +\sigma(x^\eps(t))\dd B^{\scriptscriptstyle H}(t),
 &&x^\eps(0)=x_0\in\R^{n_1},\\
 \dd y^\eps(t)
 &=\frac{1}{\eps}f(x^\eps(t),y^\eps(t))\dd t
   +\frac{1}{\sqrt{\eps}}g(x^\eps(t),y^\eps(t))\dd W(t),
 &&y^\eps(0)=y_0\in\R^{n_2},
\end{aligned}
\right.
\end{equation}
where  coefficients
$$
\begin{aligned}
& b: \mathbb{R}^{n_1} \times \mathbb{R}^{n_2} \rightarrow \mathbb{R}^{n_1}, \quad \sigma: \mathbb{R}^{n_1} \rightarrow \mathbb{R}^{n_1 \times d_1}, \\
& f: \mathbb{R}^{n_1} \times \mathbb{R}^{n_2} \rightarrow \mathbb{R}^{n_2}, \quad g: \mathbb{R}^{n_1} \times \mathbb{R}^{n_2} \rightarrow \mathbb{R}^{n_2 \times d_2}
\end{aligned}
$$
are measurable functions, $\{B^{\scriptscriptstyle H}(t)\}_{t\geq 0}$ and $\{W(t)\}_{t\geq 0}$ are $d_1$-dimensional fractional Brownian motion (fBm) with Hurst parameter $H\in (1/2,1)$ and $d_2$-dimensional standard Brownian motion respectively.  The parameter \(\varepsilon>0\)
represents the ratio of natural time scales between \(x^{\varepsilon}(t)\) and \(y^{\varepsilon}(t)\). Note that the two widely separated time scales cause \(y^{\varepsilon}(t)\) to evolve rapidly, whereas
\(x^{\varepsilon}(t)\) evolves slowly as \(\varepsilon \ll 1\), thus 
 \(x^{\varepsilon}(t)\) and \(y^{\varepsilon}(t)\) are called the slow component and fast component, respectively. Multiscale models are common in practice, which arise from physics\,\cite{weinan2011principles}, finance\,\cite{fouque2000derivatives}, biology\,\cite{harvey2011multiple} and climate dynamics\,\cite{hummel2023reduction}, etc. Taking climate dynamics as an example,
if temporal memory is ignored in climate modeling and a diffusion model is used directly, predictions may be severely inconsistent with observational data.
The introduction of fBm enables climate dynamics with two time scales to exhibit genuine long-memory and non-Markovian behavior, and these behaviors are not only the main features distinguishing SDEs with fBm from SDEs, but also the fundamental reason for the increased difficulty in their theoretical analysis and numerical computation.

\begin{figure}[htbp]
  \centering
  \makebox[\textwidth][c]{%
    \includegraphics[width=1.15\textwidth]{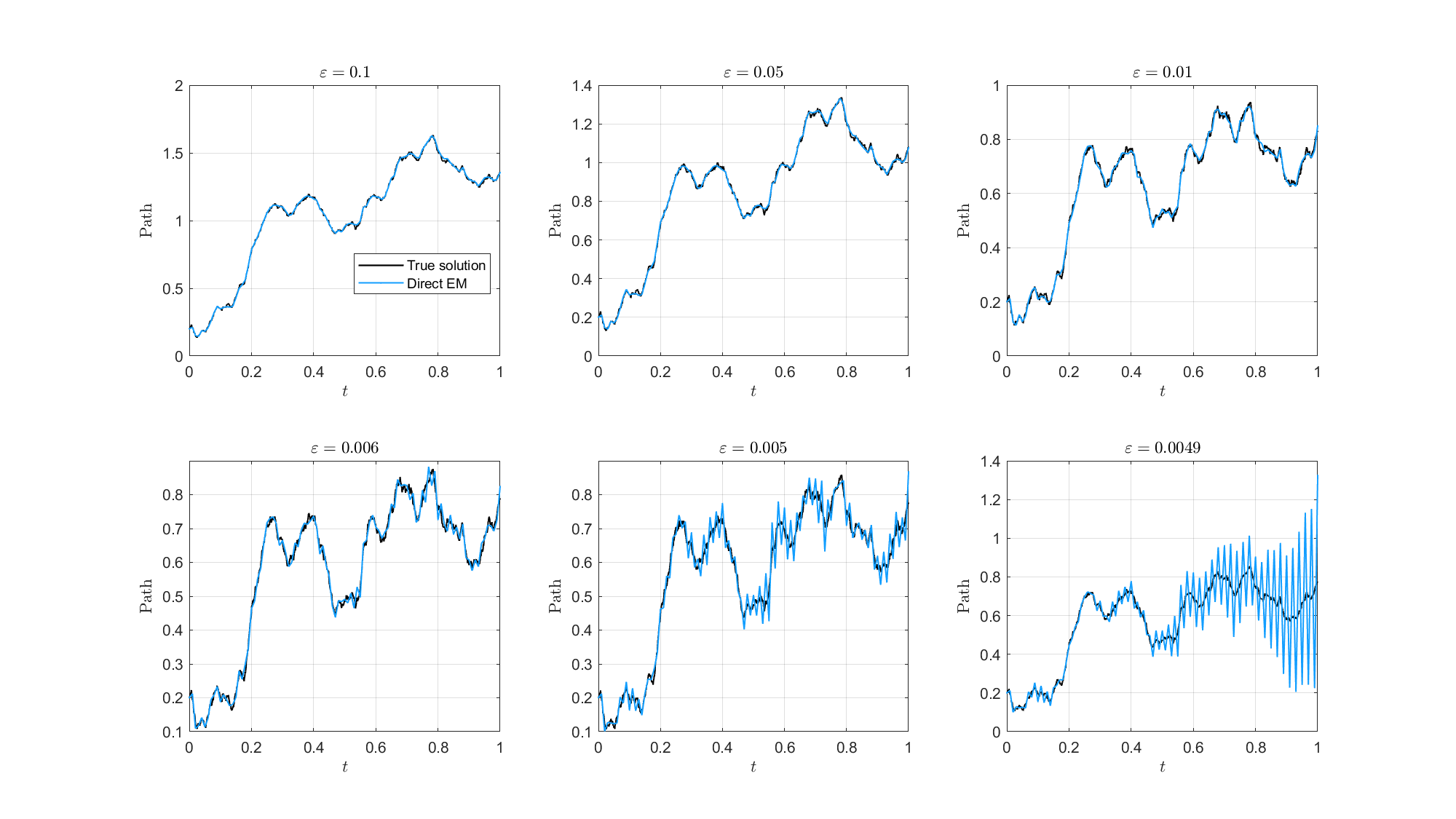}
  }
  \caption{Comparison between true solutions of
  \eqref{eq:prototype} and its direct EM scheme of
  \eqref{eq:Euler} with a fixed step size as
  $\varepsilon\downarrow0$.}
  \label{fig:direct-em-failure}
\end{figure}

Numerical approximation of SDEs is a very active research area. It provides practical schemes, such as Euler–Maruyama (EM) and Milstein, to simulate sample paths of the solution. See e.g. \cite{Higham2001,HighamMaoStuart2002,kloeden1992numerical}. 
 Therefore, the main purpose of this paper is to construct an effective numerical scheme to approximate the slow component $x^{\varepsilon}$ of \eqref{eq:system}.
Now, let us begin with a simple example on $\mathbb{R}$:
\begin{equation}\label{eq:prototype}
\begin{cases}
 \dd x^\varepsilon(t)=y^\varepsilon(t)\dd t+\sigma \dd B^{\scriptscriptstyle H}(t), & x^\varepsilon(0)=x_0\in \mathbb{R},\\
 \dd y^\varepsilon(t)=-\dfrac{\lambda}{\varepsilon}y^\varepsilon(t)\dd t
 +\dfrac{\nu}{\sqrt{\varepsilon}}\dd W(t),
 &y^\varepsilon(0)=y_0\in\mathbb{R}.
\end{cases}
\end{equation}
Obviously, $y^{\varepsilon}$ is an Ornstein–Uhlenbeck (OU) process, which has an explicit solution:
\begin{equation*}
y^\varepsilon(t)=e^{-\lambda t/\varepsilon}y_0
+\frac{\nu}{\sqrt{\varepsilon}}
 \int_0^t e^{-\lambda(t-s)/\varepsilon}\dd W(s).
\end{equation*}
Consequently, stochastic Fubini's theorem implies that $x^{\varepsilon}_t$ has the following explicit form:
\begin{align}
x^\varepsilon(t)
={}&x_0+\sigma B^{\scriptscriptstyle H}(t)+\int_0^ty^\varepsilon(s)\dd s \notag\\
={}&x_0+\sigma B^{\scriptscriptstyle H}(t)+
\frac{\varepsilon}{\lambda}\bigl(1-e^{-\lambda t/\varepsilon}\bigr)y_0
+\frac{\nu\sqrt{\varepsilon}}{\lambda}
 \int_0^t\bigl(1-e^{-\lambda(t-s)/\varepsilon}\bigr)\dd W(s).
\label{eq:X-explicit}
\end{align}
Regarding $\varepsilon>0$ as a fixed parameter, we can apply the direct Euler scheme to the pair $(x^{\varepsilon},y^{\varepsilon})$ on $[0,T]$, that is, set
$X_0^\varepsilon=x_0$, $Y_0^\varepsilon=y_0$, and for
$n=0,1,\dots,T/\Delta-1$, 
\begin{equation}\label{eq:Euler}
\begin{cases}
 X_{n+1}^\varepsilon
  =X_n^\varepsilon+\Delta\,Y_n^\varepsilon
   +\sigma\Delta B^{\scriptscriptstyle H}_n,
   &X_0^\varepsilon=x_0,\\[3mm]
    Y_{n+1}^\varepsilon
  =Y_n^\varepsilon-\dfrac{\lambda \Delta}{\varepsilon}Y_n^\varepsilon
   +\dfrac{\nu}{\sqrt{\varepsilon}}\,\Delta W_n,
   &Y_0^\varepsilon=y_0,
\end{cases}
\end{equation}
where $\Delta W_n:=W((n+1)\Delta)-W(n\Delta)$ and $\Delta B^{\scriptscriptstyle H}_n
   :=B^{\scriptscriptstyle H}((n+1)\Delta)-B^{\scriptscriptstyle H}(n\Delta)$.
In this numerical experiment (see Figure~\ref{fig:direct-em-failure}), 
we take $H=0.75$, $T=1$, $x_0=0.2$, $y_0=2$,
$\lambda=1$, $\nu=2$, $\sigma=1$, $\Delta=10^{-2}$, and
$\{\varepsilon_j\}_{j=1}^{6}=\{0.1,0.05,0.01,0.006,0.005,0.0049\}$.
When $\varepsilon=0.1$, the Euler numerical solution and the analytical solution are seen to almost coincide; whereas when
$\varepsilon=0.005$, the two solutions deviate significantly, and the Euler numerical solution even blows up. In other words, when the explicit EM method is used to directly discretize the slow fast stochastic system (1.2), the two solutions stay close only when the step size $\Delta$ is of the same order as $\varepsilon$; otherwise, a bifurcation situation occurs. Consequently,
the direct EM scheme fails for sufficiently small $\varepsilon$, and thus suitable numerical schemes are
required to approximate the exact solution $x^\varepsilon(t)$.

\subsection{HMM framework}\label{subsec1.2}
It is worth noting that E et al. \cite{ELV2005} proposed the heterogeneous multiscale method (HMM) for multiscale slow-fast stochastic systems, which achieves an accurate approximation of the slow component through a macro integrator and short-time microscopic simulations.
In the past two decades, many scholars have applied this method to the numerical analysis for slow-fast SDEs and stochastic partial differential equations (SPDEs). For more details, see, e.g., \cite{B2013,BR2022,cui2025explicit,givon2006strong,Liu2010,SYZ2026}. Now, we give the main framework:

\noindent\textbf{Step 1: Averaging principle.}  Firstly, we need to establish the averaging principle for system \eqref{eq:system}, that is, 
as $\varepsilon \to 0$, the slow component $x^\varepsilon(t)$ converges strongly to  $\bar x(t)$, i.e., for any $T>0$, $q\geq 1$ and $\rho\in (0,1/2)$, 
\begin{equation}\label{eq:strong-averaging}
\E\|x^\eps-\bar x\|_{\rho,T}^{q}\leq C_{q,T}\varepsilon^{q/2},
\end{equation}
where $\|\cdot\|_{\rho,T}$ is defined in  Section~\ref{part2}, and $\bar x(t)$ is the unique solution of the following averaged equation:
\begin{equation}\label{eq:averaged-equation}
 \dd \bar x(t)=\bar b(\bar x(t))\,\dd t+\sigma(\bar x(t))\,\dd B^{\scriptscriptstyle H}(t),
 \qquad \bar x(0)=x_0,
\end{equation}
where $\bar{b}$ is the averaged drift coefficient, which is defined as follows:
\begin{equation*}
 \bar b(x):=\int_{\mathbb R^{n_2}}b(x,y)\,\mu^x(\dd y).
\end{equation*}
Here $\mu^x$ is the unique invariant measure of the corresponding frozen equation:
\begin{equation*}
 \dd y^{x}(t)=f(x,y^{x}(t))\,\dd t+g(x,y^{x}(t))\,\dd W(t).
\end{equation*}

\noindent\textbf{Step 2: Numerical approximation of the averaged equation.} The invariant measure $\mu^x$ is usually implicit, so the averaged coefficient $\bar{b}$ is unknown. Therefore, we replace $\bar{b}$ with an estimator $\hat {b}_{\Delta_2,M}$, see its detailed definition in \eqref{hat b}. The remainder is divided into macro and micro solvers, respectively.
\begin{itemize}
\item Macro solver: Using the modified EM scheme to the averaged equation:
That is, for any $n\in\mathbb{N}$,
 \begin{equation}\label{Discrete EM}
    X_{n+1}=X_n+\hat  b_{\Delta_2,M}(X_n) \Delta_1+\sigma\left(X_n\right) \Delta B_n^{\scriptscriptstyle H},\quad X_{0}=x_0,
    \end{equation}
	where $\Delta_1$ is the macro time step size and $\Delta B_n^{\scriptscriptstyle H}=B^{\scriptscriptstyle H}({(n+1) \Delta_1})-B^{\scriptscriptstyle H}({n \Delta_1})$.

\item Micro solver: At each macro time interval $[n\Delta_1,(n+1)\Delta_1)$, we construct  EM scheme to the frozen equation \eqref{eq:frozen-fast} for fixed \(x = X_{n}\). That is, for any $m\in\mathbb{N}$,
    \begin{equation*}
    Y_{m+1}^{X_n,y_0}=Y_m^{X_n,y_0}+f(X_n, Y_m^{X_n,y_0}) \Delta_2+g(X_n, Y_m^{X_n,y_0}) \Delta W_{m}^{n},\quad Y^{X_n,y_0}_0=y_0,
    \end{equation*}
where $\Delta_2$ is the micro time step size and $\left\{W^n\right\}_{n \geq 0}$ is a mutually independent Brownian motion sequence and also independent of $B^{\scriptscriptstyle H}$, and $\Delta W_{m}^n=W^n\left((m+1) \Delta_2\right)-W^n\left(m \Delta_2\right)$. Then, we construct
\begin{align}\label{hat b}
\hat {b}_{\Delta_2,M}(X_n):= \frac{1}{M}\sum_{m=0}^{M-1} b\left(X_n, Y_{m}^{X_n,y_0}\right)
\end{align}
to approximate  $\bar{b}(X_n)$ as $\Delta_2\to 0$ and $M\Delta_2\to \infty$, where \(M\) is the total number of micro time steps.
\end{itemize}
Under suitable conditions, for any $T>0$ , $q\geq 1$ and $\rho\in (0,1/2)$, we obtain an estimate for $\mathbb{E}\|x^\varepsilon-X\|^{q}_{\rho,T}$ with an explicit convergence rate, see Theorem~\ref{numericalth1} below.


\subsection{Contributions}
As stated in subsections \ref{subsec1.1} and \ref{subsec1.2}, the main contribution of this paper is to obtain efficient numerical approximation of stochastic system \eqref{eq:system}, another independent contribution of this paper is to establish strong averaging principle \eqref{eq:strong-averaging} with the optimal convergence rate $1/2$.
In fact, as discussed in \textbf{Step 1} of the HMM framework, the strong averaging principle \eqref{eq:strong-averaging} is found to play an important role in the final numerical approximation.
In recent years, averaging principles for slow-fast stochastic systems driven by fBm have been extensively studied; see, e.g.\cite{hairer2020averaging,Li2025a,Li2025,pei2021averaging, PeiInahamaXu2023,  shen2023stochastic}.
Note that the above references only discuss the convergence of the slow process to the solution of the averaged equation, but the explicit order of convergence is not provided. In the non-fully-coupled case, where $f$ and $g$ do not depend on the slow component and a small noise is added to the slow component, an explicit strong convergence rate of order $1/2$ was established in \cite{bourguin2021}. However, the techniques used there do not seem to be applicable to our model. To the best of our knowledge, the optimal strong convergence rate of the averaging principle has not been obtained for full-coupled slow-fast systems driven by multiplicative fractional Brownian motion and standard Brownian motion. 

Recently, the technique of the Poisson equation has been widely used to study optimal strong and weak convergence rates, see e.g. \cite{B2020,CDGOS2022,PS2008,RSX2021,SXX2022,SX2023} and references therein for related topics. 
The main idea is to replace the key term
\[
\int_0^t\bigl[b(x^{\varepsilon}(s),y^{\varepsilon}(s))-\bar{b}(x^{\varepsilon}(s))\bigr]\,\dd s
\]
by
\[
\int_0^t-\mathcal{L}^{x^{\varepsilon}(s)}
\Phi\bigl(x^{\varepsilon}(s),\cdot\bigr)(y^{\varepsilon}(s))\,\dd s
\]
through solving the following Poisson equation:
\begin{equation*}
\mathcal{L}^{x}\Phi(x,\cdot)(y)=-\bigl[b(x,y)-\bar{b}(x)\bigr],
\end{equation*}
where \(\mathcal{L}^{x}\) denotes the generator of the frozen equation \eqref{eq:frozen-fast} with the slow component frozen at $x$. Then, applying It\^{o}'s formula to
\(\Phi\bigl(x^{\varepsilon}(t),y^{\varepsilon}(t)\bigr)\) yields the above mentioned term.
However, it is well known that $x^{\varepsilon}$ is not a semimartingale in our setting, due to the appearance of the integral $\int^t_0 \sigma(x^{\varepsilon}(s))\,\dd B^{\scriptscriptstyle H}(s)$, which is regarded as a pathwise Riemann-Stieltjes integral. Therefore, we can not use the It\^{o}'s formula to $\Phi(x^{\varepsilon}(t),y^{\varepsilon}(t))$ directly. In order to overcome this difficulty, we employ a technique combining the Khasminskii discretization approach with the Poisson equation. More precisely, we divide $[0,T]$ into several small intervals $[k\delta, (k+1)\delta)$ of length $\delta$, and then apply It\^{o}'s formula to $\Phi(x^{\varepsilon}(k\delta),y^{\varepsilon}(t))$ on each time interval $[k\delta,(k+1)\delta)$. This method effectively avoids applying It\^{o}'s formula directly to the solution $x^{\varepsilon}$.

Another difficulty in our setting is that the Gronwall inequality is not available for the difference between $x^{\varepsilon}$ and $\bar{x}$, due to the multiplicative fBm. Following \cite{HuLiuNualart2016}, we can regard the difference $x^{\varepsilon}-\bar{x}$ as the solution of a linear Young equation. This technique is also an important step for achieving the optimal convergence rate in the study of the averaging principle and numerical approximation.



\vspace{0.2cm}
The rest of this paper is organized as follows. In Section~\ref{part2}, we introduce some notations and assumptions and then we state the main theorems. We give some a priori estimates of the solution in Section~\ref{part3}. The Poisson equation is introduced in Section~\ref{part4}. Section~\ref{part5} is devoted to proving the strong convergence
rate of the averaging  principle by using the techniques of time discretization and Poisson equation. Section~\ref{part6}  presents the multiscale numerical scheme and prove the strong convergence result. Section~\ref{part7} is devoted to numerical experiments. Throughout this paper, we use $C$ and $C_{T}$ to represent constants whose values may vary from line to line, and we use $C_{q,T}$ to emphasize that the constant depends on $q,T$.

\section{Assumptions and main results}\label{part2}

\subsection{Notations and assumptions}
We consider an underlying probability space $(	\Omega, \mathcal{F}, \mathbb{P})$, where $\Omega$ is the Banach space of continuous functions vanishing at 0 equipped with the supremum norm, $\mathcal{F}$ is the Borel $\sigma$-algebra and $\mathbb{P}$ is the unique probability measure on $\Omega$ such that the canonical process $\{B ^{\scriptscriptstyle H}_{t} \}_{t \in[0, T]}$ is a $d_1$-dimensional fBm with Hurst parameter $H\in (1/2,1)$, which is a zero mean Gaussian process with covariance $$R_{H}\left(t,s\right)=\E\left[B^{\scriptscriptstyle H}_{t}B^{\scriptscriptstyle H}_{s}\right]=\frac{1}{2}\left(t^{\scriptscriptstyle 2\scriptscriptstyle H}+s^{\scriptscriptstyle 2\scriptscriptstyle H}-|t-s|^{\scriptscriptstyle 2\scriptscriptstyle H}\right), \quad\forall t, s\geq 0,
 $$ 
 and $\{W(t)\}_{t\geq 0}$ is $d_2$-dimensional standard Brownian motion, which is independent of $B^{\scriptscriptstyle H}$. Let $\mathcal{F}_t$ denote the $\sigma$-ﬁeld generated by $\{B^{\scriptscriptstyle H}_s,W_s, s\in [0,t]\}$ and the $\mathbb{P}$-null sets.  
 

Let $\mathbb{N}=\{0,1,2,\cdots\}$ and $\mathbb{N}_{+}=\{1,2,\cdots\}$. Let $|\cdot|$ be the Euclidean norm, $\langle\cdot, \cdot\rangle$ be the Euclidean inner product.  Let $\|\cdot\|$ be the matrix norm or the operator norm if there is no confusion, and $A^{\top}$ is the transposition of a matrix $A$. For a function $\varphi(x)$ defined on $\R^{n_1}$ or
a function
$\varphi(x, y)$ defined on $\R^{n_1} \times \R^{n_2}$,
the notation $\nabla^i\varphi(x)$ denotes the $i$-th order derivative of $\varphi(x)$,
and the notation $\partial^i_x \partial^j_y\phi(x,y)$ denotes the $i$-th and the $j$-th partial derivatives of $\phi(x,y)$ with respect to $x$ and $y$ respectively. For $l_1,l_2\in\mathbb{N}_{+}$, 
let $C^{1}_b(\R^{n_1},\R^{l_1\times l_2})$ be the set of functions $\varphi: \R^{n_1}\to \R^{l_1\times l_2}$ such that $1$-th order derivative $\nabla \varphi$ is bounded; let $C^{1,1}_b(\R^{n_1}\times\R^{n_2},\R^{l_1\times l_2})$ (resp. $C^{1,1}_p(\R^{n_1}\times\R^{n_2},\R^{l_1\times l_2})$) be the set of functions $\varphi: \R^{n_1}\times\R^{n_2}\to \R^{l_1\times l_2}$ such that $\sup_{(x,y)\in\R^{n_1}\times\R^{n_2}}\left[\|\partial_x\varphi(x,y)\|+\|\partial_y\varphi(x,y)\|\right]<\infty$
($\text{resp.}\quad \|\partial_x\varphi(x,y)\|+\|\partial_y\varphi(x,y)\|\leq C(1+|x|^k+|y|^k),\quad \text{for some }~k\geq 0)$.

Refer to \cite{NualartRascanu2002}. For $0<\alpha<1/2$, denote by $W_0^{\alpha,\infty}([0,T];\R^{n_1})$ the space of measurable functions $u:[0,T]\to\R^{n_1}$ such that
\begin{equation*}
 \norm{u}_{\alpha,\infty,T}
 :=\sup_{0\le t\le T}\left(
  \abs{u(t)}+\int_0^t\frac{\abs{u(t)-u(s)}}{(t-s)^{1+\alpha}}\dd s
 \right)<\infty.
\end{equation*}
For $0<\gamma\leq 1$, let $C^{\gamma}([0,T];\R^{n_1})$ be space of $\gamma$-H\"{o}lder continuous functions $u:[0,T]\to \R^{n_1}$ equipped with the norm
\begin{equation*}
\norm{u}_{\gamma,T}:=\norm{u}_{\infty;[0,T]}+ [u]_{\gamma;[0,T]}:=\sup_{0\leq t\le T}\abs{u(t)}+\sup_{0\le s<t\le T}\frac{\abs{u(t)-u(s)}}{(t-s)^\gamma}.
\end{equation*}
It is easy to check that for any $0<\delta<\alpha$,
$$
C^{\alpha+\delta}([0,T];\R^{n_1})\subset W_0^{\alpha,\infty}([0,T];\R^{n_1})\subset C^{\alpha-\delta}([0,T];\R^{n_1}).
$$


\begin{assumption}\label{assp1}
Suppose that the coefficients $b \in C_b^{1,1}(\mathbb{R}^{n_{1}}\times\R^{n_2}; \mathbb{R}^{n_{1}}) \text{ and } \sigma \in C_b^1(\mathbb{R}^{n_{1}}; \mathbb{R}^{n_{1}\times d_{1}})$. Moreover, $\sigma$ is bounded and there exist $C>0$ and $\eta\in (2(1-H),1]$ such that for any $x_1,x_2\in\R^{n_1}$,
$$\|\nabla \sigma(x_1)-\nabla\sigma (x_2)\|\leq C|x_1-x_2|^{\eta}.$$
\end{assumption}

\begin{assumption}\label{assp2}
Suppose that the coefficients $f \in C_b^{1,1}(\mathbb{R}^{n_{1}}\times\R^{n_2}; \mathbb{R}^{n_{2}}) \text{ and } g \in C_b^{1,1}(\mathbb{R}^{n_{1}}\times\R^{n_2}; \mathbb{R}^{n_{2}\times d_{2}})$. Moreover,
there are positive constants $C,\beta_1,\beta_2,\beta_3$ such that
$\forall x\in\mathbb{R}^{n_1},y,y_1,y_2,\xi\in\mathbb{R}^{n_2}$, it follows
\begin{align}
&\langle y_1-y_2, f(x,y_1)-f(x,y_2)\rangle+\frac{1}{2}\|g(x,y_1)-g(x,y_2)\|^{2}\leq -\beta_1|y_1-y_2|^2,\label{app:eq:p-difference-dissipation}\\
& |f(x,0)|\leq C,\quad \beta_2|\xi|^2 \leq \langle gg^*(x,y)\xi,\xi\rangle \leq \beta_3|\xi|^2.\label{Nongden}
\end{align}
\end{assumption}

\begin{remark}\label{remark3}
Under Assumption \ref{assp2}, we can easily obtain that $g$ is bounded, that is,
$$
\sup_{x\in\R^{n_1},y\in\R^{n_2}}\|g(x,y)\|\leq C,
$$
and there exists $C>0$ such that for any
$x\in\mathbb{R}^{n_1},y\in\mathbb{R}^{n_2}$, 
\begin{align*}
\langle y, f(x,y)\rangle&\leq \langle y, f(x,y)-f(x,0)\rangle+|y||f(x,0)|\\
&\leq -\beta_1|y|^2+C|y|\leq -\frac{\beta_1}{2}|y|^2+C.
\end{align*}
\end{remark}

\begin{remark}
According to \cite[Theorem 2.2]{GuerraNualart2008}, under the Assumptions \ref{assp1} and \ref{assp2}, if $1-H<\alpha<\eta/2$ and  for any initial value $x_0\in\R^{n_1}$ and $y_0\in\R^{n_2}$, then \eqref{eq:system} admits a unique strong solution, that is, there exists a $n_1+n_2$-dimensional $\mathcal{F}_t$-adapted stochastic process $(x^\eps(t),y^\eps(t))_{t\leq T}$ such that almost surely the
trajectories $(x^\eps,y^\eps)$ belong to $W_0^{\alpha,\infty}([0,T];\R^{n_1}\times\R^{n_2})$ and 
\begin{equation*}
\left\{
\begin{aligned}
x^\eps(t)&=x_0+\int^t_0 b(x^\eps(s),y^\eps(s))\dd s
   +\int^t_0\sigma(x^\eps(s))\dd B^{\scriptscriptstyle H}(s),\\
  y^\eps(t)
 &=y_0+\frac{1}{\eps}\int^t_0f(x^\eps(s),y^\eps(s))\dd s
   +\frac{1}{\sqrt{\eps}}\int^t_0 g(x^\eps(s),y^\eps(s))\dd W(s).
\end{aligned}
\right.
\end{equation*}
Here integrals with respect to $B^{\scriptscriptstyle H}$ are interpreted as Riemann-Stieltjes integrals, see e.g. \cite{Zahle1998}. More precisely, for $0\leq a<b\leq T$,
let $$h_{a+}(s)=h(s)-h(a+),\qquad
B_{b-}^{\scriptscriptstyle H}(s)=B^{\scriptscriptstyle H}(s)-B^{\scriptscriptstyle H}(b).$$
Whenever the fractional derivatives below are well defined, we set
\begin{equation*}
\begin{aligned}
\int_a^b h(s)\dd B^{\scriptscriptstyle H}(s)=(-1)^\alpha\int_a^bD_{a+}^{\alpha}h_{a+}(s)
D_{b-}^{1-\alpha}B_{b-}^{\scriptscriptstyle H}(s)\dd s+h(a+)(B^{\scriptscriptstyle H}(b)-B^{\scriptscriptstyle H}(a)).
\end{aligned}
\end{equation*}
Where the corresponding left and right-sided Weyl fractional derivatives are given by
\begin{equation*}
\begin{aligned}
D_{a+}^{\alpha}h(t)&:=\frac{1}{\Gamma(1-\alpha)}\left(\frac{h(t)}{(t-a)^\alpha}+\alpha\int_a^t\frac{h(t)-h(s)}{(t-s)^{1+\alpha}}\dd s\right),
\\
D_{b-}^{\alpha}h(t)&:=\frac{(-1)^\alpha}{\Gamma(1-\alpha)}\left(\frac{h(t)}{(b-t)^\alpha}+\alpha\int_t^b\frac{h(t)-h(s)}{(s-t)^{1+\alpha}}\dd s
\right).
\end{aligned}
\end{equation*}
Here $\Gamma(\alpha) = \int_0^\infty r^{\alpha-1}e^{-r}\dd r$  is the Euler Gamma function. For further details about fractional integral and derivative, we refer the reader to \cite{biagini2008,mishura2008,samko1993}.
\end{remark}

\subsection{Main results}
Now, we are in a position to present our main results. Firstly, we present the strong averaging principle result:
\begin{theorem}\label{averageth}
Suppose Assumptions \ref{assp1} and \ref{assp2} hold, then for any initial value $(x_0,y_0)\in \R^{n_1}\times \R^{n_2}$, $T>0$ , $q\geq 1$ and $\rho\in (0,1/2)$, there exists $C_{q,T,\rho,x_0,y_0}>0$ such that 
\begin{equation}
\E\|x^\eps-\bar x\|_{\rho,T}^{q}\leq C_{q,T,\rho,x_0,y_0}\varepsilon^{q/2},\quad \forall \varepsilon\in (0,1],
\end{equation}
where $\bar{x}$ is the unique solution of the corresponding averaged equation \eqref{eq:averaged-equation}. 
\end{theorem}

\begin{remark}
In comparison with the result of \cite{PeiInahamaXu2023}, we obtain here the convergence rate $1/2$, which is optimal, see a specific example in \cite[Section 4.1]{L2010}. Meanwhile, we allow the coefficient $b$ to be unbounded.
\end{remark}


Recall the discrete EM scheme $\{X_n\}_{n\in\mathbb{N}}$ in \eqref{Discrete EM}, we denote the  continuous version EM scheme as follows:
\begin{equation*}
 X(t)=x_0+\int_0^t\hat b_{\Delta_2,M}\bigl(X_{[s/\Delta_1]}\bigr)\dd s+\int_0^t
 \sigma\bigl(X_{[s/\Delta_1]}\bigr)\dd B^{\scriptscriptstyle H}(s),
\end{equation*}
where $[s/ \Delta_1]$ is the integer part of $s/ \Delta_1$. 
Now, we are in a position to present our numerical approximation result:
\begin{theorem}\label{numericalth}
Suppose Assumptions \ref{assp1} and \ref{assp2} hold. Then for any initial value $(x_0,y_0)\in \R^{n_1}\times \R^{n_2}$, $T>0$, $q\geq 1$ and $\rho\in (1/2,H)$, there exists $C_{q,T,\rho,x_0,y_0}>0$ and $\Delta^{\ast}_2\in (0,1]$  such that for any $\Delta_1\in (0,1],\Delta_2\in (0,\Delta^{\ast}_2]$, $M\in\mathbb{N}_{+}$ with $M\Delta_2\geq 1$, we have
\begin{equation*}
\E \|X-\bar x\|^{q}_{\rho,T} \leq C_{q,T,\rho,x_0,y_0}\left(\Delta_{1}^{2H-1}+\Delta_{2}^{1/2}+\frac{1}{(M\Delta_2)^{1/2}}\right)^q.
\end{equation*}
\end{theorem}

Note that $C^{\rho_1}([0,T];\R^{n_1})\subset C^{\rho_2}([0,T];\R^{n_1})$ for any $0<\rho_2<\rho_1\leq 1$, thus as a consequence of Theorems \ref{averageth} and \ref{numericalth}, we finally obtain the following approximation:
\begin{theorem}\label{numericalth1}
Suppose Assumptions \ref{assp1} and \ref{assp2} hold. Then for any initial value $(x_0,y_0)\in \R^{n_1}\times \R^{n_2}$, $T>0$ and $q\geq 1$ and $\rho\in (0,1/2)$, there exist $C_{q,T,\rho,x_0,y_0}>0$ and $\Delta^{\ast}_2\in (0,1]$  such that for any $\Delta_1\in (0,1],\Delta_2\in (0,\Delta^{\ast}_2]$, $M\in\mathbb{N}_{+}$ with $M\Delta_2\geq 1$, we have
\begin{equation*}
\E\|X-x^{\varepsilon}\|^{q}_{\rho,T}\leq C_{q,T,\rho,x_0,y_0}\left(
\varepsilon^{1/2}+\Delta_{1}^{2H-1}+\Delta_{2}^{1/2}+\frac{1}{(M\Delta_2)^{1/2}}\right)^q.
\end{equation*}
Especially, it holds that
\begin{equation*}
\E\left(\sup_{t\in [0,T]}|X(t)-x^{\varepsilon}(t)|^{q}\right)\leq C_{q,T,x_0,y_0}\left(
\varepsilon^{1/2}+\Delta_{1}^{2H-1}+\Delta_{2}^{1/2}+\frac{1}{(M\Delta_2)^{1/2}}\right)^q.
\end{equation*}
\end{theorem}


\section{Some a priori estimates of the solution}\label{part3}

In this section, we establish some a priori estimates for the solution $(x^{\varepsilon},y^{\varepsilon})$.


\begin{lemma}\label{xepsbound}
Suppose Assumptions \ref{assp1} and Assumption \ref{assp2} hold. Then for any initial value $(x_0,y_0)\in \R^{n_1}\times \R^{n_2}$, $q\geq1$, $\alpha \in (0,1/2)$ and $T>0$, we have
\begin{equation}\label{app:eq:X-moment}
\sup_{\varepsilon>0}\E\norm{x^\eps}_{\alpha,\infty,T}^{q}\leq C_{q,\alpha,T,x_0,y_0}, \quad \sup_{\varepsilon>0}\sup_{t\geq 0}\E|y^\eps(t)|^{q}\leq C_{q,y_0}. 
\end{equation}
\end{lemma}

\begin{proof}
It is sufficient to prove \eqref{app:eq:X-moment} holds for any $\alpha\in (1-H,1/2)$, then note that, for any $\alpha_1>\alpha_2$, $W_0^{\alpha_1,\infty}([0,T];\R^{n_1})\subset W_0^{\alpha_2,\infty}([0,T];\R^{n_1}) $, we can easily obtain that \eqref{app:eq:X-moment} holds for any $\alpha\in (0,1/2)$. 

For $\alpha\in (1-H,1/2)$. We define 
$$
\Lambda_\alpha(B^{\scriptscriptstyle H}):=\frac{\|B^{\scriptscriptstyle H}\|^{1-\alpha,\infty}_T}{\Gamma(1-\alpha)\Gamma(\alpha)},
$$
where
$$\|g\|^{1-\alpha,\infty}_T:=\sup_{0\le s<t\le T}\bigg(\frac{|g(t)-g(s)|}{(t-s)^{1-\alpha}}+\int_s^t\frac{|g(u)-g(s)|}{(u-s)^{2-\alpha}}\dd u\bigg).$$
Then according to \cite[Lemma 7.5]{NualartRascanu2002}, $\Lambda_\alpha(B^{\scriptscriptstyle H})$
has finite moments of all orders,  that is for any $q>0$, it follows
\begin{align}
\mathbb{E}|\Lambda_\alpha(B^{\scriptscriptstyle H})|^q\leq C_q.\label{BoundB}
\end{align}
Furthermore, by the classical Fernique’s
theorem, for any $0 <\beta< 2$ and $\kappa>0$, we have
\begin{align}
\mathbb{E}|e^{\kappa\Lambda^{\beta}_\alpha(B^{\scriptscriptstyle H})}|<\infty,\label{ExponentialBoundB}
\end{align}
see e.g. \cite[Remark 3.2]{HuLiuNualart2016}.

Put $\Lambda:=1\vee\Lambda_\alpha(B^{\scriptscriptstyle H})$.  For $\lambda\ge1$ and $t\in[0,T]$.
Define
$$\|u\|_{\lambda,t}:=\sup_{0\le s\le t}e^{-\lambda s}|u(s)|,\qquad
\|u\|_{1,\lambda,t}:=\sup_{0\le s\le t}e^{-\lambda s}\int_0^s\frac{|u(s)-u(r)|}{(s-r)^{1+\alpha}}\,\mathrm dr.$$
By Assumption~\ref{assp1}, \cite[Lemma 4.1]{PeiInahamaXu2023} and H\"older's inequality, for every $\lambda\ge1$,
\begin{align}
\|x^\varepsilon\|_{\lambda,t}
&\le |x_0|+C\sup_{0\le s\le t}e^{-\lambda s}\int_0^s\bigl(1+|x^\varepsilon(r)|+|y^\varepsilon(r)|\bigr)\,\mathrm dr
\notag\\[-1mm]
&\quad+C\Lambda\sup_{0\le s\le t}e^{-\lambda s}\left[\int_0^s\frac{\|\sigma(x^\varepsilon(r))\|}{r^\alpha}\,\mathrm dr+\int_0^s\int_0^r
 \frac{\|\sigma(x^\varepsilon(r))-\sigma(x^\varepsilon(u))\|}{(r-u)^{1+\alpha}}\,\mathrm du\,\mathrm dr\right]
\notag\\
&\le |x_0|+C\lambda^{-1}+C\lambda^{-1}\|x^\varepsilon\|_{\lambda,t}+C\lambda^{-1/2}\left(\int_0^T|y^\varepsilon(r)|^2\,\mathrm dr\right)^{1/2}+C\Lambda\left(1+\lambda^{-1}\|x^\varepsilon\|_{1,\lambda,t}\right)
\notag\\
&\le K\Lambda\left[1+|x_0|+\lambda^{-1/2}
 \left(\int_0^T|y^\varepsilon(r)|^2\,\mathrm dr\right)^{1/2}+\lambda^{-1}\|x^\varepsilon\|_{\lambda,t}+\lambda^{-1}\|x^\varepsilon\|_{1,\lambda,t}\right],
\label{eq:path-sup-complete}
\end{align}
where $K\ge1$ is a deterministic constant independent of $\varepsilon$, and we used
$$\int_0^\infty e^{-\lambda r}\,\mathrm dr=\lambda^{-1},
\qquad
\left(\int_0^\infty e^{-2\lambda r}\,\mathrm dr\right)^{1/2}=(2\lambda)^{-1/2},$$
and the definition of $\|x^\varepsilon\|_{1,\lambda,t}$ in the last term.

Next, by Fubini's theorem, Assumption~\ref{assp1}, \cite[Lemma 4.1]{PeiInahamaXu2023}, and H\"older's inequality, we obtain
\begin{align}
\|x^\varepsilon\|_{1,\lambda,t}
&\le C\sup_{0\le s\le t}e^{-\lambda s}\int_0^s(s-u)^{-\alpha}\bigl(1+|x^\varepsilon(u)|+|y^\varepsilon(u)|\bigr)\,\mathrm du
\notag\\[-1mm]
&\quad+C\Lambda\sup_{0\le s\le t}e^{-\lambda s}\left[\int_0^s(s-u)^{-2\alpha}\|\sigma(x^\varepsilon(u))\|\,\mathrm du
\right.
\notag\\[-1mm]
&\hspace{48mm}\left.+\int_0^s\int_0^u\frac{(s-v)^{-\alpha}\|\sigma(x^\varepsilon(u))-\sigma(x^\varepsilon(v))\|}{(u-v)^{1+\alpha}}\,\mathrm dv\,\mathrm du\right]
\notag\\
&\le C\lambda^{\alpha-1}\bigl(1+\|x^\varepsilon\|_{\lambda,t}\bigr)+C\lambda^{\alpha-1/2}\left(\int_0^T|y^\varepsilon(u)|^2\,\mathrm du\right)^{1/2}
\notag\\[-1mm]
&\quad+C\Lambda\sup_{0\le s\le t}e^{-\lambda s}\left[\int_0^s(s-u)^{-2\alpha}\,\mathrm du+\int_0^s(s-u)^{-\alpha}\left(\int_0^u
 \frac{|x^\varepsilon(u)-x^\varepsilon(v)|}{(u-v)^{1+\alpha}}\,\mathrm dv\right)\mathrm du\right]
\notag\\
&\le C\lambda^{\alpha-1}\bigl(1+\|x^\varepsilon\|_{\lambda,t}\bigr)+C\lambda^{\alpha-1/2}\left(\int_0^T|y^\varepsilon(u)|^2\,\mathrm du\right)^{1/2}
\notag\\[-1mm]
&\quad+C\Lambda\left(\lambda^{2\alpha-1}+\lambda^{\alpha-1}\|x^\varepsilon\|_{1,\lambda,t}
 \right)
\notag\\
&\le K\Lambda\left(1+\lambda^{\alpha-1/2}\left(\int_0^T|y^\varepsilon(u)|^2\,\mathrm du\right)^{1/2}
 +\lambda^{\alpha-1}\|x^\varepsilon\|_{\lambda,t}+\lambda^{\alpha-1}\|x^\varepsilon\|_{1,\lambda,t}\right).
\label{eq:path-seminorm-complete}
\end{align}

Choose $\lambda=(4K\Lambda)^{1/(1-\alpha)}$. Then $K\Lambda\lambda^{\alpha-1}=1/4$, and, because
$\lambda\ge1$ and $\alpha<1/2$,
$\lambda^{-1}\le\lambda^{\alpha-1}$,
$\lambda^{-1/2}\le1$, and $\lambda^{\alpha-1/2}\le1$.
Combining \eqref{eq:path-sup-complete} and \eqref{eq:path-seminorm-complete} therefore gives
\begin{align*}
\|x^\varepsilon\|_{\lambda,T}
+\|x^\varepsilon\|_{1,\lambda,T}
&\le 2K\Lambda\left(
1+|x_0|+\left(\int_0^T|y^\varepsilon(r)|^2\,\mathrm dr\right)^{1/2}
\right)
+\frac12\left(
\|x^\varepsilon\|_{\lambda,T}
+\|x^\varepsilon\|_{1,\lambda,T}\right),
\end{align*}
which yields
\begin{align*}
\|x^\varepsilon\|_{\lambda,T}
+\|x^\varepsilon\|_{1,\lambda,T}&\le4K\Lambda\left(
1+|x_0|+\left(\int_0^T|y^\varepsilon(r)|^2\,\mathrm dr\right)^{1/2}
\right).
\end{align*}
Thus, it follows
\begin{align}
\|x^\varepsilon\|_{\alpha,\infty,T}
&\le e^{\lambda T}\left(\|x^\varepsilon\|_{\lambda,T}+\|x^\varepsilon\|_{1,\lambda,T}\right)
\nonumber\\
&\le  C\Lambda\exp\left(C\Lambda^{1/(1-\alpha)}\right)
\left(1+|x_0|+\left(\int_0^T|y^\varepsilon(r)|^2\,\mathrm dr\right)^{1/2}\right).
\label{eq:path-final-complete}
\end{align}

By It\^o's formula, Remark~\ref{remark3} and Young's inequality, we have for any $q\geq 4$,
\begin{align}
\frac{\mathrm d}{\mathrm dt}\mathbb E|y^\varepsilon(t)|^{q}
&=\frac{q}{\varepsilon}\mathbb E\left[|y^\varepsilon(t)|^{q-2}
\langle y^\varepsilon(t),f(x^\varepsilon(t),y^\varepsilon(t))\rangle\right]
\notag\\[-1mm]
&\quad+\frac{q}{2\varepsilon}\mathbb E\left[|y^\varepsilon(t)|^{q-2}\|g(x^\varepsilon(t),y^\varepsilon(t))\|^2\right]
\notag\\[-1mm]
&\quad+\frac{q(q-2)}{2\varepsilon}\mathbb E\left[|y^\varepsilon(t)|^{q-4}|g^{\top}(x^\varepsilon(t),y^\varepsilon(t))y^\varepsilon(t)|^2\right]
\notag\\
&\le-\frac{q\beta_1}{2\varepsilon}\mathbb E|y^\varepsilon(t)|^{q}+\frac{C_q}{\varepsilon}\mathbb E|y^\varepsilon(t)|^{q-2}
\le-\frac{q\beta_1}{4\varepsilon}\mathbb E|y^\varepsilon(t)|^{q}+\frac{C_q}{\varepsilon}.
\notag
\end{align}
Therefore,
\begin{align*}
\mathbb E|y^\varepsilon(t)|^{q}
&\le e^{-q\beta_1t/(4\varepsilon)}|y_0|^{q}
+\frac{2C_q}{q\beta_1}
\left(1-e^{-q\beta_1t/(4\varepsilon)}\right)
\le C_q(1+|y_0|^{q}).
\end{align*}
Consequently, H\"older's inequality implies for any $q\geq 1$,
\begin{equation}
\mathbb E\left(\int_0^T|y^\varepsilon(r)|^2\,\mathrm dr\right)^q
\le T^{q-1}\int_0^T\mathbb E|y^\varepsilon(r)|^{2q}\,\mathrm dr
\le C_{q,T,y_0}.
\label{eq:int-y-moment-complete}
\end{equation}
Finally, since $\alpha<1/2$, we have $1/(1-\alpha)<2$. Hence, by \eqref{ExponentialBoundB}, \eqref{eq:path-final-complete}, 
\eqref{eq:int-y-moment-complete} and H\"older's inequality, we obtain
\begin{align*}
\mathbb E\|x^\varepsilon\|_{\alpha,\infty,T}^q&\le C\mathbb E\left[\Lambda^q\exp\left\{Cq\Lambda^{1/(1-\alpha)}\right\}
\left(1+|x_0|+\left(\int_0^T|y^\varepsilon(r)|^2\,\mathrm dr\right)^{1/2}\right)^q\right]
\notag\\
&\le C\left(\mathbb E\left[\Lambda^{2q}\exp\left\{2Cq\Lambda^{1/(1-\alpha)}\right\}\right]\right)^{1/2}\left[
1+|x_0|+\mathbb E\left(\int_0^T|y^\varepsilon(r)|^2\,\mathrm dr\right)^q\right]^{1/2}
\notag\\
&\le C_{q,\alpha,T,x_0,y_0}.
\end{align*}
The proof is complete.

\end{proof}

\begin{lemma}\label{X-increment-p}
Suppose Assumptions \ref{assp1} and \ref{assp2} hold. Then the following properties hold:

(1) For any $q\geq 1$, $T>0$, $\alpha\in (1-H,1/2)$, $\varepsilon >0$ and $0\le s\le t\le T$, we have
\begin{align}
&\E\abs{x^\eps(t)-x^\eps(s)}^{q}
 \le C_{q,\alpha,T,x_0,y_0}(t-s)^{q(1-\alpha)}\label{app:eq:X-increment-p}.
\end{align}

(2) For any $q\geq 1$, $\varepsilon >0$ and $0\le s\le t$, we have
\begin{align}
\mathbb{E}|y^{\varepsilon}(t)-y^{\varepsilon}(s)|^{q}\leq C_{q,y_0}\left(\frac{t-s}{\varepsilon}\right)^{q/2}.\label{IncrY}
\end{align}
\end{lemma}
\begin{proof}
(1) Note that for any $q\geq 1$, $0\le s\le t\le T$,
\begin{align*}
|x^\eps(t)-x^\eps(s)|^q
&=\left|\int_s^{t}b(x^\eps(r),y^\eps(r))\dd r +\int_s^{t}\sigma(x^\eps(r))\dd B^{\scriptscriptstyle H}(r)\right|^q\\
&\leq  C_q\left|\int_s^{t}b(x^\eps(r),y^\eps(r))\dd r \right|^q+C_q\left|\int_s^{t}\sigma(x^\eps(r))\dd B^{\scriptscriptstyle H}(r)\right|^q
\end{align*}

For the first term, by the linear growth of $b$ and Lemma \ref{xepsbound}, we get
\begin{align}
\E\left|\int_s^{t}b(x^\eps(r),y^\eps(r))\dd r \right|^q&\leq  C_q(t-s)^{q-1}\int^t_s \E(1+|x^{\varepsilon}(r)|^q+|y^{\varepsilon}(r)|^q)\dd r\nonumber\\
&\leq  C_{q,\alpha,T,x_0,y_0} (t-s)^{q}.\label{bB}
\end{align}

For the second term, by \cite[Remark 2.3]{PeiInahamaXu2023} and Assumption \ref{assp1}, the fractional integral estimate yields
\begin{equation*}\label{B^H}
\begin{split}
&\left|\int_s^{t}\sigma(x^\eps(r))\dd B^{\scriptscriptstyle H}(r)\right|
 \\&\qquad\le C\Lambda_\alpha(B^{\scriptscriptstyle H})\left(\int_s^{t}\frac{|\sigma(x^\eps(r))|}{(r-s)^{\alpha}}\dd r+\int_s^{t}\int_s^{r}\frac{|\sigma(x^\eps(r))-\sigma(x^\eps(u))|}{(r-u)^{1+\alpha}}\dd u\dd r\right)
 \\&\qquad\le C\Lambda_\alpha(B^{\scriptscriptstyle H})(1+\norm{x^\eps}_{\alpha,\infty,T})\int_s^{t}(r-s)^{-\alpha}\dd r\\
&\qquad\leq C\Lambda_\alpha(B^{\scriptscriptstyle H})
\bigl(1+\norm{x^\eps}_{\alpha,\infty,T}\bigr)(t-s)^{1-\alpha}.
\end{split}
\end{equation*}
Therefore, by \eqref{BoundB} and Lemma \ref{xepsbound}, we get
\begin{align}
\E \left|\int_s^{t}\sigma(x^\eps(r))\dd B^{\scriptscriptstyle H}(r)\right|^q
 &\le C\E\Lambda^{q}_\alpha(B^{\scriptscriptstyle H})
\bigl(1+\norm{x^\eps}^q_{\alpha,\infty,T}\bigr)(t-s)^{q(1-\alpha)}\nonumber\\
&\leq C_{q,\alpha,T,x_0,y_0} (t-s)^{q(1-\alpha)}.\label{sigmaB}
\end{align}
Hence, \eqref{bB} and \eqref{sigmaB} yield \eqref{app:eq:X-increment-p} holds.

(2) Note that for any $0\le s<t$,
\begin{align*}
y^\varepsilon(t)-y^\varepsilon(s)
=\frac1\varepsilon\int_{s}^{t}f(x^\varepsilon(r),y^\varepsilon(r))\,\mathrm dr
+\frac1{\sqrt\varepsilon}\int_{s}^{t}g(x^\varepsilon(r),y^\varepsilon(r))\,\mathrm dW(r).
\end{align*}
Then for any $q\geq 1$, we obtain
\begin{align}
\mathbb E\left|y^\varepsilon(t)-y^\varepsilon(s)\right|^q
\le\frac{C_q}{\varepsilon^q}\mathbb E\left|\int_{s}^{t}f(x^\varepsilon(r),y^\varepsilon(r))\,\mathrm dr\right|^q
+\frac{C_q}{\varepsilon^{q/2}}\mathbb E\left|\int_{s}^{t}g(x^\varepsilon(r),y^\varepsilon(r))\,\mathrm dW(r)
\right|^q.
\label{eq:yhat-increment-two-parts}
\end{align}

By Lemma \ref{app:eq:X-moment} and the fact that $|f(x,y)|\leq C(1+|y|)$, we get
\begin{align}
\frac1{\varepsilon^q}\mathbb E\left|\int_{s}^{t}f(x^\varepsilon(r),y^\varepsilon(r))\,\mathrm dr\right|^q
\leq \frac{(t-s)^{q-1}}{\varepsilon^q}\int_{s}^{t}\mathbb E(1+|y^\varepsilon(r)|^q)\,\mathrm dr
\leq C_{q,y_0}\left(\frac{t-s}{\varepsilon}\right)^q.
\label{eq:yhat-increment-drift}
\end{align}

Using the Burkholder--Davis--Gundy inequality and Assumption \ref{assp2}, we obtain
\begin{align}
\frac1{\varepsilon^{q/2}}\mathbb E\left|\int_{s}^{t}g(x^\varepsilon(r),y^\varepsilon(r))\,\mathrm dW(r)\right|^q
&\le\frac{C_q(t-s)^{q/2-1}}{\varepsilon^{q/2}}\int_{s}^{t}\mathbb E\left\|g(x^\varepsilon(r),y^\varepsilon(r))\right\|^q\,\mathrm dr
\notag\\
&\le C_{q}
\left(\frac{t-s}{\varepsilon}\right)^{q/2}.
\label{eq:yhat-increment-diffusion}
\end{align}
Combining \eqref{eq:yhat-increment-two-parts}-\eqref{eq:yhat-increment-diffusion}, we first obtain
\begin{align}
\mathbb E\left|y^\varepsilon(t)-y^\varepsilon(s)\right|^q
\le C_{q,y_0}
\left[\left(\frac{t-s}{\varepsilon}\right)^q+\left(\frac{t-s}{\varepsilon}\right)^{q/2}\right].
\label{eq:yhat-increment-preliminary}
\end{align}

If $0\le\frac{t-s}{\varepsilon}\le1$, then
$\left(\frac{t-s}{\varepsilon}\right)^q\le\left(\frac{t-s}{\varepsilon}\right)^{q/2}$,
thus \eqref{eq:yhat-increment-preliminary} directly yields
\begin{equation}\label{eq:yhat-increment-small-case}
\mathbb E\left|y^\varepsilon(t)-y^\varepsilon(s)\right|^q
\le C_{q,y_0}
\left(\frac{t-s}{\varepsilon}\right)^{q/2}.
\end{equation}

If $\frac{t-s}{\varepsilon}>1$, we use the uniform moment estimate instead. By Lemma \ref{app:eq:X-moment}, we get
\begin{align}
\mathbb E\left|y^\varepsilon(t)-y^\varepsilon(s)\right|^q
&\le C_q\left[\mathbb E|y^\varepsilon(t)|^q+\mathbb E|y^\varepsilon(s)|^q\right]
\notag\\
&\le C_{q,y_0}\leq C_{q,y_0}\left(\frac{t-s}{\varepsilon}\right)^{q/2}.
\label{eq:yhat-increment-large-case}
\end{align}

Therefore, \eqref{eq:yhat-increment-small-case} and \eqref{eq:yhat-increment-large-case} imply \eqref{IncrY} holds. The proof is complete.
\end{proof}

\section{Poisson equation}\label{part4}
As we discussed in the introduction, we will use the technique based on Poisson equation to prove our main results. For fixed $x\in  \R^{n_1}$, we recall the frozen equation:
\begin{equation}\label{eq:frozen-fast}
 \dd y^{x}(t)=f(x,y^{x}(t))\,dt+g(x,y^{x}(t))\,\dd W(t).
\end{equation}
The corresponding Poisson equation has the following form:
\begin{equation} \label{PE}
\mathcal{L}^{x}\Theta(x,\cdot)(y)=-h(x,y),\quad  y\in\R^{n_2},
\end{equation}
where $\mathcal{L}^{x}$ is the generator of the frozen equation \eqref{eq:frozen-fast}, i.e., $$\mathcal{L}^{x}\phi(y):=f(x,y)\cdot \nabla \phi(y)+\frac{1}{2}\text{Tr}\left[ (gg^{\top})(x,y)\cdot \nabla^2 \phi(y)\right],\quad \phi\in C^2(\R^{n_2})$$
and $h\in C^{1,1}_{p}(\R^{n_1}\times\R^{n_2};\R^{n_1})$ satisfying the  following \emph{centering condition}
\begin{equation}\label{CenCon}
\int_{\R^{n_2}}h(x,y)\,\mu^{x}(\dd y)=0,\quad \forall x\in\R^{n_1}.
\end{equation}
The well-posedness and regularity of solutions to the Poisson equation have been extensively studied; see, e.g., \cite{PV2001,PV2003}, where $f$ is assumed to be bounded. However, we allow $f$ to have linear growth in $y$ and use a different approach to study the regularity of the solution to the Poisson equation. More precisely, we need to prove the exponential ergodicity and differentiability of the semigroup associated with the frozen equation.

\subsection{Exponential ergodicity of the frozen equation}
Since the coefficients $f(x,\cdot)$ and $g(x,\cdot)$ are Lipschitz continuous, thus the frozen equation \eqref{eq:frozen-fast} admits a unique solution $\{y^{x,y_0}(t)\}_{t\geq 0}$, which is a time-homogeneous Markov process, denote its semigroup by
$(P_t^{x})_{t\ge0}$, that is, $P^x_t\varphi(y)=\E \varphi(y^{x,y}(t))$ for proper function $\varphi$.

Let $\rho$ be a non-negative compactly support and smooth function satisfying $\int_{\mathbb{R}^{n_2}} \rho(y) \dd y = 1$. Define the regularized drift $f_{1}$ via spatial convolution:
\begin{align*}
    f_{1}(x,y) := (f(x,\cdot) * \rho)(y) = \int_{\mathbb{R}^{n_2}} f(x,z) \rho(y - z) \dd z,
\end{align*}
where $*$ stands for the usual spatial convolution.
Under Assumption \ref{assp2}, it is standard that for any $T>0$, there is a flow $\theta^x_{t}(y)$ satisfying for any $t\in [0,T]$,
\begin{align*}
\partial_t\theta^x_{t}(y)=f_1(x,\theta^x_{t}(y)),\quad \theta^x_{0}(y)=y.
\end{align*}
Moreover, we introduce the Gaussian kernel
\begin{align}\label{eq:gk}
 g_\lambda(t,y):=t^{-{n_2}/2}\exp\bigl(-\lambda^2|y|^2/t\bigr),\qquad \lambda, t>0, y\in \mathbb{R}^{n_2}.
\end{align}
By \cite[Theorem 1.2]{MPZ21}, we have the following heat kernel estimates on the density $p^x_t(y,z)$ of the solution $y^{x,y}(t)$.
\begin{lemma}
    \label{le:he}
Suppose Assumption \ref{assp2} holds.  Then it holds that for any  $0<t\leq T$ and $x\in\R^{n_1}$, $y,z\in\R^{n_2}$:
    \begin{enumerate}
        \item[$(i)$] \textrm{(Two-sided bounds)} There exist $\lambda_0\in(0,1]$, $C_0\geq 1$ depending on $T$ such that
        $$
        C_0^{-1} g_{\lambda_0^{-1}}\bigl(t,\theta^x_{t}(y)-z\bigr) \leq p^x_t(y,z) \leq C_0 g_{\lambda_0}\bigl(t,\theta^x_{t}(y)-z\bigr).
        $$
        \item[$(ii)$] (Gradient in $y$) There exist $\lambda_1\in(0,1]$, $C_1\geq 1$ depending on $T$ such that
        $$
        |\partial_y p^x_t(y,z)| \leq C_1 t^{-1/2} g_{\lambda_1}\bigl(t,\theta^x_{t}(y)-z\bigr).
        $$
        \item[$(iii)$] (Second derivative in $y$) There exist $\lambda_2,C_2>0$ depending on $T$ such that
        $$
        \|\partial^2_y p^x_t(y,z)\| \leq C_2 t^{-1} g_{\lambda_2}\bigl(t,\theta^x_{t}(y)-z\bigr).
        $$
    \end{enumerate}
\end{lemma}

\vspace{0.2cm}
Note that the test function $h\in C^{1,1}_{p}(\R^{n_1}\times\R^{n_2};\R^{n_1})$, which means $h$ is polynomial growth. Thus we need to use Harris ergodic theoreme (see e.g. \cite{HM11}) to establish the existence and uniqueness of the invariant measure and prove exponential ergodicity in the polynomially weighted total variation distance. 

Denote $V_k(y):=|y|^k$ and for measurable function 
$\varphi:\R^{n_2}\to\R$, denote $\|\varphi\|_{V_k}:=\sup\limits_{y\in\R^{n_2}}\frac{|\varphi(y)|}{1+|y|^k}$.

\begin{lemma}\label{Lemma 3.4}
Suppose Assumption \ref{assp2} holds. Then for any fixed $x\in\R^{n_1}$,
$(P_t^{x})_{t\ge0}$ admits a unique invariant probability measure $\mu^{x}$ satisfying for any $k\geq 1$
\begin{equation}\label{eq:moment-mu}
\sup_{x\in\R^{n_1}}\int_{\R^{n_2}}\abs{y}^{k}\,\mu^{x}(\dd y)\le C_k.
\end{equation}
Moreover, for every measurable function 
$\varphi:\R^{n_2}\to\R$ satisfying $\|\varphi\|_{V_k}<\infty$,
then there exist $C,\lambda>0$ such that
\begin{equation}\label{eq:exp-erg}
\|P_t^{x}\varphi(\cdot)-\mu^{x}(\varphi)\|_{V_k}
\le C(1+\|\varphi\|_{V_k})e^{-\lambda t},
\qquad \forall t\ge0,\  y\in\R^{n_2}.
\end{equation}
\end{lemma}
\begin{proof}
We will divide the proof into four steps.

\textbf{Step 1:} Taking Markov kernel
$P^x:=P_1^{x}$ and denote $V_k(y):=|y|^{k}$ for $k\geq 4$.
Next, we  check that, for any $k>0$, there exist constants $\gamma_0,\gamma_2\in(0,1)$ and $\gamma_1>0$ such that
\begin{enumerate}
 \item[$(1)$]
\phantomsection\label{AS1}
For any $y\in\mathbb{R}^{n_2}$, it follows
      \begin{align*}
      P^xV_k(y)\leq \gamma_0 V_k(y)+\gamma_1.
      \end{align*}
\item[$(2)$]
\phantomsection\label{AS2}
There exists a probability measure $\nu^x$ such that for any $A\in\mathcal{B}(\mathbb{R}^{n_2})$,
    \begin{align}
    \inf_{y\in \mathcal{C}_{k,R}} P^x(y,A)\geq \gamma_2 \nu^x(A),\label{Ir}
     \end{align}
    where $\mathcal{C}_{k,R}:=\{y: V_k(y)\leq R\}$ with some $R>2\gamma_1/(1-\gamma_0)$.
\end{enumerate}
Then following \cite[Theorem 1.2]{HM11}, we get $P_1^{x}$ admits a unique invariant
probability measure $\mu^{x}$, that is, 
\begin{align}\label{IM}
\mu^x P^x_n =\mu^x,
\end{align}
 and there exist
$\widetilde C>0$ and $\varrho\in(0,1)$ such that
\begin{equation}\label{eq:skeleton}
\|P_n^{x}\varphi(\cdot)-\mu^{x}(\varphi)\|_{V_k}
\le \widetilde C(1+\|\varphi\|_{V_k})\,\varrho^{n},
\qquad n\in\mathbb{N},\ y\in\R^{n_2}.
\end{equation}

\textbf{Step 2:} In this step, we first check condition \hyperref[AS1]{$(1)$}. In fact, we have for all $t\geq 0$ and $k\geq 4$,
\begin{align*}
\frac{\dd}{\dd t}\mathbb{E}[V_k(y^{x,y_0}(t))]=
\mathbb{E}[\mathcal{L}^xV_k(y^{x,y_0}(t))],\quad \mathbb{E}[V_k(y^{x,y_0}(0))]=V_k(y_0).
\end{align*}
Noting that
\begin{align*}
\nabla V_k(y)=k yV_{k-2}(y),\quad \nabla^2 V_k(y)=k(k-2)V_{k-4}(y)y\otimes y+kV_{k-2}(y)\mathbb{I}.
\end{align*}
By Remark \ref{remark3}, there is $C_k>0$ such that
\begin{align*}
\mathcal{L}^x V_k(y)&=\langle f(x,y),\nabla V_k(y)\rangle +
 \frac12 \text{Tr}\left[ (gg^{\top})(x,y)\nabla^2V_k(y)\right]\nonumber\\
 &\leq - \frac{k\beta_1}{4} V_{k}(y) +C_k.
\end{align*}
This implies
\begin{align*}
\frac{\dd}{\dd t}\mathbb{E}[V_k(y^{x,y_0}(t))]
&\leq - \frac{k\beta_1}{4}
\mathbb{E}[ V_{k}(y^{x,y_0}(t))] +C_k.
\end{align*}
The comparion theorem yields
\begin{align}
\mathbb{E}[V_k(y^{x,y_0}(t))]\leq\mathrm{e}^{-\frac{k\beta_1 t}{4}}V_k(y_0)+C_k,\label{VPEM}
\end{align}
For $0<k<4$, the corresponding estimate follows from H\"{o}lder inequality.

\textbf{Step 3:} Next, we check condition \hyperref[AS2]{$(2)$} using the heat kernel estimates. There is a constant $C>0$ such that
\begin{align*}
|f_1(x,y)|\leq\int_{\mathbb{R}^{n_2}} |f(x,y-z)-f(x,0)| \rho(z) \dd z+|f(x,0)|
\leq  C(1+|y|),
\end{align*}
which implies
$$
|\theta^x_{t}(y)|\leq |y|+\int^t_0|f_1(x,\theta^x_{r}(y))|\dd r\leq |y|+C \int^t_0(1+|\theta^x_{r}(y)|)\dd r.
$$
By Gronwall's inequality, there exists $C_T>0$ such that
\begin{align}\label{k:s2}
\sup_{t\in [0,T]}|\theta^x_{t}(y)|\leq C_T(1+|y|).
\end{align}
Then fix $T\geq 1$, by Lemma \ref{le:he},
there exist $\lambda_0\in(0,1]$, $C_0\geq 1$ depending on $T$ such that for any $y,z\in\mathbb{R}^{n_2}$, we have
\begin{align*}
p^x_1(y,z)\geq C_0^{-1} g_{\lambda_0^{-1}}\bigl(1,\theta^x_{1}(y)-z\bigr)
\geq C_{0}^{-1}\rho_{\lambda^{-1}_0}(C_T(1+|y|)+|z|),
\end{align*}
where $g_{\lambda_0^{-1}}\bigl(t,y\bigr)$ defined as \eqref{eq:gk} and $\rho_{\lambda_0^{-1}}(r):=e^{-\lambda_0^{-2}r^2}$. It implies that for any $A\in\mathcal{B}(\mathbb{R}^{n_2})$, we have
\begin{align*}
\inf_{y\in \mathcal{C}_{k,R}}P^x_{1}(y,A)\geq C_{0}^{-1}\int_A\rho_{\lambda_0^{-1}}(C_{T}(1+R^{1/k})+|z|)\dd z=C_{0}^{-1}H_{T,k,R}\nu(A),
\end{align*}
where $H_{T,k,R}:=\int_{\R^{n_2}}\rho_{\lambda_0^{-1}}(C_{T}(1+R^{1/k})+|z|)\dd z<\infty$ satisfying
$$
\lim_{R\to \infty}H_{T,k,R}=0,
$$
and $\nu$ is a probability measure defined as:
$$
\nu(A):=\left\{\int_A\rho_{\lambda_0^{-1}}(C_{T}(1+R^{1/k})+|z|)\dd z\right\}/H_{T,k,R}.
$$
Finally, \eqref{Ir} holds by taking $R$ large enough such that $R>2\gamma_1/(1-\gamma_0)$ and $C_{0}^{-1}H_{T,k,R}<1$. 

\textbf{Step 4:}
 In this step, we prove \eqref{IM} and \eqref{eq:skeleton} hold for any $t> 0$. 
On one hand, define
\begin{equation*}
\nu^x(A)=\int_{\R^{n_2}}\mu^{x}(\dd y)\,P_t^{x}(y,A),
\quad A\in\mathcal{B}(\R^{n_2}).
\end{equation*}
By the Chapman--Kolmogorov equation,it follows
\begin{align*}
\nu^x P_1^{x}&=\big(\mu^{x}P_t^{x}\big)P_1^{x} =\mu^{x}\big(P_t^{x}P_1^{x}\big)\\
&=\mu^{x}\big(P_1^{x}P_t^{x}\big)=\big(\mu^{x}P_1^{x}\big)P_t^{x}\\
&=\mu^{x}P_t^{x} P_1^{x}=\nu^x. 
\end{align*}
Hence $\nu^x$ is an invariant probability measure of
$P_1^{x}$; by the assumed uniqueness, $\nu^x=\mu^{x}$, that is,
$\mu^{x}P_t^{x}=\mu^{x}$, thus \eqref{IM} holds for $\forall t\geq 0$.

On the other hand, write $t=n+r$ with $n=\lfloor t\rfloor$ and $r\in[0,1)$. By \eqref{VPEM},
for $r\in[0,1]$,
\begin{equation*}
|P_r^{x}\varphi(y)|\le C\|\varphi\|_{V_k}(1+P_r^{x}V_k(y))\le  C\|\varphi\|_{V_k}(1+V_k(y)),
\end{equation*}
Setting $\lambda\coloneqq -\log\varrho>0$ and using
\eqref{eq:skeleton},
\begin{align*}
|P_t^{x}\varphi(y)-\mu^{x}(\varphi)|
&=|P_n^{x}\big(P_r^{x}\varphi\big)(y)-\mu^{x}(P^x_r\varphi)|\notag\\
&\le C(1+V_k(y))(1+\|P_r^{x}\varphi\|_{V_k})\,\varrho^{n}
\le C(1+V_k(y))(1+\|\varphi\|_{V_k})\,e^{-\lambda t},
\end{align*}
which implies \eqref{eq:skeleton} holds for any $t\geq 0$.
It is also easy to check 
\begin{align*}
\mu^x(V_k)\leq C_k,
\end{align*}
which in particular yields \eqref{eq:moment-mu}. The proof is complete.
\end{proof}

\subsection{Differentiability of semigroups}
We first have the following regularity estimates of $P_{t}\phi$ for any  $t\in\R_{+}$.

\begin{lemma}\label{PES}
Suppose Assumption \ref{assp2} holds.
Then for any $\phi\in C^{1}_p(\R^{n_2})$, there exists $k>0$ and $C>0$ such that
\begin{align}\label{Pregu1}
\sup_{x\in\R^{n_1}}\left\|\partial_y P^x_{t}\phi\right\|_{V_k}\leq C\left[\|\nabla\phi\|_{V_k}\mathbf{1}_{\{t\leq1\}}+(1+\|\phi\|_{V_k})\mathbf{1}_{\{t>1\}}e^{-\lambda t}\right],
\end{align}
\begin{align}\label{Pregu2}
\sup_{x\in\R^{n_1}}\left\|\partial^{2}_{y}P^x_{t}\phi\right\|_{V_k}\leq C\left[\|\nabla\phi\|_{V_k}t^{-1/2}\mathbf{1}_{\{t\leq1\}}+(1+\|\phi\|_{V_k})\mathbf{1}_{\{t>1\}}e^{-\lambda t}\right],
\end{align}
\begin{align}\label{Pregu3}
\sup_{x\in\R^{n_1}}\left\|\partial_{x}P^x_{t}\phi\right\|_{V_k}\leq C(1+\|\nabla \phi\|_{V_k}+\|\phi\|_{V_k}),
\end{align}
\begin{align}
\sup_{x\in\R^{n_1}}\left\|\partial_y \partial_xP^x_{t}\phi\right\|_{V_k} \leq C\left[\|\nabla\phi\|_{V_k}\mathbf{1}_{\{t\leq 1\}}+(1+\|\nabla\phi\|_{V_k}+\ \|\phi\|_{V_k})(1+t)e^{-\lambda t}\mathbf{1}_{\{t>1\}}\right].\label{Pregu4}
\end{align}
\end{lemma}

\begin{proof}
Note that $\phi\in C^{1}_p(\R^{n_2})$, then there exists $k>0$ such that
$$\|\phi\|_{V_k}+\|\nabla\phi\|_{V_k}<\infty.$$
For $0<t\leq 1$, since
\begin{align*}
\partial_{y}P^x_{t}\phi(y)=\int_{\mathbb{R}^{n_2}}\partial_{y}p^x_t(y,z)\phi(z)\dd z=\int_{\mathbb{R}^{n_2}}\partial_{y}p^x_t(y,z)[\phi(z)-\phi(\theta^x_{t}(y))]\dd z,
\end{align*}
one can derive from mean-valued theorem, Lemma \ref{le:he} and \eqref{k:s2},
\begin{align}
\left|\partial_{y}P^x_{t}\phi(y)\right|&\leq Ct^{-1/2}\int_{\mathbb{R}^{n_2}}g_{\lambda_{1}}(t,\theta^x_{t}(y)-z)|\phi(z)-\phi(\theta^x_{t}(y))|\dd z\nonumber\\
&\leq Ct^{-1/2}\int_{\mathbb{R}^{n_2}}g_{\lambda_{1}}(t,\theta^x_{t}(y)-z)\left(\int^1_0\|\nabla\phi(\xi z+(1-\xi)\theta^x_t(y))\||z-\theta^x_t(y)|\dd \xi\right)\dd z\nonumber\\
&\leq C\|\nabla\phi\|_{V_k}\int_{\mathbb{R}^{n_2}}g_{\lambda_{1}}(t,\theta^x_{t}(y)-z)
\frac{(1+|z-\theta^x_{t}(y)|^k+|\theta^x_t(y)|^k)|z-\theta^x_{t}(y)|}{t^{\frac{1}{2}}}\dd z\nonumber\\
&\leq C\|\nabla\phi\|_{V_k}(1+|y|^k)\int_{\mathbb{R}^{n_2}}\exp\bigl(-\lambda^2_1|z|^2\bigr)(|z|^k+|z|)\dd z\nonumber\\
&\leq C\|\nabla\phi\|_{V_k}(1+|y|^k).\label{partialysmallt}
\end{align}
Similarly, we have
\begin{align}
\left\|\partial^{2}_{y}P^x_{t}\phi(y)\right\|\leq \int_{\mathbb{R}^{d_2}}\|\partial^{2}_{y}p^x_t(y,z)\||\phi(z)-\phi(\theta^x_{t}(y))|\dd z
\leq C(1+|y|^k)\|\nabla\phi\|_{V_k}t^{-\frac{1}{2}}.\label{partialyysmallt}
\end{align}
For $t>1$, noting that
\begin{align*}
\partial_{y}P^x_{t}\phi(y)=\partial_{y} P^x_{1}P^x_{t-1}\phi(y)=\partial_{y} P^x_{1}\left(P^x_{t-1}\phi(\cdot)-\mu^x(\phi)\right)(y),
\end{align*}
by Lemma \ref{le:he} and \eqref{eq:exp-erg}, we have
\begin{align}
\left|\partial_{y}P^x_{t}\phi(y)\right|&\leq \int_{\mathbb{R}^{n_2}}|\partial_{y}p^x_1(y,z)|\left|P^x_{t-1}\phi(z)-\mu^x(\phi)\right|\dd z\nonumber\\
&\leq C(1+\|\phi\|_{V_k})\int_{\mathbb{R}^{n_2}}g_{\lambda_{1}}(1,\theta^x_{1}(y)-z)(1+|z|^k)e^{-\lambda(t-1)}\dd z\nonumber\\
&\leq C(1+\|\phi\|_{V_k})(1+|y|^k)e^{-\lambda t}\label{partialybigt}
\end{align}
and
\begin{align}
\left\|\partial_{y}^{2}P^x_{t}\phi(y)\right\|&\leq\int_{\mathbb{R}^{d_2}}|\partial^{2}_{y}p^x_1(y,z)|\left|P^x_{t-1}\phi(z)-\mu^x(\phi)\right|\dd z\nonumber\\
&\leq C(1+\|\phi\|_{V_k})(1+|y|^k)e^{-\lambda t}.\label{partialyybigt}
\end{align}
Together with \eqref{partialysmallt}-\eqref{partialyybigt}, it is easy to see \eqref{Pregu1} and \eqref{Pregu2} hold.
By the integration by parts formula for the semigroups $P^{x_1}_{t}\phi(y)$ and $P^{x_2}_{t}\phi(y)$, we have
$$
P^{x_1}_{t}\phi(y)-P^{x_2}_{t}\phi(y)=\int^{t}_0 P^{x_2}_{r}(\mathcal{L}^{x_1}-\mathcal{L}^{x_2})P^{x_1}_{t-r}\phi(y)\dd r.
$$
Then it is easy to check that
$$
\partial_xP^{x}_{t}\phi(y)=\int^{t}_0 P^{x}_{r}\partial_x\mathcal{L}^{x}P^{x}_{t-r}\phi(y)\dd r,
$$
where
\begin{align*}
\partial_x\mathcal{L}^{x}\phi(y):=\partial_x f(x,y)\cdot \nabla \phi(y)+\frac{1}{2}\text{Tr}\left[\partial_x (gg^{\ast})(x,y)\cdot \nabla^2 \phi(y)\right].
\end{align*}
Using the condition that $\sup\limits_{x,y}\left[\|\partial_x f(x,y)\|+\|\partial_x (gg^{\ast})(x,y)\|\right]<\infty$, we get
\begin{align*}
|\partial_xP^{x}_{t}\phi(y)|&\leq \int^{t}_0 \|\partial_x\mathcal{L}^{x}P^{x}_{t-r}\phi\|_{V_k}(1+|y|^k)\dd r\\
&\leq C(1+|y|^k)\int^{t}_0 \left[\|\partial_y P^{x}_{t-r}\phi\|_{V_k}+\|\partial^2_y P^{x}_{t-r}\phi\|_{V_k}\right]\dd r\\
&\leq C(1+|y|^k)\int^{t}_0\left[\|\nabla\phi\|_{V_k}(t-r)^{-1/2}\mathbf{1}_{\{t-r\leq1\}}+(1+\|\phi\|_{V_k})\mathbf{1}_{\{t-r>1\}}e^{-\lambda(t-r)}\right]\dd r\\
&\leq C(1+|y|^k)(1+\|\nabla\phi\|_{V_k}+\|\phi\|_{V_k}),
\end{align*}
which implies \eqref{Pregu3} holds.
Note that
$$
\partial_y\partial_xP^{x}_{t}\phi(y)=\int^{t}_0 \partial_yP^{x}_{r}\partial_x\mathcal{L}^{x}P^{x}_{t-r}\phi(y)\dd r.
$$
Meanwhile, by the similar argument, we have
\begin{align}
\left\|\partial_y P^x_{t}\phi\right\|_{V_k}\leq C\|\phi\|_{V_k}\left[t^{-1/2}\mathbf{1}_{\{t\leq1\}}+\mathbf{1}_{\{t>1\}}e^{-\lambda t}\right].\label{Pre22}
\end{align}
By the same argument as used in the proof of estimating $|\partial_x P^x_t\phi(y)|$ and \eqref{Pre22}, we get
\begin{align*}
|\partial_y\partial_xP^{x}_{t}\phi(y)|&\leq\int^{t}_0 C(1+|y|^k)\left[\mathbf{1}_{\{r\leq1\}}r^{-\frac{1}{2}}+\mathbf{1}_{\{r>1\}}e^{-\lambda r}\right]\|\partial_x\mathcal{L}^{x}P^{x}_{t-r}\phi\|_{V_k}\dd r\\
&\leq C(1+|y|^k)\int^{t}_0 \left[\mathbf{1}_{\{r\leq 1\}}r^{-\frac{1}{2}}+\mathbf{1}_{\{r>1\}}e^{-\lambda r}\right]\\
&\quad\quad\cdot\left[\|\nabla\phi\|_{V_k}\mathbf{1}_{\{t-r\leq1\}}(t-r)^{-\frac{1}{2}}+(1+\|\phi\|_{V_k})\mathbf{1}_{\{t-r>1\}}e^{-\lambda(t-r)}\right]\dd r\\
&\leq C(1+|y|^k)\left[\|\nabla\phi\|_{V_k}\mathbf{1}_{\{t\leq 1\}}+(1+\|\nabla\phi\|_{V_k}+\|\phi\|_{V_k})(1+t)e^{-\lambda t}\mathbf{1}_{\{t>1\}}\right],
\end{align*}
which implies \eqref{Pregu4} holds. The proof is complete.
\end{proof}

\subsection{Regularity of the solution to Poisson equation}

\begin{proposition}\label{Poissoneq}
Suppose Assumption \ref{assp2} holds. Define
\begin{eqnarray}
\Theta(x,y):=\int^{\infty}_{0}\mathbb{E} h(x,y^{x,y}(t))\,\mathrm{d}t.\label{SPE}
\end{eqnarray}
Then $\Theta(x,y)$ is the unique solution of Poisson equation \eqref{PE} satisfying the \emph{centering condition} \eqref{CenCon}
and there exists $k\geq 0$ such that for any $x\in\mathbb{R}^{n_1}$ and $y\in\mathbb{R}^{n_2}$,
\begin{align}
|\Theta(x,y)|+\|\partial_y \Theta(x,y)\|+\|\partial^2_y\Theta(x,y)\|\leq C(1+|x|^k)(1+|y|^k). \label{E1}
\end{align}
Moreover, it also holds that
\begin{align}
\|\partial_x\Theta(x,y)\|\leq  C(1+|x|^k)(1+|y|^{k+1}).\label{E3}
\end{align}
\end{proposition}
\begin{proof}
Note that $h\in C^{1,1}_{p}(\R^{n_1}\times\R^{n_2};\R^{n_1})$, thus there exist $C>0$ and $k>0$ such that
$$\|h(x,\cdot)\|_{V_k}+ \|\partial_y h(x,\cdot)\|_{V_k}+ \|\partial_x h(x,\cdot)\|_{V_k}\leq C(1+|x|^k).$$
According to \eqref{eq:exp-erg}, \eqref{Pregu1} and \eqref{Pregu2}, it is easy to see \eqref{E1} holds. 
It is well known
that $\E h(x,Y^{x,y}_t)=P^{x}_{t}h(x,\cdot)(y)$ and
$$
\frac{\dd}{\dd t}P^{x}_{t}h(x,\cdot)(y)=\mathcal{L}^{x}P^{x}_{t}h(x,\cdot)(y).
$$
Hence, according to the definition of $\Theta(x,y)$, it is easy to see
\begin{align*}
\mathcal{L}^{x} \Theta(x,\cdot)(y)=&\int^{\infty}_{0} \mathcal{L}^{x}P^{x}_{t}h(x,\cdot)(y)\dd t\\
=& \lim_{t\to \infty }P^{x}_{t}h(x,\cdot)-h(x,y)=-h(x,y),
\end{align*}
where the last equality comes from \eqref{eq:exp-erg} and $h$ satisfies the \emph{centering condition} \eqref{CenCon}. Thus $\Theta(x,y)$ is a solution to the Poisson equation \eqref{PE}. Meanwhile, we have
\begin{align*}
\int_{\R^{n_2}}\Theta(x,y)\mu^x(\dd y)=&
\int^{\infty}_0\int_{\R^{n_2}}P^x_th(x,\cdot)(y)\mu^x(\dd y)\dd t\\
=&
\int^{\infty}_0\int_{\R^{n_2}}h(x,y)\mu^x(\dd y)\dd t=0.
\end{align*}
For the uniqueness, suppose $\tilde\Theta(x,y)$ is another solution to \eqref{PE} and satisfies \eqref{CenCon} and \eqref{E1}, then applying It\^{o}'s formula and taking expectation on both sides, we find
\begin{align*}
\E\tilde\Theta(x,Y^{x,y}_{t}) = &\tilde\Theta(x,y) + \E\int^t_0\mathcal{L}^{x}\tilde\Theta(x,\cdot)(Y^{x,y}_{r})\,\dd r\\
=& \tilde\Theta(x,y) - \int^t_0 \E h(x,Y^{x,y}_{r})\,\dd r.
\end{align*}
On the other hand, by \eqref{eq:exp-erg}, it follows
\begin{align*}
\lim_{t\to \infty}\E\tilde\Theta(x,Y^{x,y}_{t})=&\int_{\R^{n_2}}\tilde\Theta(x,y)\,\mu^x(\dd y)=0.
\end{align*}
Thus we get
$$\tilde{\Theta}(x,y)=\int^\infty_0 \E h(x,Y^{x,y}_{t})\,\dd t= \Theta(x,y)$$ for all $x\in\R^{n_1}$ and $y\in\R^{n_2}$.

Now,  to prove \eqref{E3}, it is suffices to prove
\begin{align}
\|\partial_x[P^{x}_{t}h(x,\cdot)(y)]\|\leq C(1+|y|^k)(1+|x|^k)\left[t^{-1/2}\mathbf{1}_{\{t\leq1\}}
+\mathbf{1}_{\{t>1\}}(1+t)e^{-\lambda t}\right].\label{partialxP1}
\end{align}
Note that for any $t_0\geq 0$,
\begin{align}
\lim_{t_0\to \infty}P^{x}_{t+t_0}h(x,\cdot)(y)=\mu^x(h(x,\cdot))=0.\label{Erogdicity+Center condition}
\end{align}
Thus if we can prove for any $t,t_0\geq 0$,
\begin{align}
&\left|\partial_x[P^{x}_{t}h(x,\cdot)(y)]-\partial_x[P^{x}_{t+t_0}h(x,\cdot)(y)]\right|
\nonumber\\&\qquad\qquad \leq  C(1+|x|^k)(1+|y|^{k+1})\left[t^{-1/2}\mathbf{1}_{\{t\leq1\}}
+\mathbf{1}_{\{t>1\}}(1+t)e^{-\lambda t}\right],\label{partialxP}
\end{align}
then it implies that $\partial_x[P^{x}_{t}h(x,\cdot)(y)]$ is a Cauchy sequence on any compact set of $x$, which together with \eqref{Erogdicity+Center condition}, we finally obtain \eqref{partialxP1} by letting $t_0\to \infty$ in \eqref{partialxP}.

Indeed, by the semigroup property, it follows
\begin{align*}
P^{x}_{t+t_0}h(x,\cdot)(y)=\int_{\R^{n_2}}P^{x}_{t}h(x,\cdot)(z)P^x_{t_0}(y,\dd z),
\end{align*}
which implies
\begin{align*}
\partial_x&[P^{x}_{t}h(x,\cdot)(y)]-\partial_x[P^{x}_{t+t_0}h(x,\cdot)(y)]
\\\nonumber&=  \partial_x[P^{x}_{t}h(x,\cdot)(y)]-\int_{\R^{n_2}}\partial_{x}[P^{x}_{t}h(x,\cdot)(z)]P^x_{t_0}(y,\dd z)-\partial_x P^{x}_{t_0}(P^{x}_{t}h(x,\cdot))(y)\\
&=  P^{x}_{t}\partial_x h(x,\cdot)(y)-\int_{\R^{n_2}}P^{x}_{t}\partial_x h(x,\cdot)(z)P^x_{t_0}(y,\dd z)\nonumber\\
&\quad+\partial_x P^{x}_{t} h(x,\cdot)(y)-\int_{\R^{n_2}}\partial_xP^{x}_{t}h(x,\cdot)(z)P^x_{t_0}(y,\dd z)-\partial_x P^{x}_{t_0}(P^{x}_{t}h(x,\cdot))(y).
\end{align*}
Then we have
\begin{align}
&\left|\partial_x[P^{x}_{t}h(x,\cdot)(y)]-\partial_x[P^{x}_{t+t_0}h(x,\cdot)(y)]\right|\nonumber\\&\quad\leq  \left|P^{x}_{t}\partial_x h(x,\cdot)(y)-\int_{\R^{n_2}}P^{x}_{t}\partial_xh(x,\cdot)(z)P^x_{t_0}(y,\dd z)\right|\nonumber\\
&\qquad+\left|\partial_x P^{x}_{t} h(x,\cdot)(y)-\int_{\R^{n_2}}\partial_xP^{x}_{t}h(x,\cdot)(z)P^x_{t_0}(y,\dd z)\right|\nonumber\\
&\qquad+\left|\partial_x P^{x}_{t_0}(P^{x}_{t}h(x,\cdot))(y)\right|=:I_1+I_2+I_3.\label{I123}
\end{align}

By \eqref{Pre22}, we have
\begin{align}
I_1&\leq \int_{\R^{n_2}}\left|P^{x}_{t}\partial_x h(x,\cdot)(y)-P^{x}_{t}\partial_x h(x,\cdot)(z)\right|P^x_{t_0}(y,\dd z)\nonumber\\
&\leq \int_{\R^{n_2}}\int^1_0\left|\partial_yP^{x}_{t}\partial_x h(x,\cdot)(\xi y+(1-\xi)z)\right||y-z|\dd \xi P^x_{t_0}(y,\dd z)\nonumber\\
&\leq C\int_{\R^{n_2}}\|\partial_x h(x,\cdot)\|_{V_k}(|y|^{k+1}+|z|^{k+1})P^x_{t_0}(y,\dd z)\left[t^{-1/2}\mathbf{1}_{\{t\leq1\}}
+\mathbf{1}_{\{t>1\}}e^{-\lambda t}\right]\nonumber\\
&\leq C(1+|x|^k)(1+|y|^{k+1})\left[t^{-1/2}\mathbf{1}_{\{t\leq1\}}
+\mathbf{1}_{\{t>1\}}e^{-\lambda t}\right].\label{I1}
\end{align}
Similar argument above, by \eqref{Pregu4}, it also follows
\begin{align}
I_2\leq  C(1+|x|^k)(1+|y|^{k+1})\left[\mathbf{1}_{\{t\leq1\}}
+\mathbf{1}_{\{t>1\}}(1+t)e^{-\lambda t}\right].\label{I2}
\end{align}

By \eqref{Pregu3}, it follows
\begin{align}
I_3&\leq  C(1+|y|^k)(1+\|\partial_y P^{x}_{t}h(x,\cdot)\|_{V_k}+\| P^{x}_{t}h(x,\cdot)\|_{V_k})\nonumber\\
&\leq C(1+|y|^k)\left[\mathbf{1}_{\{t\leq1\}}+\mathbf{1}_{\{t>1\}}e^{-\lambda t}\right](1+\|h(x,\cdot)\|_{V_k}+\|\nabla h(x,\cdot)\|_{V_k})\nonumber\\
&\leq C(1+|x|^k)(1+|y|^k)\left[\mathbf{1}_{\{t\leq1\}}+\mathbf{1}_{\{t>1\}}e^{-\lambda t}\right].\label{I3}
\end{align}

Together with \eqref{I123}-\eqref{I3}, we immediately get \eqref{partialxP}. The proof is complete.

\end{proof}

\section{Proof of strong averaging principle}\label{part5}


\subsection{Fluctuation estimates}

We start with the following Lemma.

\begin{lemma} \label{lemma 5.1}
Suppose Assumptions \ref{assp1} and \ref{assp2} hold. Let $h\in C^{1,1}_{p}(\R^{n_1}\times\R^{n_2};\R^{n_1})$ satisfy the  \emph{centering condition} \eqref{CenCon} and let $\{\Xi_t\}_{t\geq 0}$ be an $\R^{n_1\times n_1}$-valued $\mathcal{F}_t$-adapted stochastic process such that, for any $q\geq 1$ and $0\leq s<t\leq T$,
\begin{align}
\mathbb{E}\|\Xi_t- \Xi_{s}\|^q\leq C_{q,T}(t-s)^{q/2},\quad \sup_{t\in [0,T]}\mathbb{E}|\Xi_t|^{q}\leq C_{q,T}.\label{Xiprocess}
\end{align}
Then for any  $0\leq s<t\leq T$ and $q\geq 1$, we have
$$
\mathbb{E}\left|\int^t_s \Xi_r h(\Xe(r),y^{\varepsilon}(r))\dd r\right|^q\leq C_{q,T,x_0,y_0}(t-s)^{q/2}
\varepsilon^{q/2},\quad \forall \varepsilon\in (0,1].$$
\end{lemma}
\begin{proof}

For any $0\leq s<t\leq T$ and $\delta=\delta(\varepsilon)>0$ that depend on $\varepsilon$ which will be chosen late, we have
\begin{align*}
\mathbb{E}\left|\int^t_s \Xi_r h(\Xe(r),y^{\varepsilon}(r)) \dd r\right|^q&\leq C_q\mathbb{E}\left|\int^t_s [\Xi_r h(\Xe(r),y^{\varepsilon}(r))- \Xi_{r(\delta)} h(\Xe(r(\delta)),y^{\varepsilon}(r))]\dd r\right|^q\\
&\quad+C_q\mathbb{E}\left|\int^t_s \Xi_{r(\delta)} h(\Xe(r(\delta)),y^{\varepsilon}(r)) \dd r\right|^q\\
&\leq  C_{q}\int^t_s\mathbb{E}|\Xi_r- \Xi_{r(\delta)}|^q|h(\Xe(r),y^{\varepsilon}(r))|^q \dd r (t-s)^{q-1}\\
&\quad+C_{q}\int^t_s\mathbb{E}|\Xi_{r(\delta)}|^q|h(\Xe(r),y^{\varepsilon}(r))-h(\Xe(r(\delta)),y^{\varepsilon}(r))|^q\dd  r (t-s)^{q-1}\\
&\quad+C_{q}\mathbb{E}\left|\int^t_s \Xi_{r(\delta)}h(\Xe(r(\delta)),y^{\varepsilon}(r))\dd r \right|^q\\
&\leq C_{q,T,x_0,y_0} \delta^{q/2}(t-s)^q+C_{q}\mathbb{E}\left|\int^t_s \Xi_{r(\delta)}h(\Xe(r(\delta)),y^{\varepsilon}(r)) \dd r\right|^q.
\end{align*}
If $t-s\leq \delta$, then it is easy to see
\begin{align*}
\mathbb{E}\left|\int^t_s \Xi_{r(\delta)}h(\Xe(r(\delta)),y^{\varepsilon}(r)) \dd r\right|^q&\leq (t-s)^{q-1}\int^t_s \mathbb{E}\left|\Xi_{r(\delta)}h(\Xe(r(\delta)),y^{\varepsilon}(r))\right|^q\dd r\\
&\leq C_{T,x_0,y_0,q} (t-s)^q \\
&\leq C_{T,x_0,y_0,q} (t-s)^{q/2}\delta^{q/2}.
\end{align*}
If $t-s> \delta$, then, by Proposition \ref{Poissoneq}, there exists a solution $\Theta(x,y)$ satisfying
\begin{align}
\mathcal{L}^{x}\Theta(x,\cdot)(y)
=-h(x,y),\quad
x\in\mathbb R^{n_1},\quad
y\in\mathbb R^{n_2}.\label{PE2}
\end{align}
Moreover, there exists $k\geq 0$ such that the following estimates hold:
\begin{align}
&|\Theta(x,y)|+\|\partial_y\Theta(x,y)\|+\|\partial^2_y\Theta(x,y)\|\le C(1+|x|^k)(1+|y|^k),\label{Phi1}\\
&|\partial_x\Theta(x,y)|\leq C(1+|x|^k)(1+|y|^{k+1}).\label{Phi2}
\end{align}
Thus, it follows
\begin{equation}\label{F5.4}
\begin{split}
\int^t_s&\Xi_{r(\delta)}h(\Xe(r(\delta)),y^{\varepsilon}(r)) \dd r\\&=\sum_{k=[s/\delta]+1}^{[t/\delta]-1}
\int_{k\delta}^{(k+1)\delta}\Xi_{k\delta}h(\Xe(k\delta),y^{\varepsilon}(s))\,\mathrm{d}s+\int_{t(\delta)}^t\Xi_{t(\delta)}
h(\Xe(t(\delta)),y^{\varepsilon}(s))\,\mathrm{d}s
\\&\quad+\int^{s(\delta)+\delta}_s\Xi_{s(\delta)}
h(\Xe(s(\delta)),y^{\varepsilon}(s))\,\mathrm{d}s\\
&=-\sum_{k=[s/\delta]+1}^{[t/\delta]-1}\Xi_{k\delta}
\int_{k\delta}^{(k+1)\delta}
\mathcal{L}^{\Xe(k\delta)}
\Theta(\Xe(k\delta),\cdot)
\bigl(y^{\varepsilon}(s)\bigr)\,\mathrm{d}s
\\&\quad+\int_{t(\delta)}^t\Xi_{t(\delta)}h(\Xe(t(\delta)),y^{\varepsilon}(s))\,\mathrm{d}s+\int^{s(\delta)+\delta}_s\Xi_{s(\delta)}
h(\Xe(s(\delta)),y^{\varepsilon}(s))\,\mathrm{d}s.
\end{split}
\end{equation}
On the other hand, by It\^o's formula on $\Theta(\Xe(k\delta),y^{\varepsilon}(\cdot))$ on time interval $[k\delta,(k+1)\delta]$, we obtain
\begin{equation*}
\begin{split}
\Theta\bigl(\Xe(k\delta),y^{\varepsilon}((k+1)\delta)\bigr)
&=\Theta\bigl(\Xe(k\delta),y^{\varepsilon}(k\delta)\bigr)
+\varepsilon^{-1}
\int_{k\delta}^{(k+1)\delta}
\mathcal{L}^{\Xe(s)}
\Theta(\Xe(k\delta),\cdot)
\bigl(y^{\varepsilon}(s)\bigr)\,\mathrm{d}s
\\&\quad+\varepsilon^{-1/2}
\int_{k\delta}^{(k+1)\delta}
\partial_y\Theta\bigl(\Xe(k\delta),y^{\varepsilon}(s)\bigr)
\cdot
g\bigl(\Xe(s),y^{\varepsilon}(s)\bigr)\,\mathrm{d}W(s),
\end{split}
\end{equation*}
which implies
\begin{equation}\label{F5.5}
\begin{split}
-\Xi_{k\delta}&\int_{k\delta}^{(k+1)\delta}
\mathcal{L}^{\Xe(k\delta)}
\Theta(\Xe(k\delta),\cdot)
\bigl(y^{\varepsilon}(s)\bigr)\,\mathrm{d}s\\
&=-\Xi_{k\delta}\int_{k\delta}^{(k+1)\delta}
\left(\mathcal{L}^{\Xe(k\delta)}-\mathcal{L}^{\Xe(s)}\right)
\Theta(\Xe(k\delta),\cdot)
\bigl(y^{\varepsilon}(s)\bigr)\,\mathrm{d}s\\
&\quad-\Xi_{k\delta}\int_{k\delta}^{(k+1)\delta}
\mathcal{L}^{\Xe(s)}
\Theta(\Xe(k\delta),\cdot)
\bigl(y^{\varepsilon}(s)\bigr)\,\mathrm{d}s\\
&=-\Xi_{k\delta}\int_{k\delta}^{(k+1)\delta}
\left(\mathcal{L}^{\Xe(k\delta)}-\mathcal{L}^{\Xe(s)}\right)
\Theta(\Xe(k\delta),\cdot)
\bigl(y^{\varepsilon}(s)\bigr)\,\mathrm{d}s\\
&\quad+\varepsilon\Bigl[\Xi_{k\delta}\Theta\bigl(\Xe(k\delta),y^{\varepsilon}(k\delta)\bigr)
-
\Xi_{k\delta}\Theta\bigl(\Xe(k\delta),y^{\varepsilon}((k+1)\delta)\bigr)
\Bigr]
\\&\quad+\sqrt{\varepsilon}
\Xi_{k\delta}\int_{k\delta}^{(k+1)\delta}
\partial_y\Theta\bigl(\Xe(k\delta),y^{\varepsilon}(s)\bigr)
\cdot
g\bigl(\Xe(s),y^{\varepsilon}(s)\bigr)\,\mathrm{d}W(s)
\\&=-\Xi_{k\delta}\int_{k\delta}^{(k+1)\delta}
\left(\mathcal{L}^{\Xe(s(\delta))}-\mathcal{L}^{\Xe(s)}\right)
\Theta(\Xe(k\delta),\cdot)
\bigl(y^{\varepsilon}(s)\bigr)\,\mathrm{d}s\\
&\quad+\varepsilon
\Bigl[\Xi_{k\delta}\Theta\bigl(\Xe(k\delta),y^{\varepsilon}(k\delta)\bigr)
-
\Xi_{(k+1)\delta}\Theta\bigl(\Xe((k+1)\delta),y^{\varepsilon}((k+1)\delta)\bigr)
\Bigr]
\\&\quad+\varepsilon
\Bigl[\Xi_{(k+1)\delta}\Theta\bigl(\Xe((k+1)\delta),y^{\varepsilon}((k+1)\delta)\bigr)
-
\Xi_{k\delta}\Theta\bigl(\Xe(k\delta),y^{\varepsilon}((k+1)\delta)\bigr)
\Bigr]
\\&\quad+\sqrt{\varepsilon}
\Xi_{k\delta}\int_{k\delta}^{(k+1)\delta}
\partial_y\Theta\bigl(\Xe(s(\delta)),y^{\varepsilon}(s)\bigr)
\cdot
g\bigl(\Xe(s),y^{\varepsilon}(s)\bigr)\,\mathrm{d}W(s).
\end{split}
\end{equation}
Combining \eqref{F5.4} and \eqref{F5.5}, we obtain that for any $q\geq 1$,
\begin{equation*}
\begin{split}
\mathbb{E}&\left[\left|\int^t_s \Xi_{r(\delta)}h(\Xe(r(\delta)),y^{\varepsilon}(r))\dd r\right|^q\right]
\\
&\leq C_{q}\mathbb E\left[\left|\sum_{k=[s/\delta]+1}^{[t/\delta]-1}\int_{k\delta}^{(k+1)\delta}
\Xi_{s(\delta)}\left(\mathcal{L}^{\Xe(s(\delta))}-\mathcal{L}^{\Xe(s)}\right)
\Theta(\Xe(k\delta),\cdot)
\bigl(y^{\varepsilon}(s)\bigr)\,\mathrm{d}s\right|^q\right] \\
&\quad+C_{q}\varepsilon^q\mathbb E\left[\left|\sum_{k=[s/\delta]+1}^{[t/\delta]-1}
\Bigl[\Xi_{k\delta}\Theta\bigl(\Xe(k\delta),y^{\varepsilon}(k\delta)\bigr)
-
\Xi_{(k+1)\delta}\Theta\bigl(\Xe((k+1)\delta),y^{\varepsilon}((k+1)\delta)\bigr)
\Bigr]\right|^{q}\right]
\\&\quad+C_{q}\varepsilon^q\mathbb E\left[\left|
\sum_{k=[s/\delta]+1}^{[t/\delta]-1}
\Bigl[\Xi_{(k+1)\delta}\Theta\bigl(\Xe((k+1)\delta),y^{\varepsilon}((k+1)\delta)\bigr)
-
\Xi_{k\delta}\Theta\bigl(\Xe(k\delta),y^{\varepsilon}((k+1)\delta)\bigr)
\Bigr]\right|^{q}\right]
\\&\quad+C_{q}\varepsilon^{q/2}\mathbb E\left[\left|\sum_{k=[s/\delta]+1}^{[t/\delta]-1}\int_{k\delta}^{(k+1)\delta}
\Xi_{s(\delta)}\partial_y\Theta\bigl(\Xe(s(\delta)),y^{\varepsilon}(s)\bigr)
\cdot g\bigl(\Xe(s),y^{\varepsilon}(s)\bigr)\,\mathrm{d}W(s)\right|^{q}\right]
\\&\quad+C_{q}\mathbb E\left[\left|\int_{t(\delta)}^t \Xi_{t(\delta)}h(\Xe(t(\delta)),y^{\varepsilon}(s))
\,\mathrm{d}s\right|^{q}\right]
\\&\quad+C_{q}\mathbb E\left[\left|\int^{s(\delta)+\delta}_s\Xi_{s(\delta)}h(\Xe(s(\delta)),y^{\varepsilon}(s))
\,\mathrm{d}s\right|^{q}\right]\\
&=:\sum_{i=1}^{6}J_{i}.
\end{split}
\end{equation*}
For $J_1$, by \eqref{Phi1} and \eqref{app:eq:X-increment-p}, we have
\begin{equation*}
\begin{split}
J_1&\leq C_{q}(t-s)^{q-1}\int_{s(\delta)+\delta}^{t(\delta)}\mathbb{E}|\Xi_{s(\delta)}\left(\mathcal{L}^{\Xe(s(\delta))}-\mathcal{L}^{\Xe(s)}\right)
\Theta(\Xe(k\delta),\cdot)
\bigl(y^{\varepsilon}(s)\bigr)|^q\,\mathrm{d}s
\\
&\leq C_{q}(t-s)^{q-1}\int_{s(\delta)+\delta}^{t(\delta)}\left(\mathbb{E}|\Xi_{s(\delta)}|^{2q}\right)^{1/2}\Big(\E \big|[f(\Xe(s(\delta)),y^{\varepsilon}(s))-f(\Xe(s),y^{\varepsilon}(s))]\cdot \partial_y\Theta(\Xe(k\delta),y^{\varepsilon}(s))\\
&\quad +\frac{1}{2}\text{Tr}\left[ [(gg^{\ast})(\Xe(s(\delta)),y^{\varepsilon}(s))-(gg^{\ast})(\Xe(s),y^{\varepsilon}(s))]\cdot \partial_y^2 \Theta(\Xe(k\delta),y^{\varepsilon}(s))\right]\big|^{2q}\Big)^{1/2}\dd s\\
&\leq C_{q,T,x_0,y_0}\delta ^{q(1-\alpha)}(t-s)^{q}.
\end{split}
\end{equation*}
For $J_2$, using \eqref{IncrY}, \eqref{Phi1} and \eqref{Phi2}, we get
\begin{equation*}
\begin{split}
J_2&\leq  C\varepsilon^{q} \mathbb{E}\left[\Big|\Xi_{([s/\delta]+1)\delta}\Theta(\Xe(([s/\delta]+1)\delta),y^{\varepsilon}(([s/\delta]+1)\delta))
-\Xi_{[t/\delta]\delta}\Theta\bigl(\Xe([t/\delta]\delta),y^{\varepsilon}([t/\delta]\delta)\bigr)\Big|^q\right]\\
&\leq C_{q}\varepsilon^{q} \mathbb{E}\left[\Big|(\Xi_{([s/\delta]+1)\delta}-\Xi_{[t/\delta]\delta})\Theta(\Xe(([s/\delta]+1)\delta),y^{\varepsilon}(([s/\delta]+1)\delta))\Big|^q\right]\\
&\quad+C_{q}\varepsilon^{q} \mathbb{E}\left[\Big|\Xi_{[t/\delta]\delta}[\Theta(\Xe(([s/\delta]+1)\delta),y^{\varepsilon}([s/\delta]\delta))
-\Theta(\Xe([t/\delta]\delta),y^{\varepsilon}(([t/\delta]+1)\delta))]\Big|^q\right]\\
&\leq  C_{q,T,x_0,y_0}\varepsilon^{q}\left[(t-s)^{q/2}+(t-s)^{q(1-\alpha)}+(t-s)^{q/2}/\varepsilon^{q/2}\right].
\end{split}
\end{equation*}
Similarly, by Lemma \ref{X-increment-p} and note that $\alpha<1/2$,
\begin{equation*}
\begin{split}
J_3&\leq \left[(t-s)/\delta\right]^q\varepsilon^{q}\max\limits_{k=[s/\delta]+1,\ldots,[t/\delta]-1}\mathbb E\left[\Big|\Xi_{(k+1)\delta}\Theta\bigl(\Xe((k+1)\delta),y^{\varepsilon}((k+1)\delta)\bigr)\right.\\
&\quad\quad\quad\quad\qquad\quad\quad\left.-\Xi_{k\delta}\Theta\bigl(\Xe(k\delta),y^{\varepsilon}((k+1)\delta)\bigr)\Big|^{q}\right]
\\&\leq C_{T,|x_0|,|y_0|,q}[(t-s)/\delta]^q\varepsilon^{q}(\delta^{q/2}+\delta^{q(1-\alpha)})
\\&\leq C_{q,T,x_0,y_0}\varepsilon^{q}\delta^{-q/2}(t-s)^q.
\end{split}
\end{equation*}
For $J_4$, using the \text{Burkholder-Davis-Gundy} inequality, \eqref{Phi1} and Assumption \ref{assp2}, we get
\begin{equation*}
\begin{split}
J_4&\leq C_{q}\varepsilon^{q/2}\mathbb E\left[\left|\int_{s(\delta)+\delta}^{t(\delta)}\Xi_{s(\delta)}\partial_y\Theta\bigl(\Xe(s(\delta)),y^{\varepsilon}(s)\bigr)
\cdot g\bigl(\Xe(s),y^{\varepsilon}(s)\bigr)\,\mathrm{d}W(s)\right|^{q}\right]
\\&\leq C_{q}\varepsilon^{q/2}(t-s)^{(q-2)/2}\int_{s(\delta)+\delta}^{t(\delta)}\mathbb E\left(|\Xi_{s(\delta)}|^q\|\partial_y\Theta\bigl(\Xe(s(\delta)),y^{\varepsilon}(s)\bigr)\|^{q}\|g\bigl(\Xe(s),y^{\varepsilon}(s)\bigr)\|^{q}\right)\mathrm{d}s
\\&\leq C_{q,T,x_0,y_0}\varepsilon ^{q/2}(t-s)^{q/2}.
\end{split}
\end{equation*}
For $J_5$, note that $t-s> \delta$, we get
\begin{equation*}
\begin{split}
J_5\leq C_{q}\delta^{q-1}\int_{t(\delta)}^{t}\mathbb E\left[\left|\Xi_{t(\delta)}h(\Xe(t(\delta)),y^{\varepsilon}(s))\right|^{q}\right]\mathrm{d}s
\leq C_{q,T,x_0,y_0}\delta^{q/2}(t-s)^{q/2}.
\end{split}
\end{equation*}
Similarly, we have
\begin{equation*}
J_6\leq C_{q,T,x_0,y_0}\delta^{q/2}(t-s)^{q/2}.
\end{equation*}
Combining these together and note that $\alpha\in (1-H,\eta/2)$ and taking $\delta=\varepsilon$, we can easily obtain the result.
\end{proof}


The following lemma  converts
increment moment estimates into moment
estimates in  $C^{\rho}([0,T];\R^{n_1})$, which will be used frequently in this paper.
\begin{lemma}\label{liftlemma}
Let $\{V_t\}_{t\geq 0}$ be a matrix-valued stochastic process such that $V_0=0$. Suppose that there exist $\gamma\in (0,1]$ and $a>0$ such that for any $q\geq 1$ and $0\leq s<t\leq T$,
\[
\E|V_t-V_s|^q\le C_{q,T} a^q|t-s|^{\gamma q}.
\]
Then, for any $0<\rho<\gamma$ and $q\ge1$,
\begin{equation}
\E\norm{V}_{\rho,T}^q\le C_{q,\rho,\gamma,T}a^q.
\label{eq:momentlift}
\end{equation}
\end{lemma}
\begin{proof}
For any $0<\rho<\gamma$, choose $q$ large enough such that $\theta:=\rho+1/q<\gamma$. Then by \cite[Theorem 8.2]{di2012hitchhikers}, we have
\begin{align*}
\E\norm{V}_{\rho,T}^q
&\le C\left(\int_0^T\E|V_t|^q\,\dd t+
\int_0^T\!\int_0^T\frac{\E|V_t-V_s|^q}{|t-s|^{1+\theta q}}\,\dd s\,\dd t\right)\\
&\le Ca^q\left(\int_0^T t^{\gamma q}\,\dd t+
\int_0^T\!\int_0^T|t-s|^{(\gamma-\theta)q-1}\,\dd s\,\dd t\right)
\le C_{q,\rho,\gamma,T} a^q.
\end{align*}
The double integral is finite because $\gamma>\theta$. The H\"{o}lder inequality implies \eqref{eq:momentlift} holds for any $q\geq 1$. The proof is complete.
\end{proof}

As a consequence of Lemmas \ref{lemma 5.1} and \ref{liftlemma}, one has
the following fluctuation estimates in the space $C^{\rho}([0,T];\R^{n_1})$, which plays an important role in the proof of the main theorem.
\begin{proposition}[\textbf{Fluctuation estimates}]\label{lem:fractional-sobolev-control}
Under the same conditions in Lemma \ref{lemma 5.1}.
Then  for any $T>0$, $q\geq 1$ and $0<\rho<1/2$
\begin{equation*}
\E \Bigg[\Bigg\|\int_0^{\cdot}\Xi_s h(x^{\varepsilon}(s),y^{\varepsilon}(s))\dd s
\Bigg\|_{\rho,T}^{q}\Bigg]\le C_{q,T,x_0,y_0}\varepsilon^{q/2},\quad \varepsilon\in(0,1].
\end{equation*}
\end{proposition}

\subsection{Proof of Theorem \ref{averageth}} Now, we first establish the well-posedness of the solution of the averaged equation.
\begin{lemma}
\label{lem:averaged-existence-moment}
Suppose that Assumptions \ref{assp1} and  \ref{assp2} hold.
Then \eqref{eq:averaged-equation} admits a unique strong solution $\{\bar x(t)\}_{t\geq 0}$. Moreover, for any $T>0$, $q\ge1$ and $\alpha\in (1-H,\frac{\eta}{\eta+1})$, we have
\begin{equation}\label{app:eq:Xhat-Xbar-moment}
    \mathbb E\|\bar x\|_{\alpha,\infty,T}^q\le C_{q,\alpha,T,x_0}.
\end{equation}
\end{lemma}

\begin{proof}
Using condition \eqref{app:eq:p-difference-dissipation}, it is easy to prove for any $x_1,x_2\in\mathbb R^{n_1}$ and $y_0\in\mathbb R^{n_2}$, we have 
\begin{equation}\label{eq:frozen-x-stability}
\sup_{t\geq 0}\mathbb E|y^{x_1,y_{0}}(t)-y^{x_2,y_{0}}(t)|^2
\le C|x_1-x_2|^2.
\end{equation}
Then by the global Lipschitz continuity and linear growth of $b$, for every $t>0$, we have
\begin{align*}
|\bar b(x_1)-\bar b(x_2)|
&\le \left|\bar b(x_1)-\mathbb E b(x_1,y^{x_1,y_{0}}(t))\right|
+\left|\mathbb E b(x_2,y^{x_2,y_{0}}(t))-\bar b(x_2)\right|\\
&\quad+\left|\mathbb E b(x_1,y^{x_1,y_{0}}(t))-\mathbb E b(x_2,y^{x_2,y_{0}}(t))\right|
\\
&\le (1+|x_1|+|x_2|)(1+|y_0|)e^{-\lambda t}+C\left(\mathbb E|y^{x_1,y_{0}}(t)-y^{x_2,y_{0}}(t)|^2\right)^{1/2}\\
&\le (1+|x_1|+|x_2|)(1+|y_0|)e^{-\lambda t}+|x_1-x_2|,
\end{align*}
where we also use \eqref{eq:exp-erg} and \eqref{eq:frozen-x-stability} in the second and third inequalities, respectively. Then letting $t\to\infty$, we obtain
\begin{equation}\label{eq:barb-global-lip}
    |\bar b(x_1)-\bar b(x_2)|\le C|x_1-x_2|.
\end{equation}
Thus $\bar b$ is globally Lipschitz, and together with the assumed regularity of $\sigma$, this ensures, by  \cite[Theorem 2.1]{NualartRascanu2002},  that \eqref{eq:averaged-equation} adimts a unique solution and \eqref{app:eq:Xhat-Xbar-moment} holds. 
\end{proof}
\begin{remark}\label{remark5.5}
Note that for any $y\in\R^{n_2}$, 
$$\bar{b}(x)=\int_{\R^{n_2}}b(x,y)\mu^x(\dd y)=\lim_{t\to \infty}P^x_t b(x,\cdot)(y).$$
Since $P^x_t b(x,\cdot)(y)$ is differentiable in $x$, moreover, by \eqref{partialxP} and $b \in C_b^{1,1}(\mathbb{R}^{n_{1}}\times\R^{n_2}; \mathbb{R}^{n_{1}})$, we get for any $t\geq 1$ and $R>0$ 
\begin{align*}
\sup_{t_0\geq 0}\sup_{|x|\leq R}\left\|\partial_x\left[P^x_{t+t_0} b(x,\cdot)(y)\right]-\partial_x\left[P^x_{t} b(x,\cdot)(y)\right]\right\|
\leq  C_{R}(1+|y|^{k}) (1+t)e^{-\lambda t}.
\end{align*}
This yields that $\partial_x[P^{x}_{t}b(x,\cdot)(y)]$ is a Cauchy sequence on any compact set of $x$. Hence, $\bar{b}(x)$ is differentiable in $x$ and 
$$\nabla\bar{b}(x)=\lim_{t\to \infty}\partial_x\left[P^x_t b(x,\cdot)(y)\right].$$
Thus \eqref{eq:barb-global-lip} implies $\|\nabla\bar b\|_{\infty}$ is finite. 
\end{remark}

The next lemma gives an estimate of the solutions to the linear Young equations, which plays an important role in the proof of the averaging principle and the numerical approximation. The main idea of the proof is inspired by \cite[Lemma 3.1]{HuLiuNualart2016}.

\begin{lemma}\label{lem:A3}
Suppose Assumptions \ref{assp1} and Assumption \ref{assp2} hold, and the $n_1\times n_1$ matrices $\Gamma^{\varepsilon},\Lambda^{\varepsilon}$ solve the linear Young equations
\begin{align}
\begin{aligned}\label{eq:fund}
&\Gamma^{\varepsilon}_t=I_{n_1\times n_1}+\int_0^t U^{1,\varepsilon}_s\Gamma^{\varepsilon}_s\,\dd s
+\int_0^t U^{2,\varepsilon}_s\Gamma^{\varepsilon}_s\,\dd B^{\scriptscriptstyle H}(s),\\
&\Lambda^{\varepsilon}_t=I_{n_1\times n_1}-\int_0^t\Lambda^{\varepsilon}_s U^{1,\varepsilon}_s\,\dd s
-\int_0^t\Lambda^{\varepsilon}_s U^{2,\varepsilon}_s\,\dd B^{\scriptscriptstyle H}(s),
\end{aligned}
\end{align}
where $I_{n_1\times n_1}$ is the identity matrix and
\[
U^{1,\varepsilon}_s=U^{1}\bigl(x^{\varepsilon}(s),\bar{x}(s)\bigr),
\qquad
U^{2,\varepsilon}_s=U^{2}\bigl(x^{\varepsilon}(s),\bar{x}(s)\bigr),
\]
with measurable functions $U^{1}, U^{2}: \R^{n_1}\times \R^{n_1}\to \R^{n_1\times n_1}$ satisfying
\begin{align}
&\sup_{x,x'\in\R^{n_1}}\left[\|U^{1}(x,x')\|+\|U^{2}(x,x')\|\right]\le C,\label{eq:U-hyp0}\\
&\left|U^{2}(x,\bar x)-U^{2}(x',\bar x')\right|
\le C\bigl(\abs{x-x'}+\abs{\bar x-\bar x'}\bigr)^{\eta}.\label{eq:U-hyp}
\end{align}
Then for every $1/2<\gamma<H$ and $q\ge1$,
\begin{equation}\label{eq:A3-main}
\sup_{0<\eps\le1}
\E\Bigl[\norm{\Gamma^{\varepsilon}}_{\gamma,T}^{q}+\norm{\Lambda^{\varepsilon}}_{\gamma,T}^{q}\Bigr]
\le C_{q,\gamma,T}.
\end{equation}
Moreover, $\Lambda^{\varepsilon}_t\Gamma^{\varepsilon}_t=\Gamma^{\varepsilon}_t\Lambda^{\varepsilon}_t=I_{n_1\times n_1}$ for all $t\in[0,T]$.
\end{lemma}
\begin{proof}  Fix $\gamma\in(1/2,H)$ and $1-H<\eta/2$ implies $H(1+\eta)>1$, thus choose
\[
\max\Bigl\{\gamma,\ \frac{1}{1+\eta}\Bigr\}<\beta<H,
\qquad r>1\ \text{with}\ \beta\Bigl(1-\frac1r\Bigr)>\gamma .
\]
 For each sample path, define
\begin{equation}\label{eq:omega}
\omega(s,t)\coloneqq
\bigl(1+\norm{\BH}_{C^{\beta}}^{1/\beta}\bigr)(t-s)
+\int_s^t\bigl(\abs{b(x^{\varepsilon}(u),y^{\varepsilon}(u))}+\abs{\bbar(\bar{x}(u))}\bigr)\,du,
\qquad 0\le s\le t\le T .
\end{equation}
Obviously, $\omega(s,t)=\omega(s,r)+\omega(r,t)$ and it holds that
\begin{equation}\label{eq:omega-BH}
\abs{\BH(t)-\BH(s)}\le\omega(s,t)^{\beta},
\qquad
\Bigl|\int_s^t b(x^{\varepsilon}(u),y^{\varepsilon}(u))\,\dd u\Bigr|
+\Bigl|\int_s^t \bar{b}(\bar{x}(u))\,\dd u\Bigr|
\le\omega(s,t),
\end{equation}
in particular $t-s\le\omega(s,t)$. For any interval $I\subset [0,T]$, define the seminorm
\[
[h]_{\theta;\omega,I}
\coloneqq\sup_{u<v\in I}\frac{\abs{h_v-h_u}}{\omega(u,v)^{\theta}} .
\]
The time change $t\mapsto\omega(0,t)$, applied pathwise, turns the classical
Young--Lo\`eve inequality (see e.g. \cite{young1936inequality}) into
\begin{equation}\label{eq:YL}
\Bigl|\int_u^v h_z\,d\BH(z)-h_u\bigl(\BH(v)-\BH(u)\bigr)\Bigr|
\le C_{\theta,\beta}\,[h]_{\theta;\omega,I}\,\omega(u,v)^{\theta+\beta},
\qquad \theta+\beta>1 .
\end{equation}

Next, we will finish the proof by three steps.

\textbf{Step 1 (local pathwise estimates).} Fix an interval $I=[a,b]$ with $\omega(a,b)\le\delta\le1$, where $\delta>0$ is
a deterministic constant to be chosen below. 
For any $u<v$ in $I$, note that $[\sigma(x^{\varepsilon})]_{\beta;\omega,I}\le
\norm{\nabla\sigma}_{\infty}[x^{\varepsilon}]_{\beta;\omega,I}$, then using  \eqref{eq:omega-BH} and \eqref{eq:YL} with
$\theta=\beta$, we get
\begin{align*}
\abs{x^{\varepsilon}(v)-x^{\varepsilon}(u)}
&\leq  \Bigl|\int_u^v b(x^{\varepsilon}(s),y^{\varepsilon}(s))\,\dd s\Bigr|+\left|\int^{v}_{u} \sigma (x^{\varepsilon}_s)\dd  B^{H}(s)\right|\\
&\le\omega(u,v)+C\omega(u,v)^{\beta}+C[x^{\varepsilon}]_{\beta;\omega,I}\,\omega(u,v)^{2\beta}.
\end{align*}
Similarly, we have
\begin{align*}
\abs{\bar{x}(v)-\bar{x}(u)}
&\le\omega(u,v)+C\omega(u,v)^{\beta}+C[\bar{x}]_{\beta;\omega,I}\,\omega(u,v)^{2\beta}.
\end{align*}
Dividing by $\omega(u,v)^{\beta}$ on both sides above, then taking supremum and choosing $\delta$ small enough such that
$C\delta^{\beta}\le1/2$, we finally obtain
\begin{equation}\label{eq:slow-sem}
[x^{\varepsilon}]_{\beta;\omega,I}+[\bar{x}]_{\beta;\omega,I}\le C ,
\end{equation}
where $C$ and $\delta$ depend only on the coefficient bounds and $\beta,T$.

By \eqref{eq:U-hyp} and \eqref{eq:slow-sem}, for any $u<v$ in $I$,
\[
\abs{U^{2,\varepsilon}_v-U^{2,\varepsilon}_u}
\le C\bigl(\abs{x^{\varepsilon}(v)-x^{\varepsilon}(u)}+\abs{\bar{x}(v)-\bar{x}(u)}\bigr)^{\eta}
\le C\omega(u,v)^{\eta\beta},
\]
which yields
\begin{equation}\label{eq:U-reg}
[U^{2,\varepsilon}]_{\eta\beta;\omega,I}\le C ,
\end{equation}
and $\beta+\eta\beta>1$ by the choice of $\beta$.

Let $M$ denote either $\Gamma^{\varepsilon}$ or $(\Lambda^{\varepsilon})^{\top}$. Transposing the equation
for $\Lambda^{\varepsilon}$ in \eqref{eq:fund} shows that in both cases
\[
M_t=M_a+\int_a^t A_z M_z\,\dd z+\int_a^t B_z M_z\,\dd B^{H}(z),
\]
with $(A,B)=(U^{1,\varepsilon},U^{2,\varepsilon})$ for $M=\Gamma^{\varepsilon}$ and
$(A,B)=\bigl(-(U^{1,\varepsilon})^{\top},-(U^{2,\varepsilon})^{\top}\bigr)$ for
$M=(\Lambda^{\varepsilon})^{\top}$; in both cases \eqref{eq:U-reg} and \eqref{eq:U-hyp0} imply
$\norm{A}_{\infty}+\norm{B}_{\infty}\le C$ and
$[B]_{\eta\beta;\omega,I}\le C$. 
Note that for any $u<v$ in $I$, 
$$
\left|\int_u^v A_z M_z\,\dd z\right|\leq C\norm{M}_{\infty;I}\omega(u,v)
$$
and
\[
\abs{B_vM_v-B_uM_u}
\le C\norm{M}_{\infty;I}\omega(u,v)^{\eta\beta}+C[M]_{\beta;\omega,I}\,\omega(u,v)^{\beta}.
\]
Applying \eqref{eq:YL} again, it follows
\begin{equation*}
\abs{M_v-M_u}
\le C\norm{M}_{\infty;I}\bigl[\omega(u,v)+\omega(u,v)^{\beta}+\omega(u,v)^{(1+\eta)\beta}\bigr]
+C[M]_{\beta;\omega,I}\,\omega(u,v)^{2\beta},
\end{equation*}
which implies
\[
[M]_{\beta;\omega,I}\le C\norm{M}_{\infty;I}\bigl(\delta^{1-\beta}+1+\delta^{\eta\beta}\bigr)+C\delta^{\beta}[M]_{\beta;\omega,I} .
\]
Taking $\delta$ small enough such that $[M]_{\beta;\omega,I}\le C\norm{M}_{\infty;I}$, and then
$\norm{M}_{\infty;I}\le\abs{M_a}+\delta^{\beta}[M]_{\beta;\omega,I}$ yields
$\norm{M}_{\infty;I}\le\abs{M_a}+C\delta^{\beta}\norm{M}_{\infty;I}$. Taking $\delta$ small enough  once more so that
$C\delta^{\beta}\le1/2$, we conclude
\begin{equation}\label{eq:local-M}
\norm{M}_{\infty;I}\le2\abs{M_a}\quad\text{ and}
\quad
[M]_{\beta;\omega,I}\le C\abs{M_a}.
\end{equation}

\medskip
\textbf{Step 2 (global pathwise estimates).} In this step, we mainly estimate $M$ on the interval $[0,T]$, that is, to estimate $\|M\|_{\gamma,T}$. 
Since $t\mapsto\omega(0,t)$ is continuous and strictly increasing, $[0,T]$
can be divided into $N\le1+\omega(0,T)/\delta$ consecutive intervals $\{I_i\}_{1\leq i\leq N}$ with $\omega(I_i)\leq\delta$, with equality except possibly on the last interval. Iterating \eqref{eq:local-M}
from $M_0=I$ gives
\begin{align}
\norm{M}_{\infty}\le C2^{N}\le C\exp\{C\omega(0,T)\}.\label{UniformM}
\end{align}
For any $s<t$ in $[0,T]$, if $\omega(s,t)\le\delta$, \eqref{eq:local-M} and \eqref{UniformM} imply
$$\abs{M_t-M_s}\le C\norm{M}_{\infty}\omega(s,t)^{\beta}\leq C\exp\{C\omega(0,T)\}\omega(s,t)^{\beta};$$
and if $\omega(s,t)>\delta$, then
\begin{align*}
\abs{M_t-M_s}\le2\norm{M}_{\infty}\le2\delta^{-\beta}\norm{M}_{\infty}\omega(s,t)^{\beta}.
\end{align*}
Thus in both cases,
\begin{equation}\label{eq:global-M}
\norm{M}_{\infty}\le Ce^{C\omega(0,T)},
\qquad
\abs{M_t-M_s}\le Ce^{C\omega(0,T)}\omega(s,t)^{\beta}\le C\exp\{C\omega(0,T)\}\omega(s,t)^{\beta},
\end{equation}
where we use the fact that $\delta$ is a small enough constant.

Next, we are going to estimate $\omega(0,T)$. Iterating \eqref{eq:slow-sem} over the
same partition, each interval contributing at most $C\delta^{\beta}$ to the
increment of either slow path, gives
\begin{equation}\label{eq:slow-lin}
\abs{x^{\varepsilon}(t)}+\abs{\bar{x}(t)}\le C\bigl(1+\omega(0,t)\bigr).
\end{equation}
By the definition of $\omega(0,t)$ in \eqref{eq:omega}, we get 
\[
\frac{\dd }{\dd t}\omega(0,t)
\le C\Bigl(1+\norm{\BH}_{C^{\beta}}^{1/\beta}+\omega(0,t)+\abs{y^{\varepsilon}(t)}\Bigr).
\]
Then Gronwall's inequality yields
\begin{equation}\label{eq:omega-T}
\omega(0,T)
\le C_T\Bigl(1+\norm{\BH}_{C^{\beta}}^{1/\beta}
+\int_0^T\abs{y^{\varepsilon}(u)}\,\dd u\Bigr).
\end{equation}
Inserting \eqref{eq:slow-lin} and \eqref{eq:omega-T} into \eqref{eq:omega}, then using H\"older's inequality
\begin{align}
\int_s^t\abs{y^{\varepsilon}(u)}du\le\left[\int^T_0 |y^{\varepsilon}(u)|^r du\right]^{1/r} (t-s)^{1-1/r}
=: \|y^{\varepsilon}\|_{L^r(0,T)}(t-s)^{1-1/r},
\end{align}
which implies
\begin{equation}\label{eq:omega-st}
\omega(s,t)\le
C_T\Bigl(1+\norm{\BH}_{C^{\beta}}^{1/\beta}+\norm{y^{\varepsilon}}_{L^{r}(0,T)}\Bigr)
(t-s)^{1-1/r}.
\end{equation}
Combining \eqref{eq:global-M}--\eqref{eq:omega-st} and using
$\beta(1-1/r)>\gamma$, we obtain
\begin{equation}\label{eq:pathwise-Cgamma}
\norm{\Gamma^{\varepsilon}}_{\gamma,T}+\norm{\Lambda^{\varepsilon}}_{\gamma,T}
\le C\exp\Bigl(C\Bigl(1+\norm{\BH}_{C^{\beta}}^{1/\beta}
+\int_0^T\abs{y^{\varepsilon}(u)}\dd u\Bigr)\Bigr)
\Bigl[1+\Bigl(1+\norm{\BH}_{C^{\beta}}^{1/\beta}
+\norm{y^{\varepsilon}}_{L^{r}(0,T)}\Bigr)^{\beta}\Bigr].
\end{equation}

\medskip
\textbf{Step 3 (uniform exponential moment estimates of $y^{\varepsilon}$).}
Recall the generator $\mathcal{L}^x$ of the frozen equation, denote $\phi_a(y)=e^{a|y|^{2}}$, Remark \ref{remark3} yields that
\[
\mathcal{L}^x \phi_a(y)
=\phi_a(y)\Bigl[2a\langle y, f(x,y)\rangle+a\norm{g(x,y)}^{2}
+2a^{2}\abs{g^{\top}(x,y)\cdot y}^{2}\Bigr]
\le-\kappa \phi_a(y)+K
\]
for some $\kappa,K>0$, provided $a>0$ is small enough. It\^o's formula applied
to the fast equation, we have
\begin{equation*}
\sup_{\varepsilon\in (0,1]}\sup_{t\le T}\E\,e^{a\abs{y^{\varepsilon}(t)}^{2}}<\infty .
\end{equation*}
Jensen's inequality implies for any $\lambda>0$,
$$
\exp\left(\lambda \int^T_0 |y^{\varepsilon}(u)|du\right)\leq \frac{1}{T}\int^T_0 e^{\lambda T|y^{\varepsilon}(u)|}du,
$$
which together with
$\lambda T\abs{y}\le a\abs{y}^{2}+\lambda^{2}T^{2}/(4a)$, we have 
\begin{equation}\label{eq:uniform-moments}
\sup_{\varepsilon\in (0,1]}\E\,\exp\Bigl(\lambda\int_0^T\abs{y^{\varepsilon}(u)}\dd u\Bigr)<\infty,
\qquad
\sup_{\varepsilon\in (0,1]}\E\norm{y^{\varepsilon}}_{L^{r}(0,T)}^{q}<\infty
\quad\text{for every }\lambda,q>0 .
\end{equation}
Since $\beta>1/2$ implies $1/\beta<2$, Fernique's theorem implies
$$\E\,e^{\lambda\norm{\BH}_{C^{\beta}}^{1/\beta}}<\infty,\quad \forall\lambda>0.$$
 Taking the $q$th moment in \eqref{eq:pathwise-Cgamma} and applying H\"older's
inequality with \eqref{eq:uniform-moments} proves \eqref{eq:A3-main}.

Finally, the Young product rule applied to \eqref{eq:fund} gives
$d(\Lambda^{\varepsilon}\Gamma^{\varepsilon})=d(\Gamma^{\varepsilon}\Lambda^{\varepsilon})=0$, hence $\Lambda^{\varepsilon}_t\Gamma^{\varepsilon}_t=\Gamma^{\varepsilon}_t\Lambda^{\varepsilon}_t=I_{n_1\times n_1}$.
\end{proof}

Now, we are in a position to prove our first main result.
\begin{proof}[Proof of Theorem \ref{averageth}]
Recall \eqref{eq:system} and \eqref{eq:averaged-equation}. Define
\[Z^{\varepsilon}_t = x^\varepsilon(t)-\bar x(t).\]
Then it is easy to see
\begin{align*}
Z^{\varepsilon}_t&=\int_0^t\left[b\bigl(x^\varepsilon(s),y^\varepsilon(s)\bigr)-\bar b\bigl(\bar x(s)\bigr)\right]\dd s
+\int_0^t\left[\sigma\bigl(x^\varepsilon(s)\bigr)-\sigma\bigl(\bar x(s)\bigr)\right]\dd B^{\scriptscriptstyle H}(s)\\
&=A^{\varepsilon}_t
+\int_0^t\left[\bar b\bigl(x^\varepsilon(s)\bigr)-\bar b\bigl(\bar x(s)\bigr)\right]\dd s+\int_0^t\left[\sigma\bigl(x^\varepsilon(s)\bigr)-\sigma\bigl(\bar x(s)\bigr)\right]\dd B^{\scriptscriptstyle H}(s),
\end{align*}
where
\begin{align*}
A^{\varepsilon}_t:=\int_0^t\left[b\bigl(x^\varepsilon(s),y^\varepsilon(s)\bigr)-\bar b\bigl(x^\varepsilon(s)\bigr)\right]\dd s.
\end{align*}
Inspired by \cite{HuLiuNualart2016}, $Z^{\varepsilon}_t$ can be reduced to a linear Young equation, that is,
\[
Z^{\varepsilon}_t=A^{\varepsilon}_t+\int_0^t U_s^{1,\varepsilon} Z^{\varepsilon}_s\dd s+\int_0^t U_s^{2,\varepsilon}Z^{\varepsilon}_s\dd B^{\scriptscriptstyle H}(s),
\]
where
\begin{align*}
 U_s^{1,\varepsilon}
 :=\int_0^1\nabla\bar b(\bar x(s)+\theta Z^{\varepsilon}_s)\dd\theta,\quad
 U_s^{2,\varepsilon}
 :=\int_0^1\nabla\sigma(\bar x(s)+\theta Z^{\varepsilon}_s)\dd\theta.
\end{align*}
Let $\Phi^{\varepsilon}$ and $\Psi^{\varepsilon}$ denote the unique solutions of the following two linear equations, respectively,
\begin{align}
 \Phi^{\varepsilon}_t&=I_{n_1\times n_1}+\int_0^tU_s^{1,\varepsilon}\Phi^{\varepsilon}_s\dd s
+\int_0^tU_s^{2,\varepsilon}\Phi^{\varepsilon}_s\dd B^{\scriptscriptstyle H}(s),
\label{app:eq:Phi}\\
 \Psi^{\varepsilon}_t&=I_{n_1\times n_1}-\int_0^t\Psi^{\varepsilon}_sU_s^{1,\varepsilon}\dd s
 -\int_0^t\Psi^{\varepsilon}_sU_s^{2,\varepsilon}\dd B^{\scriptscriptstyle H}(s).
\label{app:eq:Psi}
\end{align}
Note that 
\begin{align*}
 U_s^{1,\varepsilon}
 =U^1(x^{\varepsilon}(s),\bar{x}(s)),\quad
 U_s^{2,\varepsilon}
 =U^2(x^{\varepsilon}(s),\bar{x}(s)),
\end{align*}
where
$$U^1(x,x'):=\int_0^1\nabla\bar b(\theta x+(1-\theta)x')\dd\theta,\quad U^2(x,x'):=\int_0^1\nabla\sigma(\theta x+(1-\theta)x')\dd\theta.$$
The boundedness of $\|\nabla \bar{b}\|$ in Remark \ref{remark5.5} and Assumption \ref{assp1} yield that \eqref{eq:U-hyp0} and \eqref{eq:U-hyp}. Then by Lemma \ref{lem:A3}, for any $ \frac12<\rho<H$ and $q\geq 1$, we have $\Phi^{\varepsilon}\Psi^{\varepsilon}=\Psi^{\varepsilon}\Phi^{\varepsilon}=I_{n_1\times n_1}$. Moreover,
\begin{equation}\label{app:eq:Phi-Psi-moment}
\E\left[\norm{\Phi^{\varepsilon}}^q_{\rho,T}+\norm{\Psi^{\varepsilon}}^q_{\rho,T}\right]\leq C_{q,\rho,T}.
\end{equation}

According to the Young product rule and \eqref{app:eq:Phi}, \eqref{app:eq:Psi},
\begin{align*}
 \dd(\Psi^{\varepsilon}_tZ^{\varepsilon}_t)
 &=\dd\Psi^{\varepsilon}_t\,Z^{\varepsilon}_t+\Psi^{\varepsilon}_t\dd Z^{\varepsilon}_t\\
 &=-\Psi^{\varepsilon}_tU_t^{1,\varepsilon}\,Z^{\varepsilon}_t\dd t
 -\Psi^{\varepsilon}_tU_t^{2,\varepsilon}\,Z^{\varepsilon}_t\dd B^{\scriptscriptstyle H}(t)\\
 &\quad+ \Psi^{\varepsilon}_t\dd A^{\varepsilon}_t+\Psi^{\varepsilon}_tU_t^{1,\varepsilon}\,Z^{\varepsilon}_t\dd t+\Psi^{\varepsilon}_tU_t^{2,\varepsilon}\,Z^{\varepsilon}_t\dd B^{\scriptscriptstyle H}(t)\\
 &=\Psi^{\varepsilon}_t\dd A^{\varepsilon}_t.
\end{align*}
This yields
\begin{align*}
Z^{\varepsilon}_t=\Phi^{\varepsilon}_t\int_0^t\Psi^{\varepsilon}_s\dd A^{\varepsilon}_s=\Phi^{\varepsilon}_t\int_0^t\Psi^{\varepsilon}_s\left[b\bigl(x^\varepsilon(s),y^\varepsilon(s)\bigr)-\bar b\bigl(x^\varepsilon(s)\bigr)\right]\dd s.
\end{align*}

Note that \eqref{app:eq:Phi-Psi-moment} implies for any $0\leq s<t\leq T$,
$$
\mathbb{E}|\Psi^{\varepsilon}_t- \Psi^{\varepsilon}_{s}|^{q}\leq C_T(t-s)^{q\rho},\quad \mathbb{E}\left[\sup_{t\in [0,T]}|\Psi^{\varepsilon}_t|^{q}\right]\leq C_T,\quad \forall q\geq 1.
$$
Then denote 
$$h(x,y):=b(x,y)-\bar{b}(x).$$
It is easy to check that $h\in C^{1,1}_{p}(\R^{n_1}\times\R^{n_2};\R^{n_1})$ satisfies the  \emph{centering condition} \eqref{CenCon}, thus using Proposition \ref{lem:fractional-sobolev-control}, we have for any $q\geq 1$ and $0<\rho<1/2$,
\begin{equation*}
\E\left\|\int_0^{\cdot}\Psi^{\varepsilon}_s h(x^\varepsilon(s),y^\varepsilon(s))\dd s\right\|^q_{\rho,T}\leq C_{q, T,x_0,y_0}\varepsilon^{q/2}.\label{FluE}
\end{equation*}
By the fact that
\begin{equation*}
 \norm{FG}_{\rho,T}
 \le C_{\rho,T}\norm{F}_{\rho,T}\norm{G}_{\rho,T},
\end{equation*}
which together with \eqref{app:eq:Phi-Psi-moment} and Proposition \ref{lem:fractional-sobolev-control}, we get for any $\rho<1/2$ and $q\geq 1$
\begin{equation*}
\begin{split}
\mathbb E\left[\|Z^{\varepsilon}\|_{\rho,T}^{q}\right]
\le C\,\mathbb E\Bigg[\|\Phi^{\varepsilon}\|_{\rho,T}^{q}
\left\|\int_0^{\cdot}\Psi^{\varepsilon}_s h(x^\varepsilon(s),y^\varepsilon(s))\dd s\right\|^q_{\rho,T}\Bigg]\leq C_{q,T,x_0,y_0}\varepsilon^{q/2}.
\end{split}
\end{equation*}
The proof is complete.
\end{proof}

\section{Proof of the numerical approximation}\label{part6}

In this section, we introduce numerical schemes for approximating the slow component $x^{\varepsilon}$ in system~\eqref{eq:system}. Since Section~5 has already completed the first step of the HMM (the averaging principle) discussed in the introduction, it remains to construct numerical schemes for the solution $\bar{x}$ of the averaged equation.
For a terminal time $T>0$, let $\Delta_1$ be the macro time step. Let $\Delta_2>0$ be the micro time step and let $M\in\mathbb{N}_+$ denote the number of micro steps used at each macro level. 
Let $\{W^n\}_{n\geq 0}$ be a sequence of mutually independent Brownian motions, independent of $B^{\scriptscriptstyle H}$.
Starting from $X_0=x_0$, the EM scheme $\{X_n\}_{n\geq 0}$ is constructed as follows:

\begin{algorithm}[H]
\caption{Numerical approximation to the solution of the averaged equation}
\label{alg:multiscale-EM}
\begin{algorithmic}[1]
\For{$n=0,1,\ldots,N-1$}
    \State Freeze the slow variables at the current macro state $X_n$.
    \For{$m=0,1,\ldots,M-1$}
        \State Update the frozen fast motion by the EM step:
        \begin{equation*}
    Y_{m+1}^{X_n,y_0}=Y_m^{X_n,y_0}+f(X_n, Y_m^{X_n,y_0}) \Delta_2+g(X_n, Y_m^{X_n,y_0}) \Delta W_{m}^{n}, 
    \end{equation*}
    \EndFor
    \State Compute the empirical averaged drift:
    $$
    \hat b_{\Delta_2,M}(X_n)=\frac{1}{M}\sum\limits_{m=0}^{M-1}b(X_n,Y^{X_n,y_0}_{m})
    $$
    \State Update the slow component:
    \begin{equation*}
     X_{n+1}=X_n
      +\hat b_{\Delta_2,M}\bigl(X_n\bigr)\Delta_{1}+\sigma\bigl(X_n\bigr)
      \bigl(B^{\scriptscriptstyle H}((n+1)\Delta_1)-B^{\scriptscriptstyle H}(n\Delta_1)\bigr),
      \qquad X_0=x_0.
    \end{equation*}
\EndFor
\end{algorithmic}
\end{algorithm}

We also define the step and continuous-time step processes of schemes $Y^{X_n,y_0}_{m}$ as follows, for any $t \in [m\Delta_2, (m+1)\Delta_2)$,
\begin{align*}
&\hat{Y}^{X_n,y_0}_{t} = Y^{X_n,y_0}_{m},\\
&\tilde{Y}^{X_n,y_0}_t= Y^{X_n,y_0}_{m}+ \int_{m\Delta_2}^t f(X_n,\hat{Y}^{X_n,y_0}_{s})\dd s + \int_{m\Delta_2}^t g(X_n,\hat{Y}^{X_n,y_0}_{s})\dd W^n_{s},
\end{align*}
which is equivalent to for any $t\geq 0$
\begin{align*}
\tilde{Y}^{X_n,y_0}_t=y_0 + \int_0^t f(X_n,\hat{Y}^{X_n,y_0}_{s})\dd  s + \int_0^t g(X_n,\hat{Y}^{X_n,y_0}_{s})\dd W^n_{s}.
\end{align*}
It is also obvious that for all $m \ge 0$, $\tilde{Y}^{X_n,y_0}_{m\Delta_2}= \hat{Y}^{X_n,y_0}_{m\Delta_2} = Y^{X_n,y_0}_{m}$.

\subsection{Some a priori estimates of the schemes}
The moment estimates of $\{Y_{m}^{x,y_0}\}_{m\in\mathbb{N}}$ and $\{\tilde{Y}_{t}^{x,y_0}\}_{t\geq 0}$ are proved in the following lemma.

\begin{lemma} \label{lemma6.1} Suppose Assumption \ref{assp2} holds. Then for any $q\geq 1$, there exists $\Delta^{\ast}_2\in (0,1]$ which depends on $q$, such that $\forall y_0\in \mathbb{R}^{n_2}$ and $\Delta_2\in (0,\Delta^{\ast}_2]$, we have
\begin{align}
&\sup\limits_{m\in\mathbb{N},t\geq 0,x\in \mathbb{R}^{n_1}}\left(\mathbb{E}|Y_{m}^{x,y_0}|^q+\mathbb{E}|\hat Y_{t}^{x,y_0}|^q+\mathbb{E}|\tilde{Y}_{t}^{x,y_0}|^q\right)\leq C_{q}(1+|y_0|^q),\label{Y_m}\\
&\sup\limits_{ t\geq 0,x\in \mathbb{R}^{n_1}}\mathbb{E}|\tilde{Y}_{t}^{x,y_0}-\hat{Y}_{t}^{x,y_0}|^q \leq C_q\left(1+|y_0|^q\right)\Delta^{q/2}_2.\label{tildeY-hatY}
\end{align}
\end{lemma}

\begin{proof}
By It\^{o}'s formula and Remark \ref{remark3}, for any $q\geq 4$ we have
\begin{equation*}
\begin{split}
\frac{\dd}{\dd t}\mathbb{E}|\tilde Y_{t}^{x,y_0}|^q&=\mathbb{E}\Bigl[q |\tilde Y_{t}^{x,y_0}|^{q-2} \bigl\langle \tilde Y_{t}^{x,y_0}, f(x,\hat Y_{t}^{x,y_0}) \bigr\rangle \Bigr]\\
&\quad+\frac{1}{2}\mathbb{E}\left[ q|\tilde Y_{t}^{x,y_0}|^{q-2}\|g(x,\hat Y_{t}^{x,y_0})\|^2 +q(q-2)|\tilde Y_{t}^{x,y_0}|^{q-4}|g^{\ast}(x,\hat Y_{t}^{x,y_0})\cdot\tilde Y_{t}^{x,y_0}|^2 \right]\\
&\leq \mathbb{E}\Bigl[ q |\tilde Y_{t}^{x,y_0}|^{q-2}\bigl\langle \tilde Y_{t}^{x,y_0}, f(x,\tilde Y_{t}^{x,y_0}) \bigr\rangle \Bigr]+C_q\mathbb{E}|\tilde Y_{t}^{x,y_0}|^{q-2}\\
&\quad+\mathbb{E}\Bigl[ q|\tilde Y_{t}^{x,y_0}|^{q-2} \bigl\langle \tilde Y_{t}^{x,y_0}, f(x,\hat Y_{t}^{x,y_0})-f(x,\tilde Y_{t}^{x,y_0}) \bigr\rangle \Bigr]\\
&\leq  -\frac{q\beta_1}{2} \mathbb{E} |\tilde Y_{t}^{x,y_0}|^q+C_q\mathbb{E}|\tilde Y_{t}^{x,y_0}|^{q-2}+ \mathbb{E} \left[q|\tilde Y_{t}^{x,y_0}|^{q-1}|f(x,\hat Y_{t}^{x,y_0})-f(x,\tilde Y_{t}^{x,y_0})|\right]\\
&\leq  -\frac{q\beta_1}{4} \mathbb{E} |\tilde Y_{t}^{x,y_0}|^q+C_q+C_q\mathbb{E}|\hat Y_{t}^{x,y_0}-\tilde Y_{t}^{x,y_0}|^{q}.
\end{split}
\end{equation*}
Then by the H\"older inequality, \text{Burkholder-Davis-Gundy} inequality, we obtain for any $\Delta_2\in (0,1]$
\begin{equation*}
\begin{split}
\mathbb{E} |\tilde{Y}_{t}^{x,y_0}-\hat{Y}_{t}^{x,y_0}|^q &\leq
2^{q-1}\mathbb{E}\left|\int_{t(\Delta_2)}^t f(x, \hat{Y}_{s}^{x,y_0})\dd s \right|^q+ 2^{q-1}\mathbb{E}\left|\int_{t(\Delta_2)}^t g(x, \hat{Y}_{s}^{x,y_0})\dd W^n_{s}\right|^q\\
&\leq 2^{q-1} \Delta_2^{q-1} \int_{t(\Delta_2)}^t
\mathbb{E}|f(x, \hat{Y}_{s}^{x,y_0})|^q \dd s+C2^{q-1}\mathbb{E}\left|\int_{t(\Delta_2)}^t
\|g(x, \hat{Y}_{s}^{x,y_0})\|^2 \dd s\right|^{q/2}\\
&\leq C2^{q-1}\Delta_2^q\left(1+\mathbb{E}|\hat{Y}_{t(\Delta_2)}^{x,y_0}|^q\right)+C2^{q-1}\Delta_2^{q/2}\\
&\leq C2^{2q-2}\Delta_2^q\mathbb{E}|\tilde{Y}_{t}^{x,y_0}-\hat{Y}_{t}^{x,y_0}|^q+C2^{2q-2}\Delta_2^q \mathbb{E}|\tilde{Y}_{t}^{x,y_0}|^q+C 2^{q}\Delta_2^{q/2}.
\end{split}
\end{equation*}
Choose $\bar{\Delta}_{2}$ such that $C2^{2q-2}\bar{\Delta}_2^q=1/2$, then for any $\Delta_2\in (0, \min\{\bar{\Delta}_2,1\}]$, it follows
\begin{align}
\mathbb{E} |\tilde{Y}_{t}^{x,y_0}-\hat{Y}_{t}^{x,y_0}|^q\leq C2^{2q-1}\Delta^{q}_2\mathbb{E}|\tilde{Y}_{t}^{x,y_0}|^q+C2^{q+1}\Delta^{q/2}_2.\label{tildeY-hatY-1}
\end{align}
Therefore, choose $\tilde\Delta_{2}$ such that $C_q C 2^{2q-1}\tilde{\Delta}_2^{q}=\frac{q\beta_1}{8}$, for any $\Delta_2\in (0, \Delta^{\ast}_2]$ with $\Delta^{\ast}_2=\min\{\bar{\Delta}_2,\tilde{\Delta}_2,1\}$, we get
\begin{align*}
\frac{\dd}{\dd t}\mathbb{E}|\tilde Y_{t}^{x,y_0}|^q\leq & -\frac{q\beta_1}{8} \mathbb{E} |\tilde Y_{t}^{x,y_0}|^q+C_q.
\end{align*}
The comparison theorem yields that
$$
\sup\limits_{t\geq 0,x\in \mathbb{R}^{n_1}}\mathbb{E}|\tilde{Y}_{t}^{x,y_0}|^q\leq C_q(1+|y_0|^q).
$$
Note that for all $m \ge 0$, $\tilde{Y}^{x,y_0}_{m\Delta_2}= \hat{Y}^{x,y_0}_{m\Delta_2} = Y^{x,y_0}_{m}$, thus \eqref{Y_m} holds.

Obviously, from \eqref{tildeY-hatY-1} and \eqref{Y_m}, we can get \eqref{tildeY-hatY}. The proof is complete.
\end{proof}

\begin{lemma}\label{widehatb(x)-barb}
Suppose Assumption \ref{assp2} holds. Then for any $q\geq 1$, there exists $\Delta^{\ast}_2\in (0,1]$ which depends on $q$, such that $\forall y_0\in \mathbb{R}^{n_2}$, $\Delta_2\in (0,\Delta^{\ast}_2]$ and $M\in \mathbb{N}$ with $M\Delta_2\geq 
 1$, we have 
\begin{equation}
\mathbb E \left|\hat b_{\Delta_2,M}(x)-\bar b(x)\right|^q
\le C_q\left(1+|x|^q\right)\left(1+|y_0|^{2q}\right)\left(\Delta_2^{1/2}+(M\Delta_2)^{-1/2}\right)^q.
\end{equation}
\end{lemma}
\begin{proof}
Note that
\begin{equation*}
\begin{split}
\mathbb{E}|\hat{b}_{\Delta_2,M}(x)-\bar{b}(x)|^q
&=  \mathbb{E}\left|\frac{1}{M}\sum_{m=0}^{M-1} b(x,Y_{m}^{x,y_0})-\frac{1}{M\Delta_2}\int_0^{M\Delta_2}\bar{b}(x)\dd t\right|^q\\
 &\leq C_q\mathbb{E}\left|\frac{1}{M}\sum_{m=0}^{M-1} b(x,Y_{m}^{x,y_0})-\frac{1}{M\Delta_2}\int_0^{M\Delta_2}
b(x,\tilde{Y}_{t}^{x,y_0})\dd t\right|^q\\
&\quad+C_q\mathbb{E}\left|\frac{1}{M\Delta_2}\int_0^{M\Delta_2} \left[b(x,\tilde{Y}_{t}^{x,y_0})-
\bar{b}(x)\right]\dd t\right|^q\\
&:= K_1(\Delta_2,M)+K_2(\Delta_2,M).
\end{split}
\end{equation*}

By H\"{o}lder's inequality and \eqref{tildeY-hatY}, we get
\begin{align}\label{K1}
\begin{split}
K_1&(\Delta_2,M)\\&=\mathbb{E}\left|\frac{1}{M\Delta_2}\sum_{m=0}^{M-1}
\int_{m\Delta_2}^{(m+1)\Delta_2}b(x,Y_{m}^{x,y_0})\dd t-
\frac{1}{M\Delta_2}\sum_{m=0}^{M-1}\int_{m\Delta_2}^{(m+1)\Delta_2}
b(x,\tilde{Y}_{t}^{x,y_0})\dd t\right|^q\\
&\leq \frac{1}{M\Delta_2}\sum_{m=0}^{M-1}\int_{m\Delta_2}^{(m+1)\Delta_2}
\mathbb{E}\left|b(x,Y_{m}^{x,y_0})-b(x,\tilde{Y}_{t}^{x,y_0})\right|^q \dd t\\
&\leq \frac{C}{M\Delta_2}\sum_{m=0}^{M-1}\int_{m\Delta_2}^{(m+1)\Delta_2}
\mathbb{E}| Y_{m}^{x,y_0}-\tilde{Y}_{t}^{x,y_0} |^{q}\dd t\\
&\leq C_{q} \left(1+|y_0|^q\right)\Delta_2^{q/2}.
\end{split}
\end{align}

Now, we deal with $K_2(\Delta_2,M)$. Recall the solution $\Theta(x,y)$ of the Poisson equation \eqref{PE2} with $h(x,y)=b(x,y)-\bar{b}(x)$. Note that
$$
\|h(x,\cdot)\|_{V_1}+\|\partial_yh(x,\cdot)\|_{V_1}+\|\partial_x h(x,\cdot)\|_{V_1}\leq C(1+|x|).
$$
Thus, by Proposition \ref{Poissoneq}, we have 
\begin{align}
|\Theta(x,y)|+\|\partial_y\Theta(x,y)\|+\|\partial^2_y\Theta(x,y)\|\le C(1+|x|)(1+|y|).\label{NSPE}
\end{align}
 Then applying It\^{o}'s formula, we have
\begin{align*}
\begin{split}
\Theta(x,\tilde{Y}_{M\Delta_2}^{x,y_0})&=\Theta(x,y_0)+\int_0^{M\Delta_2} \partial_y \Theta(x,\tilde{Y}_{s}^{x,y_0})\cdot f(x,\hat{Y}_{s}^{x,y_0}) \dd s\\
&\quad+\frac{1}{2}\int_0^{M\Delta_2}\Big(\text{Tr}[gg^{\top}(x,\hat{Y}_{s}^{x,y_0})\partial_y^2 \Theta(x,\tilde{Y}_{n,s}^{x,y_0})]\Big)\dd s\\
&\quad+\int_0^{M\Delta_2}\partial_y \Theta(x,\tilde{Y}_{s}^{x,y_0})\cdot g(x,\hat{Y}_{s}^{x,y_0})\dd W^n_{s}\\
&=\Theta(x,y_0)+\int_0^{M\Delta_2}\mathcal{L}^x\Theta(x,\cdot)(\tilde{Y}_{s}^{x,y_0}) \dd  s\\
&\quad+\int_0^{M\Delta_2} \partial_y \Theta(x,\tilde{Y}_{s}^{x,y_0})\cdot[f(x,\hat{Y}_{s}^{x,y_0})-f(x,\tilde{Y}_{s}^{x,y_0})] \dd s\\
&\quad+\frac{1}{2}\int_0^{M\Delta_2}\Big(\text{Tr}[ (gg^{\top}(x,\hat{Y}_{s}^{x,y_0})-gg^{\top}(x,\tilde{Y}_{s}^{x,y_0}))\partial_y^2\Theta_i(x,\tilde{Y}_{s}^{x,y_0})]\Big) \dd s\\
&\quad+\int_0^{M\Delta_2}\partial_y \Theta(x,\tilde{Y}_{s}^{x,y_0})\cdot g(x,\hat{Y}_{s}^{x,y_0})\dd W^n_{s},\label{phiy-phi0}
\end{split}
\end{align*}
which implies
\begin{align*}
\frac{1}{M\Delta_2}&\int_0^{M\Delta_2}
[b(x,\tilde{Y}_{s}^{x,y_0})-\bar{b}(x)]\dd s\\
&=-\frac{1}{M\Delta_2}\int_0^{M\Delta_2}\mathcal{L}^x\Theta(x,\cdot)(\tilde{Y}_{s}^{x,y_0}) \dd s\\
&=\frac{1}{M\Delta_2}\left[\Theta(x,y_0)-\Theta(x,\tilde{Y}_{M\Delta_2}^{x,y_0})\right]+\frac{1}{M\Delta_2}\int_0^{M\Delta_2} \partial_y \Theta(x,\tilde{Y}_{s}^{x,y_0})\cdot[f(x,\hat{Y}_{s}^{x,y_0})-f(x,\tilde{Y}_{s}^{x,y_0})] \dd s\\
&\quad+\frac{1}{2M\Delta_2}\int_0^{M\Delta_2}\Big(\text{Tr}[ (gg^{\top}(x,\hat{Y}_{s}^{x,y_0})-gg^{\top}(x,\tilde{Y}_{s}^{x,y_0}))\partial_y^2 \Theta(x,\tilde{Y}_{s}^{x,y_0})] \Big)\dd s\\
&\quad+\frac{1}{M\Delta_2}\int_0^{M\Delta_2}\partial_y \Theta(x,\tilde{Y}_{s}^{x,y_0})\cdot g(x,\hat{Y}_{s}^{x,y_0})\dd W^n_{s}\\
&=:\sum^{4}_{k=1}J_{k}(\Delta_2,M).
\end{align*}
By \eqref{NSPE} and \eqref{Y_m}, we have
\begin{equation}\label{J1}
\begin{split}
\mathbb{E}|J_{1}(\Delta_2,M)|^q&\leq \frac{C_q}{(M\Delta_2)^q}\mathbb{E}|\Theta(x,\tilde{Y}_{M\Delta_2}^{x,y_0})|^q
+\frac{C_q}{(M\Delta_2)^q}\mathbb{E}|\Theta(x,y_0)|^q\\
&\leq  \frac{C_{q}}{(M\Delta_2)^q}\left(1+|x|^q\right)\left(1+\mathbb{E}|\tilde{Y}_{M\Delta_2}^{x,y_0}|^q+|y_0|^q\right)\\
&\leq  \frac{C_{q}}{(M\Delta_2)^q}\left(1+|x|^q\right)\left(1+|y_0|^q\right).
\end{split}
\end{equation}
By H\"{o}lder's inequality, \eqref{NSPE}, \eqref{Y_m} and \eqref{tildeY-hatY}, we obtain
\begin{align}\label{J2}
\begin{split}
\mathbb{E}|J_{2}(\Delta_2,M)|^q
&=\frac{1}{(M\Delta_2)^q}\mathbb{E}\left|\int_0^{M\Delta_2}\partial_y \Theta(x,\tilde{Y}_{s}^{x,y_0})\cdot[f(x,\hat{Y}_{s}^{x,y_0})-f(x,\tilde{Y}_{s}^{x,y_0})] \dd s\right|^q\\
&\leq\frac{1}{M\Delta_2}\int_0^{M\Delta_2}
\mathbb{E}\left[\|\partial_y \Theta(x,\tilde{Y}_{s}^{x,y_0})\|^q|f(x,\hat{Y}_{s}^{x,y_0})-f(x,\tilde{Y}_{s}^{x,y_0})|^q\right]\dd s\\
&\leq\frac{C_{q}}{M\Delta_2}\int_0^{M\Delta_2}\mathbb{E}\left[\left(1+|x|^q\right)(1+|\tilde{Y}_{s}^{x,y_0}|^q)|\tilde{Y}_{s}^{x,y_0}
-\hat{Y}_{s}^{x,y_0}|^{q}\right]\dd s\\
&\leq C_{q}\left(1+|x|^q\right)\left(1+|y_0|^{2q}\right)\Delta_2^{q/2}.
\end{split}
\end{align}
Similarly,
\begin{align}\label{J3}
\begin{split}
\mathbb{E}|J_{3}(\Delta_2,M)|^q&\leq \frac{C_q}{M\Delta_2}\int_0^{M\Delta_2}\mathbb{E}\left[\| gg^{\top}(x,\hat{Y}_{s}^{x,y_0})-gg^{\top}(x,\tilde{Y}_{s}^{x,y_0})\|^q\|\partial_y^2 \Theta(x,\tilde{Y}_{s}^{x,y_0})\|^q\right] \dd s\\
&\leq \frac{C_q}{M\Delta_2}\int_0^{M\Delta_2}
\mathbb{E}\left[\|g(x,\hat{Y}_{s}^{x,y_0})-g(x,\tilde{Y}_{s}^{x,y_0})\|^q
\|\partial_y^2 \Theta(x,\tilde{Y}_{s}^{x,y_0})\|^q\right]\dd s\\
&\leq \frac{C_{q}}{M\Delta_2}\!\int_0^{M\Delta_2}\mathbb{E}\left[
\left(1\!+|x|^q\right)\left(1+|\tilde{Y}_{s}^{x,y_0}|^q\right)|\hat{Y}_{s}^{x,y_0}
\!-\tilde{Y}_{s}^{x,y_0}|^{q}\right]\dd s\\
&\leq  C_{q}\left(1+|x|^q\right)\left(1+|y_0|^{2q}\right)\Delta_2^{q/2}.
\end{split}
\end{align}
According to the \text{Burkholder-Davis-Gundy} inequality, \eqref{NSPE} and \eqref{Y_m},
\begin{align}\label{J4}
\begin{split}
\mathbb{E}|J_{4}(\Delta_2,M)|^q&\leq \frac{C}{(M\Delta_2)^q}\mathbb{E}
\left[\int_0^{M\Delta_2}|\partial_y \Theta(x,\tilde{Y}_{s}^{x,y_0})|^2|g(x,\hat{Y}_{s}^{x,y_0})|^2\dd s\right]^{q/2}
\\&\leq \frac{C_{q}(M\Delta_2)^{q/2-1}}{(M\Delta_2)^q}\int_0^{M\Delta_2}\left(1+|x|^q\right)\left(1+\mathbb{E}|\hat{Y}_{s}^{x,y_0}|^q\right)\dd s
\\&\leq \frac{C_{q}}{(M\Delta_2)^{q/2}}(1+|x|^q)(1+|y_0|^q).
\end{split}
\end{align}
Together with \eqref{J1}-\eqref{J4}, we get for any $M\Delta_2\geq 1$,
\begin{align}
K_2(\Delta_2,M)\leq C_{q}\left(1+|x|^q\right)\left(1+|y_0|^{2q}\right)\left[\Delta_2^{q/2}+(M\Delta_2)^{-q/2}\right].\label{K2}
\end{align}
Hence, the desired result holds by \eqref{K1} and \eqref{K2}. This completes the proof.
\end{proof}

Recall the  continuous version of EM scheme $\{X_n\}_{n\geq 0}$ as follows:
\begin{equation}\label{eq:continuous-scheme}
\begin{aligned}
 X(t)=x_0+\int_0^t\hat b_{\Delta_2,M}\bigl(X_{[s/\Delta_1]}\bigr)\dd s+\int_0^t
 \sigma\bigl(X_{[s/\Delta_1]}\bigr)\dd B^{\scriptscriptstyle H}(s).
\end{aligned}
\end{equation}
Obviously, $X_n=X(n\Delta_1)$, for any $n\in \mathbb{N}$. By a similar argument as used in the proof of Lemma \ref{lem:A3}, one may show the following bounds on the moments.

\begin{lemma}\label{Xbound}
Suppose that Assumptions \ref{assp1} and \ref{assp2} hold. Then for any $T>0$, $q\geq 1$ and $t\in [0,T]$, we have
\begin{equation}\label{Xnbound}
\sup_{0\leq n\leq [T/\Delta_1]}\mathbb{E}|X_n|^{q}\leq C_{q,T,x_0,y_0},
\end{equation}
and
\begin{equation}\label{xyy}
\E|X(t)-X(t(\Delta_1))|^{q}\leq C_{q,T,x_{0},y_{0}}\Delta_{1}^{q H}.
\end{equation}
\end{lemma}
\begin{proof}
By the definition of $\hat{b}_{\Delta_2,M}(x)$ and \eqref{Y_m}, for any $x\in \R^{n_1}$ and $q\geq 1$  we have
\begin{equation}\label{eq:hatbcontrol}
\begin{aligned}
  \E|\hat{b}_{\Delta_2,M}(x)|^{q}&\leq \left(\frac{1}{M}\sum\limits_{m=0}^{M-1}\left[\E|b(x,Y^{x,y_0}_{m})|^{q}\right]^{1/q}\right)^{q}\\
  &\leq  \left(\frac{C}{M}\sum\limits_{m=0}^{M-1}\left[1+|x|+\left(\E|Y^{x,y_0}_{m}|^{q}\right)^{1/q}\right]\right)^{q}\\
  &\leq C_q(1+|x|^q+|y_0|^q).
\end{aligned}
\end{equation}
Define $\hat\omega(i\Delta_1,j\Delta_1)
 =\bigl(1+\|B^{\scriptscriptstyle H}\|_{\beta,T}^{1/\beta}\bigr)(j-i)\Delta_1+\Delta_1\sum\limits_{k=i}^{j-1}|\hat b_{\Delta_2,M}(X_k)|$.
Let $a<b$ be grid points such that $\hat\omega(a,b)\le\delta\le1$, and set $I=[a,b]$. By \eqref{Discrete EM} and discrete Young--Lo\`eve inequality (see e.g. \cite{young1936inequality}), 
\begin{equation*}
\begin{aligned}
|X_j-X_i|&=|\Delta_1\sum_{k=i}^{j-1}\hat b_{\Delta_2,M}(X_k)+\sigma(X_i)
\bigl[B^{\scriptscriptstyle H}(j\Delta_1)-B^{\scriptscriptstyle H}(i\Delta_1)\bigr]|+|\sum_{k=i}^{j-1}
\bigl[\sigma(X_k)-\sigma(X_i)\bigr]\Delta B_k^{\scriptscriptstyle H}|
\\&\leq\hat\omega(i\Delta_1,j\Delta_1)
+C\hat\omega(i\Delta_1,j\Delta_1)^\beta+C\hat\omega(i\Delta_1,j\Delta_1)^{2\beta}
\max_{\substack{k<l\\k\Delta_1,l\Delta_1\in I}}
\frac{|X_l-X_k|}{\hat\omega(k\Delta_1,l\Delta_1)^\beta}
.
\end{aligned}
\end{equation*}
By Assumption~\ref{assp1}, we obtain 
\begin{equation*}
\begin{aligned}
 \max_{\substack{i<j\\i\Delta_1,j\Delta_1\in I}}
      \frac{|X_j-X_i|}{\hat\omega(i\Delta_1,j\Delta_1)^\beta}
 &\le\delta^{1-\beta}+C+C\delta^\beta
       \max_{\substack{i<j\\i\Delta_1,j\Delta_1\in I}}
      \frac{|X_j-X_i|}{\hat\omega(i\Delta_1,j\Delta_1)^\beta} \\
 &\le C+\frac12
       \max_{\substack{i<j\\i\Delta_1,j\Delta_1\in I}}
      \frac{|X_j-X_i|}{\hat\omega(i\Delta_1,j\Delta_1)^\beta},
\end{aligned}
\end{equation*}
Consequently, $|X_j-X_i|\le C\delta^\beta$ for all grid points
$i\Delta_1<j\Delta_1$ in $I$. If $\hat\omega(k\Delta_1,(k+1)\Delta_1)>\delta$,
\begin{equation*}
\begin{aligned}
 |X_{k+1}-X_k|
 &\le\Delta_1|\hat b_{\Delta_2,M}(X_k)|+\|\sigma\|_\infty|\Delta B_k^{\scriptscriptstyle H}| \\
 &\le\hat\omega(k\Delta_1,(k+1)\Delta_1)+C\hat\omega(k\Delta_1,(k+1)\Delta_1)^\beta
 \le C\hat\omega(k\Delta_1,(k+1)\Delta_1).
\end{aligned}
\end{equation*}
Then $(N-1)\delta\le2\hat\omega(0,n\Delta_1)$, and
\begin{equation*}
\begin{aligned}
 |X_n|&\le |x_0|+CN\delta^\beta+C\sum_{\substack{1\le i\le N\\\hat\omega(I_i)>\delta}}\hat\omega(I_i)
 \le |x_0|+C\bigl(1+\hat\omega(0,n\Delta_1)\bigr) \\
 &\le C_T\left[1+|x_0|+\|B^{\scriptscriptstyle H}\|_{\beta,T}^{1/\beta}+\Delta_1\sum_{k=0}^{n-1}|\hat b_{\Delta_2,M}(X_k)|\right].
\end{aligned}
\end{equation*}
Since $\mathbb E\|B^{\scriptscriptstyle H}\|_{\beta,T}^{q/\beta}<\infty$, H\"older's inequality, \eqref{eq:hatbcontrol}, and the discrete Gr\"onwall inequality \cite[Lemma 11.2]{quarteroni2006numerical} give, for
$1\le n\le[T/\Delta_1]$,
\begin{equation*}
\begin{aligned}
 \mathbb E|X_n|^q
 &\le C_{q,T}\bigl(1+|x_0|^q +\mathbb E\|B^{\scriptscriptstyle H}\|_{\beta,T}^{q/\beta}\bigr)
 +C_{q,T}(n\Delta_1)^{q-1}\Delta_1\sum_{k=0}^{n-1}\mathbb E|\hat b_{\Delta_2,M}(X_k)|^q \\
 &\le C_{q,T,x_0,y_0}+C_{q,T,y_0}\Delta_1\sum_{k=0}^{n-1}\mathbb E|X_k|^q \\
 &\le C_{q,T,x_0,y_0}(1+C_{q,T,y_0}\Delta_1)^n
 \le C_{q,T,x_0,y_0}e^{C_{q,T,y_0}n\Delta_1}
 \le C_{q,T,x_0,y_0}.
\end{aligned}
\end{equation*}
Reviewing \eqref{eq:continuous-scheme} and \eqref{eq:hatbcontrol}, we get
\begin{align*}
 \E|X(t)-X(t(\Delta_1))|^{q}&\leq  C_{q}
 \E\left|\hat b_{\Delta_2,M}(X_{[t/\Delta_1]})\right|^q\Delta^q_1+C_{q}\E\left|\sigma(X_{[t/\Delta_1]})[B^{\scriptscriptstyle H}(t)-B^{\scriptscriptstyle H}(t(\Delta_1))]\right|^{q}\\
&\leq C_{q}(1+\E|X_{[t/\Delta_1]}|^q+|y_0|^q)
\Delta_{1}^{q}+C_{q}\E\left|B^{\scriptscriptstyle H}(t)-B^{\scriptscriptstyle H}(t(\Delta_1))\right|^{q}\\
 &\leq  C_{q,T,x_{0},y_{0}}
 \Delta_{1}^{qH}.%
\end{align*}
The last inequality here holds due to \eqref{Xnbound}.
\end{proof}

\subsection{Proof of Theorem \ref{numericalth}}

Now, we introduce a discrete auxiliary process, which is the EM solution of the averaged equation \eqref{eq:averaged-equation}:
\begin{equation}
\label{eq:auxiliary-euler}
\begin{aligned}
\bar X_{n+1}=\bar X_{n}+\bar b\bigl(\bar X_n\bigr)\Delta_{1}
+\sigma\bigl(\bar X_n\bigr)\Delta B^{\scriptscriptstyle H}_{n}.
\end{aligned}
\end{equation}
The continuous version is
\begin{equation}
\label{eq:auxiliary-euler-continuous}
\begin{aligned}
\bar X(t)=x_0+\int_0^t\bar b\bigl(\bar X_{[s/\Delta_1]}\bigr)\dd s
+\int_0^t\sigma\bigl(\bar X_{[s/\Delta_1]}\bigr)\dd B^{\scriptscriptstyle H}(s).
\end{aligned}
\end{equation}

\begin{theorem}\label{numericalth0}
Suppose Assumption \ref{assp1} and Assumption \ref{assp2} hold. Then for any $x_0\in\R^{n_1}$, $y_0\in\R^{n_2}$, $T>0$, $q\geq 1$ and $\rho\in (1/2, H)$, it holds that
\begin{equation}
\E \|X-\bar{X}\|_{\rho,T}^{q}\leq C_{q,T,\rho,x_0,y_0}\left(\Delta_{1}^{2H-1}+\Delta_{2}^{1/2}+\frac{1}{(M\Delta_2)^{1/2}}\right)^q.
\end{equation}
\end{theorem}
\begin{proof}
We divide the proof into three steps.

{\bf Step 1:} Denote $\bar Z(t):=X(t)-\bar X(t)$. Then we have
\begin{align*}
\bar Z(t)=&\int_0^t\left[\hat b_{\Delta_2,M}\bigl(X_{[s/\Delta_1]}\bigr)-\bar b\bigl(\bar X_{[s/\Delta_1]}\bigr)\right]\dd s
+\int_0^t\left[\sigma\bigl(X_{[s/\Delta_1]}\bigr)-\sigma\bigl(\bar X_{[s/\Delta_1]}\bigr)\right]\dd B^{\scriptscriptstyle H}(s)\\
=&\int_0^t\left[\hat b_{\Delta_2,M}\bigl(X_{[s/\Delta_1]}\bigr)-\bar b\bigl(X_{[s/\Delta_1]}\bigr)\right]\dd s+\int_0^t\left[\bar b\bigl(X_{[s/\Delta_1]}\bigr)-\bar b\bigl(\bar X_{[s/\Delta_1]}\bigr)\right]\dd s\\
&+\int_0^t\left[\sigma\bigl(X_{[s/\Delta_1]}\bigr)-\sigma\bigl(\bar X_{[s/\Delta_1]}\bigr)\right]\dd B^{\scriptscriptstyle H}(s).
\end{align*}
Putting
\[
\bar U_s^1:=\int_0^1\nabla\bar b\bigl(\bar X(s)+\theta\bar Z(s)\bigr)\dd \theta,\quad
\bar U_s^{2}:=\int_0^1\nabla\sigma\bigl(\bar X(s)+\theta\bar Z(s)\bigr)\dd \theta .
\]
Then we can write
\begin{align*}
\bar Z(t)&=\int_0^t\left[\hat b_{\Delta_2,M}\bigl(X_{[s/\Delta_1]}\bigr)-\bar b\bigl(X_{[s/\Delta_1]}\bigr)\right]\dd s+\int_0^t\bar U_{s(\Delta_1)}^1\bar Z(s(\Delta_1))\dd s\\
&\quad+\int_0^t\bar U_{s(\Delta_1)}^{2}\bar Z(s(\Delta_1))\dd B^{\scriptscriptstyle H}(s)\\
&=\bar{A}(t)+\int_0^t\bar U_{s(\Delta_1)}^1\bar Z(s)\dd s+\int_0^t\bar U_s^{2}\bar Z(s)\dd B^{\scriptscriptstyle H}(s),
\end{align*}
where
\begin{align*}
\bar A(t)&:=\int_0^t\left[\hat b_{\Delta_2,M}\bigl(X_{[s/\Delta_1]}\bigr)-\bar b\bigl(X_{[s/\Delta_1]}\bigr)\right]\dd s+\int_0^t\bar U_{s(\Delta_1)}^1[\bar Z(s(\Delta_1))-\bar Z(s)]\dd s\\
&\quad+\int_0^t [\bar U^2_{s(\Delta_1)}\bar Z(s(\Delta_1))-\bar U^2_{s}\bar Z(s)]\dd B^{\scriptscriptstyle H}(s)\\
&=:\bar A_1(t)+\bar A_2(t)+\bar A_3(t).
\end{align*}

Thus we follow the same argument as used in the proof of Theorem \ref{averageth}, it follows
\begin{align*}
\bar Z(t)=\bar\Phi_t\int_0^t\bar\Psi_s\dd \bar{A}(s),
\end{align*}
where  $\bar\Phi$ and $\bar\Psi$ are the unique solutions of the following two linear equations, respectively,
\begin{align*}
 \bar\Phi_t&=I_{n_1\times n_1}+\int_0^t\bar U_{s(\Delta_1)}^1\bar\Phi_s\dd s
 +\int_0^t\bar U_s^{2}\bar\Phi_s\dd B^{\scriptscriptstyle H}(s),\\
\bar \Psi_t&=I_{n_1\times n_1}-\int_0^t\bar\Psi_s \bar U_{s(\Delta_1)}^1\dd s
 -\int_0^t\bar\Psi_s \bar U_s^{2}\dd B^{\scriptscriptstyle H}(s),
\end{align*}
By a similar
 argument as used in the proof of Lemma
 \ref{lem:A3}, we have for every $1/2<\rho<H$ and $q\ge1$,
\begin{align}
\mathbb{E}\left[\|\bar\Phi\|^{q}_{\rho,T}+\|\bar\Psi\|^{q}_{\rho,T}\right]\leq C_{q,\rho,T}.\label{barPhi}
    \end{align}
If we can prove
\begin{align}
&\E\left\|\int_0^{\cdot}\bar\Psi_s \dd \bar A_1(s)\right\|^q_{\rho,T}\leq C_{q,T,x_0,y_0}\left(\Delta_2+(M\Delta_2)^{-1}\right)^{q/2},\label{barA1}\\
&\E\left\|\int_0^{\cdot}\bar\Psi_s \dd \bar A_2(s)\right\|^q_{\rho,T}\leq C_{q,T,x_0,y_0}\Delta_1^{(2H-1)q},\label{barA2}\\
&\E\left\|\int_0^{\cdot}\bar\Psi_s \dd \bar A_3(s)\right\|^q_{\rho,T}\leq C_{q,T,\rho,x_0,y_0}\Delta_1^{(2H-1)q},\label{barA3}
\end{align}
which imply that
\begin{align}
\E\left\|\int_0^{\cdot}\bar\Psi_s \dd \bar A(s)\right\|^q_{\rho,T}&\leq 3^{q-1} \sum^3_{i=1}\E\left\|\int_0^{\cdot}\bar\Psi_s \dd \bar A_i(s)\right\|^q_{\rho,T}\nonumber\\
&\leq C_{q,T,\rho,x_0,y_0}\left[\Delta_1^{(2H-1)q}+\left(\Delta_2+(M\Delta_2)^{-1}\right)^{q/2}\right].\label{F6.26}
\end{align}
Finally, it follows 
\begin{equation*}
\begin{split}
\mathbb E\left[\|\bar Z\|_{\rho,T}^{q}\right]
\le C\,\mathbb E\Bigg[\|\bar \Phi\|_{\rho,T}^{q}
\left\|\int_0^{\cdot}\bar\Psi_s \dd \bar A_s\right\|^q_{\rho,T}\Bigg]\leq C_{q,T,\rho,x_0,y_0}\left[\Delta_1^{(2H-1)q}+\left(\Delta_2+(M\Delta_2)^{-1}\right)^{q/2}\right].
\end{split}
\end{equation*}

{\bf Step 2:} In this step, we prove \eqref{barA1} and \eqref{barA2}. Note that Lemmas \ref{widehatb(x)-barb} and \ref{Xbound} yield that for any $q\ge1$,
\begin{align*}
\sup_{0\leq s\leq T}\E|\hat{b}_{\Delta_2,M}(X_{[s/\Delta_1]})-\bar b(X_{[s/\Delta_1]})|^q
&\le  C_q(1+\E|X_{[s/\Delta_1]}|^q+|y_0|^q)\left[\Delta_2^{q/2}+(M\Delta_2)^{-q/2}\right]\nonumber\\
&\leq
C_{q,T,x_0,y_0}\left[\Delta_2^{q/2}+(M\Delta_2)^{-q/2}\right].
\end{align*}
By H\"older inequality and \eqref{barPhi}, it follows for any $s<t$,
\begin{align*}
\E&\left|\int^t_s\bar\Psi_r(\hat{b}_{\Delta_2,M}(X_{[r/\Delta_1]})-\bar b(X_{[r/\Delta_1]}))\dd r\right|^q \\
&\leq (t-s)^{q-1}\int^t_s \left[\E|\bar\Psi_r|^{2q}\right]^{1/2}\left[\E|\hat{b}_{\Delta_2,M}(X_{[r/\Delta_1]})-\bar b(X_{[r/\Delta_1]})|^{2q}\right]^{1/2}\dd r\\
&\le C_{q,T,x_0,y_0}(t-s)^{q}\left[\Delta_2^{q/2}+(M\Delta_2)^{-q/2}\right],
\end{align*}
which implies \eqref{barA1} holds by Lemma \ref{liftlemma}.

Next, we prove  \eqref{barA2}. Note that for any $0\leq s\leq T$,
\begin{align*}
X(s)-X_{[s/\Delta_1]}&=\hat{b}_{\Delta_2,M}(X_{[s/\Delta_1]})(s-s(\Delta_1))
+\sigma(X_{[s/\Delta_1]})(B_s^{\scriptscriptstyle H}-B_{s(\Delta_1)}^{\scriptscriptstyle H}),\\
\bar X(s)-\bar X_{[s/\Delta_1]}&=\bar b(\bar X_{[s/\Delta_1]})(s-s(\Delta_1))
+\sigma(\bar X_{s(\Delta_1)})(B^{\scriptscriptstyle H}(s)-B^{\scriptscriptstyle H}(s(\Delta_1))).
\end{align*}
Then by the boundedness of $\sigma$ and linear growth of $\E\hat{b}_{\Delta_2.M}(x)$ and $\bar{b}(x)$ with respect to $x$, we get that for any $q\geq 1$,
\begin{align*}
\E|X(s)-X_{[s/\Delta_1]}|^q\leq C_q\E|\hat{b}_{\Delta_2,M}(X_{[s/\Delta_1]})|^q \Delta^q_1
+C_q\E|B^{\scriptscriptstyle H}(s)-B^{\scriptscriptstyle H}(s(\Delta_1))|^q\leq C_q\Delta^{Hq}_1
\end{align*}
and
\begin{align}
\E|\bar X(s)-\bar X_{[s/\Delta_1]}|^q\leq C_q\E|\bar b(\bar X_{[s/\Delta_1]})|^q \Delta^q_1
+C_q\E|B^{\scriptscriptstyle H}(s)-B^{\scriptscriptstyle H}(s(\Delta_1))|^q\leq C_q\Delta^{Hq}_1.\label{eq:localincrement}
\end{align}
These together with the boundedness of $\bar U^1$, we get
\begin{equation*}
\E|\bar{U}^1_{s(\Delta_1)}\left(\bar Z(s(\Delta_1))-\bar Z(s)\right)|^q\leq C_q\E|X(s)-X_{[s/\Delta_1]}|^q+C_q\E|\bar X(s)-\bar X_{[s/\Delta_1]}|^q\\
\le C_q\Delta_1^{qH}.
\end{equation*}
Therefore, following the same argument as used in the estimate \eqref{barA1}, we can easily obtain \eqref{barA2} by Lemma \ref{liftlemma} again.

{\bf Step 3:} In this step, we prove  \eqref{barA3}. Note that
\begin{align}
\bar{A}_3(t)=\int_0^t[\sigma(X_{[s/\Delta_1]})-\sigma(X(s))]\,\dd B^{\scriptscriptstyle H}(s)-\int_0^t[\sigma(\bar X_{[s/\Delta_1]})-\sigma(\bar X(s))]\,\dd B^{\scriptscriptstyle H}(s).
\label{eq:A3identity}
\end{align}
We only estimate the increment of  the first integral; the proof for the increment of the second integral is the same. Take $[u,v]\subset[k\Delta_1,(k+1)\Delta_1]$ for $k\in\mathbb{N}$, write $h=v-u$, and fix any $1/2<\gamma<H$. The Young--Lo\`eve inequality gives
\begin{align}
\left|\int_u^v[\sigma(X_{[s/\Delta_1]})-\sigma(X(s))]\,\dd B^{\scriptscriptstyle H}(s)\right|&\le |\sigma(X_{[u/\Delta_1]})-\sigma(X(u))|\,|B^{\scriptscriptstyle H}(v)-B^{\scriptscriptstyle H}(u)|\nonumber\\
&\quad+C_\gamma[\sigma(X)]_{\gamma;[u,v]}[B^{\scriptscriptstyle H}]_{\gamma;[u,v]}h^{2\gamma},
\label{eq:localyoung}
\end{align}
where $[h]_{\gamma;I}:=\sup\limits_{s<t\in I}\frac{|h_t-h_s|}{|t-s|^{\gamma}}.
$
By \eqref{eq:localincrement} and H\"older's inequality, we get
\begin{align}
\E&\left(|\sigma(X_{[u/\Delta_1]})-\sigma(X(u))|^q\,|B^{\scriptscriptstyle(v)H}-B^{\scriptscriptstyle H}(u)|^q\right)\nonumber\\&\leq \left(\E|\sigma(X_{[u/\Delta_1]})-\sigma(X(u))|^{2q}\right)^{1/2}\left(\E|B^{\scriptscriptstyle H}(v)-B^{\scriptscriptstyle H}(u)|^{2q}\right)^{1/2}\nonumber\\
&\leq  C_q\Delta_1^{qH}h^{qH}.\label{eq:younginitial}
\end{align}

Note that the definition of $X(t)$ yields
\[
[X]_{\gamma;[u,v]}
\le |\hat{b}_{\Delta_2,M}(X_{[u/\Delta_1]})|h^{1-\gamma}
+\norm{\sigma}_{\infty;[0,T]}[B^{\scriptscriptstyle H}]_{\gamma;[u,v]},
\]
which combines with the Lipschitz continuity of $\sigma$, we have
\begin{align}
\E\left|[\sigma(X)]_{\gamma;[u,v]}[B^{\scriptscriptstyle H}]_{\gamma;[u,v]}h^{2\gamma}\right|^q\notag&\le C_q\left(h^{(1-\gamma)q}h^{(H-\gamma)q}h^{2\gamma q}
+h^{2(H-\gamma)q}h^{2\gamma q}\right)\nonumber\\
&=C_q\left(h^{(H+1)q}+h^{2H q}\right).
\label{eq:localremainder}
\end{align}
Since $h\le\Delta_1\le1$, combining \eqref{eq:localyoung}--\eqref{eq:localremainder} gives 
\begin{equation}
\E\left|\int_u^v[\sigma(X_{[r/\Delta_1]})-\sigma(X(r))]\,\dd B^{\scriptscriptstyle H}(r)\right|^q
\le C_q\Delta_1^{qH}h^{qH}.
\label{eq:partialcell}
\end{equation}
If $u=s(\Delta_1)$, the first term in \eqref{eq:localyoung} vanishes, giving the following sharper estimate:
\begin{equation}
\E\left|\int_{s(\Delta_1)}^v[\sigma(X_{[s/\Delta_1]})-\sigma(X(r))]\,\dd B^{\scriptscriptstyle H}(r)\right|^q
\le C_q(v-s(\Delta_1))^{2Hq}.
\label{eq:fullcell}
\end{equation}

Let $h=t-s$ for $0\leq s<t\leq T$.
\begin{enumerate}[label=(\alph*)]
\item If $h\le\Delta_1$, then $[s,t]$ meets at most two cells. By \eqref{eq:partialcell} and $h_1^H+h_2^H\le2^{1-H}(h_1+h_2)^H$, the $L^q$ norm of the integral increment is at most $C_q\Delta_1^Hh^H$.
\item If $h\ge\Delta_1$, split $[s,t]$ into complete interior cells and at most two partial end cells. Use \eqref{eq:fullcell} on complete cells and \eqref{eq:partialcell} on the end cells. The number of pieces is at most $h/\Delta_1+2$, so Minkowski's inequality gives the upper bound
\[
C_q(h/\Delta_1+2)\Delta_1^{2H}
\le C_q\Delta_1^{2H-1}h.
\]
\end{enumerate}
Since $\Delta_1^H\le\Delta_1^{2H-1}$ and $h\le T^{1-H}h^H$, the two cases combine into
\[
\E\left|\int_s^t[\sigma(X_{[s/\Delta_1]})-\sigma(X(r))]\,\dd B^{\scriptscriptstyle H}(r)\right|^q
\le C_{q,T}\Delta_1^{(2H-1)q}|t-s|^{qH}.
\]
The same estimate holds for $\bar X$. Hence \eqref{eq:A3identity} gives
\begin{equation*}
\E|\bar A_3(t)-\bar A_3(s)|^q
\le C_{q,T}\Delta_1^{(2H-1)q}|t-s|^{qH}.
\end{equation*}
Apply Lemma \ref{liftlemma}, we obtain 
\begin{equation*}
\E\|\bar{A}_3\|_{\rho,T}^q
\le C_q\Delta_1^{q(2H-1)},\qquad\rho<H.
\end{equation*}


For any $0\leq s<t\leq T$, we have
\begin{align*}
\left|\int_s^t\bar \Psi_u\,\dd \bar A_3(u)\right|
&\le\|\bar \Psi\|_\infty[\bar{A}_3]_{\rho;[0,T]}(t-s)^\rho
+C_\rho[\bar \Psi]_{\rho;[0,T]}[\bar{A}_3]_{\rho;[0,T]}(t-s)^{2\rho}.
\end{align*}
Consequently,
\begin{equation*}
\left\|\int_0^\cdot\bar{\Psi}_s\,\dd\bar A_3(s)\right\|_{\rho,T}
\le C_{\rho,T}\|\bar \Psi\|_{\rho,T}\|\bar{A}_3\|_{\rho,T}.
\end{equation*}
Thus we obtain
\begin{align*}
\E\left\|\int_0^\cdot\bar{\Psi}_s\,\dd \bar A_3(s)\right\|^q_{\rho,T}
\le C\left(\E\|\bar\Psi\|_{\rho,T}^{2q}\right)^{1/2}\left(\E\|\bar{A}_3\|_{\rho,T}^{2q}\right)^{1/2}\le C_{q,T,\rho,x_0,y_0}\Delta_1^{q(2H-1)}.
\end{align*}
This proves the required estimate \eqref{barA3}.
The proof is complete.
\end{proof}

We now establish the strong convergence of the continuous Euler
approximation $\bar X$ \eqref{eq:auxiliary-euler-continuous} to the solution $\bar x$ of the averaged equation \eqref{eq:averaged-equation}. 

\begin{theorem}\label{numericalth00}
Suppose Assumption \ref{assp1} and Assumption \ref{assp2} hold. Then for any $x_0\in\R^{n_1}$,$T>0$, $q\geq 1$ and $\rho\in (1/2, H)$, it holds that
\begin{equation}
\E \|\bar X-\bar{x}\|_{\rho,T}^{q}\leq C_{q,T,\rho,x_0}\Delta^{(2H-1)q}_1.\label{CEMFBM}
\end{equation}
\end{theorem}
\begin{proof}
For any $t\geq 0$, denote 
\begin{equation*}
\hat Z(t):=\bar X(t)-\bar x(t).\label{eq:Z}
\end{equation*}
It is easy to see
\begin{align*}
\hat Z(t)&=\hat A(t)+
\int_0^t[\bar{b}(\bar X(s))-\bar b(\bar x(s))]\,\dd s+\int_0^t[\sigma(\bar X(s))-\sigma(\bar x(s))]\,\dd B^{\scriptscriptstyle H}(s),
\end{align*}
where
\begin{align*}
\hat A(t)&:=\hat A_1(t)+\hat A_2(t)\\
&:=\int_0^t[\bar b(\bar X_{[s/\Delta_1]})-\bar b(\bar X(s))]\,\dd s+\int_0^t[\sigma(\bar X_{[s/\Delta_1]})-\sigma(\bar X(s))]\,\dd B^{\scriptscriptstyle H}(s).
\end{align*}

Then we also define
\begin{equation*}
\hat U_s^1=\int_0^1\nabla\bar b(\bar x(s)+\theta\hat Z(s))\,\dd \theta,\quad \hat U_s^2:=\int_0^1
\nabla\sigma\bigl(\bar x(s)+\theta\hat Z(s)\bigr)\,\dd \theta,
\end{equation*}

Consequently,
\begin{equation*}
\hat Z(t)=\hat A(t)+\int_0^t\hat U_s^1\hat Z(s)\,\dd s+\int_0^t\hat U_s^2\hat Z(s)\,\dd B^{\scriptscriptstyle H}(s).
\end{equation*}
Define the fundamental solutions as in the original argument:
\begin{align*}
\hat \Phi_t&=I_{n_1\times n_1}+\int_0^t\hat U_s^1\hat \Phi_s\,\dd s
          +\int_0^t\hat U_s^2\hat \Phi_s\,\dd B^{\scriptscriptstyle H}(s),\\
\hat{\Psi}_t&=I_{n_1\times n_1}-\int_0^t\hat \Psi_s\hat U_s^1\,\dd s
          -\int_0^t\hat \Psi_s\hat U_s^2\,\dd B^{\scriptscriptstyle H}(s).
\end{align*}
By a similar  argument as used in the proof of Lemma \ref{lem:A3}, we have for any $1/2<\rho<H$ and $q\ge1$,
$$\mathbb{E}\left[\|\hat\Phi\|^{q}_{\rho,T}+\|\hat\Psi\|^{q}_{\rho,T}\right]\leq C_{q,T,\rho}.$$
Moreover, by a similar argument as in the proof of \eqref{F6.26}, we have
\begin{align*}
\E\left\|\int_0^{\cdot}\hat\Psi_s \dd \hat A(s)\right\|^q_{\rho,T}\leq C_{q,T,x_0}\Delta_1^{(2H-1)q}.
\end{align*}
Then we get 
\begin{equation*}
\begin{split}
\mathbb E\left[\|\hat Z\|_{\rho,T}^{q}\right]
\le C\,\mathbb E\Bigg[\|\hat\Phi\|_{\rho,T}^{q}
\left\|\int_0^{\cdot}\hat\Psi_s \dd \hat A_s\right\|^q_{\rho,T}\Bigg]\leq C_{q,T,\rho,x_0}\Delta_1^{(2H-1)q}.
\end{split}
\end{equation*}
The proof is complete.

\end{proof}
\begin{remark}
From \eqref{CEMFBM}, we get the strong convergence rate 
$2H-1$ in the $\rho$-H\"{o}lder norm, this rate is optimal in general for the classical Euler scheme, see e.g. \cite[Theorem 10.1]{HuLiuNualart2016}.
\end{remark}

As a consequence of Theorems \ref{numericalth0} and \ref{numericalth00}, it is easy to see Theorem \ref{numericalth} holds.

\section{Numerical experiments}
\label{part7}

 In this section, we perform two numerical experiments to verify the theoretical analysis above.  

\begin{example}\label{subsec:example-explicit}
Let us return to the slow–fast stochastic system \eqref{eq:prototype} driven by additive fractional noise:
\begin{equation*}
\begin{cases}
 \dd x^\varepsilon(t)=y^\varepsilon(t)\,\dd t+\dd B^{\scriptscriptstyle H}(t),
 &x^\varepsilon(0)=x_0,\\[1mm]
 \dd y^\varepsilon(t)=-\dfrac{\lambda}{\varepsilon}
 y^\varepsilon(t)\,\dd t+
 \dfrac{\nu}{\sqrt{\varepsilon}}\,\dd W(t),
 &y^\varepsilon(0)=y_0,
\end{cases}
\end{equation*}
\end{example}

Set
$$
 H=0.75,\qquad T=1,\qquad x_0=0.20,\qquad y_0=2,
 \qquad \lambda=1,\qquad \nu=2.$$
Recall \eqref{eq:X-explicit}, it follows
\begin{align*}
 x^\varepsilon(t)
 =x_0+B^{\scriptscriptstyle H}(t)
 +\frac{\varepsilon}{\lambda}
 \bigl(1-e^{-\lambda t/\varepsilon}\bigr)y_0 +\frac{\nu\sqrt{\varepsilon}}{\lambda}
 \int_0^t\bigl(1-e^{-\lambda(t-s)/\varepsilon}\bigr)\dd W(s).
\end{align*}
The corresponding frozen equation is the Ornstein--Uhlenbeck
equation
\begin{equation*}
 \dd Y(s)=-\lambda Y(s)\dd s+\nu\dd W(s).
\end{equation*}
Therefore, 
$\hat b_{\Delta_{2},M}:=\frac{1}{M}\sum\limits_{m=0}^{M-1} Y^{y_0}_m,$ where for any $m\in\mathbb{N}$,
    \begin{equation*}
Y_{m+1}^{y_0}=Y_m^{y_0}-\lambda Y_m^{y_0} \Delta_2+\nu \left[W((m+1)\Delta_2)-W(m\Delta_2)\right],\quad Y^{y_0}_0=y_0.
    \end{equation*}
We construct the following numerical schemes:
\begin{equation*}
 X_{n+1}=X_n+\Delta_1\hat b_{\Delta_{2},M}+B^{\scriptscriptstyle H}((n+1)\Delta_1)-B^{\scriptscriptstyle H}(n\Delta_1),
 \qquad X_0=x_0.
\end{equation*}


\begin{figure}[htbp]
 \centering
\makebox[\textwidth][c]{%
    \includegraphics[width=1.15\textwidth]{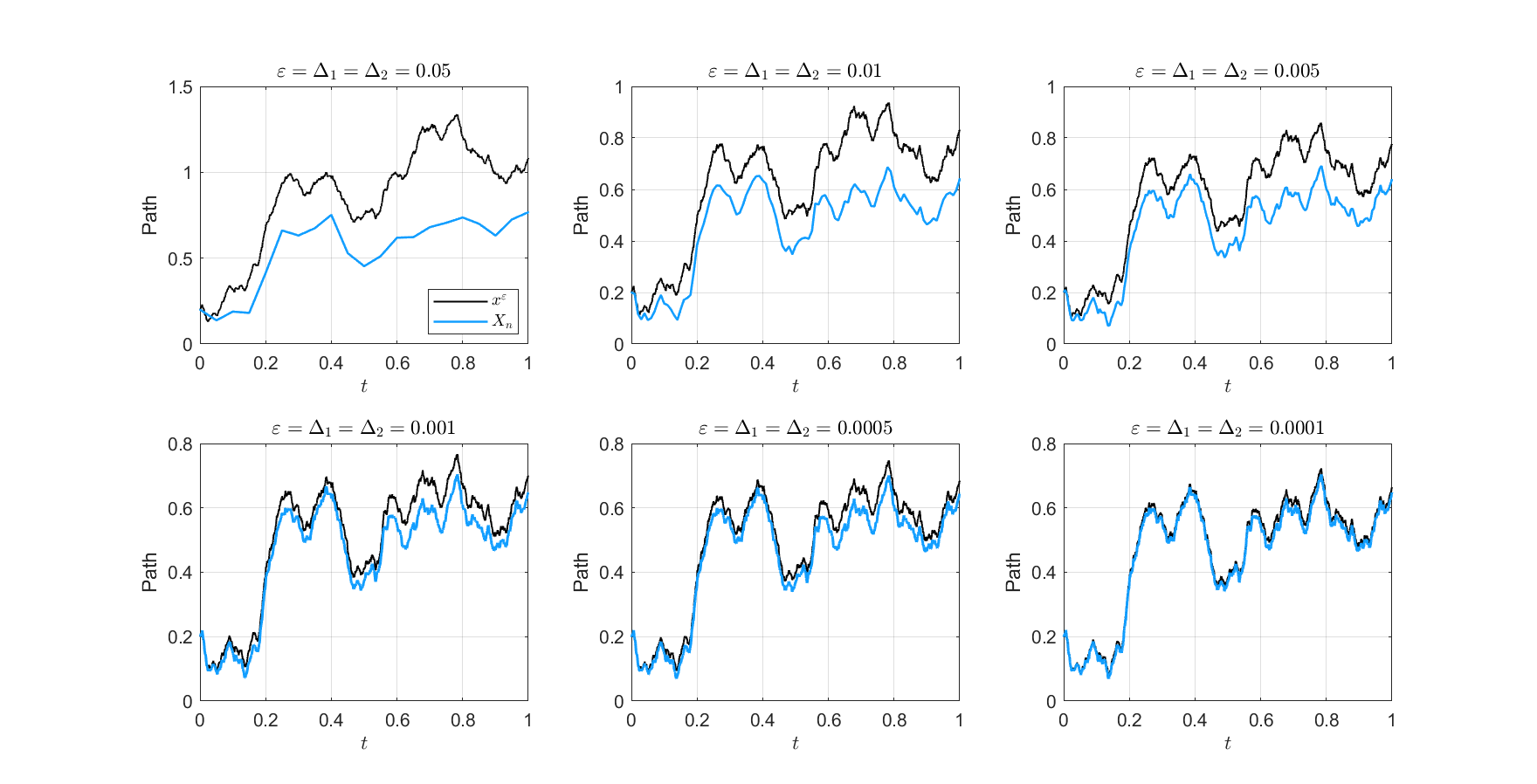}
  }
  \caption{Trajectories: the exact solution path $ x^{\varepsilon}$ and the numerical solution paths $X$ corresponding to
 $\varepsilon=\Delta_1=\Delta_2=0.05, 0.01, 0.005, 0.001,0.0005,0.0001$ and
 $M=[\Delta^{-2}] $.}
  \label{fig:ex1-trajectory}
\end{figure}

Figure~\ref{fig:ex1-trajectory} shows the exact solution path and the numerical solution path approximations at the macro grid points. All six levels use the same path of $B^{\scriptscriptstyle H}$. As parameter decreases, the numerical solution path is closer to the exact solution path.

\begin{figure}[htbp]
  \centering
  \includegraphics[width=3.8in]{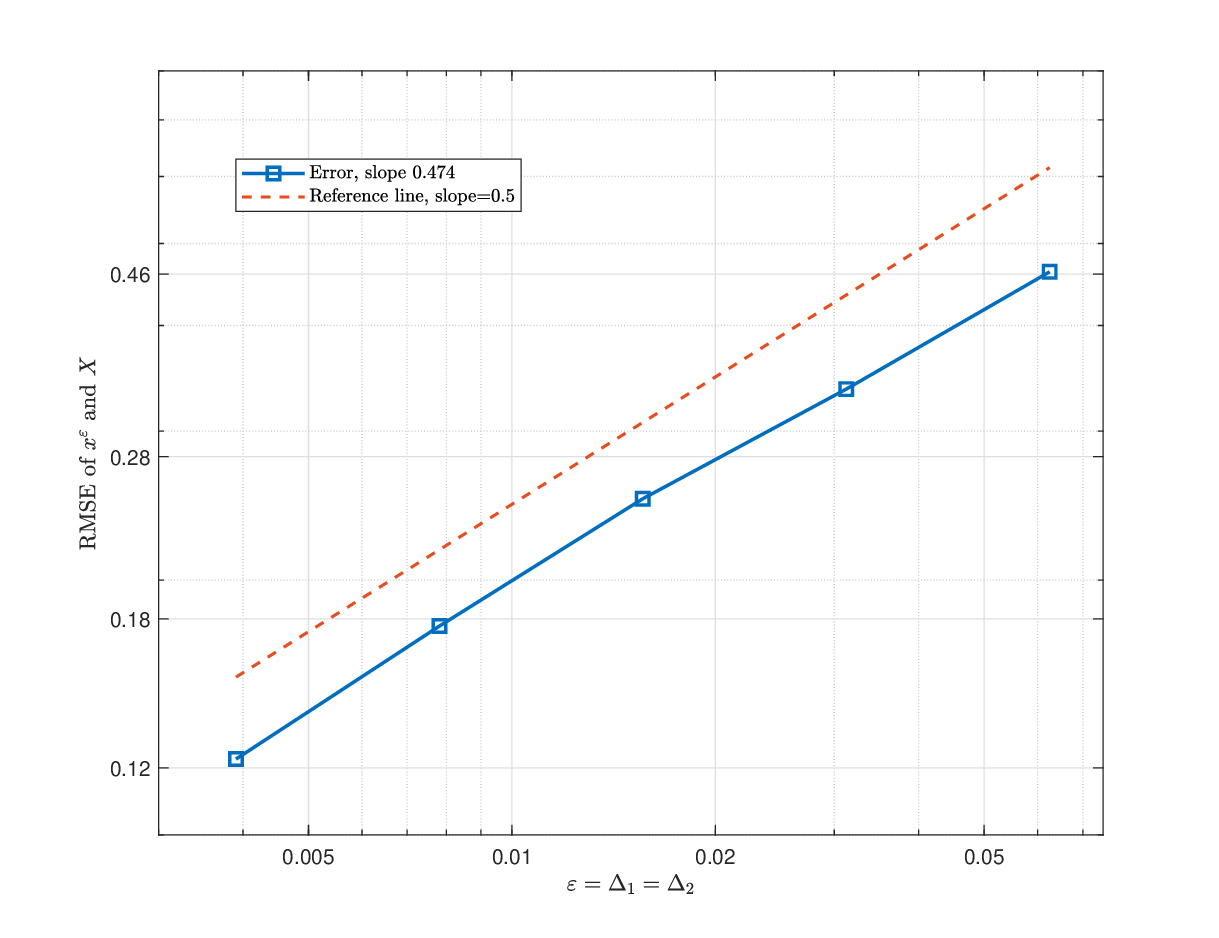}
  \caption{log--log plot of the strong error.}
  \label{fig:ex1-averaging}
 \end{figure}


In Figure~\ref{fig:ex1-averaging}, we use  500 sample paths (i.e., conducting the simulation $500$ times) to evaluate the mean square error at $T=1$. The root mean square error (RMSE), denoted by $$\sqrt{\mathbb{E}[|x^{\varepsilon}(t)-X(t)|^2]}\approx\sqrt{\frac{1}{500}\sum\limits^{500}_{j=1}|x^{\varepsilon,j}(t)-X^{j}(t)|^2},$$ is calculated by approximating the expectation via Monte Carlo simulations, utilizing all  particles for all  sample paths. 
Figure~\ref{fig:ex1-averaging} quantifies this observation by the RMSE.  For
$\varepsilon=\Delta_1=\Delta_2=2^{-4},\ldots,2^{-8}$, the log--log slope of error is $0.474$.  The dashed line has slope $0.5$, corresponding to the rate
$\min\left\{2H-1,\frac12\right\}$ given by  Theorem \ref{numericalth1}.  The fitted slope of $0.474$ is close to the theoretical reference slope of $0.5$ from Theorem \ref{numericalth1} over the range of step sizes tested.

Example~\ref{subsec:example-explicit} demonstrates the effectiveness of the HMM  by comparing its numerical approximations with the explicit solution. It also shows that the direct EM scheme becomes unreliable as $\varepsilon$ decreases, while the HMM method avoids this difficulty by estimating the averaged coefficients through microscopic simulations. Since explicit solutions are unavailable for most slow--fast systems, we next consider a more general slow--fast system with multiplicative fractional noise.

\begin{example}\label{subsec:example-climate}
Motivated by the classical Wilson--Cowan model describing the interactions between excitatory and inhibitory neural populations \cite{WilsonCowan1972} and the slow--fast dynamics of neural mass models \cite{taher2022bursting}, we consider the following slow--fast system driven by multiplicative fBm:
\begin{align*}
\begin{cases}
 \mathrm dx^\varepsilon(t)
 ={}&\left[-a\tanh(x^\varepsilon(t))
 +\varrho_{1}y_1^\varepsilon(t)-\varrho_{2}y_2^\varepsilon(t)\right]\mathrm dt
+\left[\sigma_{0}+\sigma_{1}\tanh(x^\varepsilon(t))\right]\mathrm dB^{\scriptscriptstyle H}(t),\\
 \mathrm dy_1^\varepsilon(t)
 ={}&\frac1\varepsilon\left[-\kappa_{1}y_1^\varepsilon(t)
 -c_{11}\tanh(y_2^\varepsilon(t))
 +c_{12}\tanh(x^\varepsilon(t))\right]\mathrm dt
 +\frac{\nu_{1}}{\sqrt\varepsilon}\,\mathrm dW_1(t),\\
 \mathrm dy_2^\varepsilon(t)
 ={}&\frac1\varepsilon\left[-\kappa_{2}y_2^\varepsilon(t)
 +c_{21}\tanh(y_1^\varepsilon(t))
 +c_{22}\tanh(x^\varepsilon(t))\right]\mathrm dt
 +\frac{\nu_{2}}{\sqrt\varepsilon}\,\mathrm dW_2(t),
 \end{cases}
\end{align*}
where $H\in(1/2,1)$, $(x_{0},y_{1,0},y_{2,0})$ is a set of initial values.
\end{example}

In this model, the fast variables $y_1^\varepsilon$ and $y_2^\varepsilon$ represent variations in excitatory and inhibitory neural population activities, respectively, while the slow variable $x^\varepsilon$ describes a slowly varying modulatory state influenced by these activities. The hyperbolic tangent function is used to model bounded interactions between neural populations. Brownian motion models fast random fluctuations, while fBm with $H>1/2$ is introduced to account for temporal correlations in the slow dynamics. The parameter $\varepsilon$ controls the separation between the fast and slow time scales.

The numerical parameters are
\[
\begin{gathered}
 H=0.75,\quad T=1,\quad x_0=0.15,\quad (y_{1,0},y_{2,0})=(0,0),\\
 a=0.80,\quad \varrho_{1}=1.2,\quad \varrho_{2}=0.8,\quad \sigma_0=1,\quad \sigma_1=0.8,\\
 \kappa_{1}=3.2,\quad c_{11}=0.7,\quad c_{12}=0.8,\quad \nu_{1}=1,\\
 \kappa_{2}=2.9,\quad c_{21}=0.6,\quad c_{22}=0.55,\quad \nu_{2}=0.85.
\end{gathered}
\]
The corresponding averaged equation is
\begin{equation*}
 \mathrm d\bar x(t)=\bar b(\bar x(t))\,\mathrm dt+\left[1+0.8\tanh(\bar x(t))\right]\mathrm dB^{\scriptscriptstyle H}(t),\quad \bar{x}_0=x_0,
\end{equation*}
where the averaged drift $\bar b(x)$ is defined implicitly by
\begin{equation*}
 \bar b(x)=-0.8\tanh x
 +1.2\int_{\mathbb R^2}y_1\,\mu^x(\mathrm dy)
 -0.8\int_{\mathbb R^2}y_2\,\mu^x(\mathrm dy).
\end{equation*}
Since the explicit solution $x^{\varepsilon}$ and $\bar{x}$ are unavailable, to further verify the theoretical result, we thus evaluate the error between the numerical solution $X$ and a reference solution $\bar{x}^{\rm ref}$,  which corresponds to $X$ by taking $\Delta_{1,\mathrm{ref}}=2^{-12}$, $\Delta_{2,\mathrm{ref}}=2^{-8}$ and $M_{\mathrm{ref}}=2^{16}$. More precisely, 
\begin{equation*}
 \bar x_{k+1}^{\rm ref}=\bar x_k^{\rm ref}+\bar b_{\rm ref}(\bar x_k^{\rm ref})\Delta_{1,\rm ref}
 +\left[1+0.8\tanh(\bar x_k^{\rm ref})\right]\Delta B_k^{\scriptscriptstyle H}.
\end{equation*}
where
\begin{equation*}
 \bar b_{\rm ref}(\bar x_k^{\rm ref})=\frac1{M_{\rm ref}}\sum_{m=0}^{M_{\rm ref}-1}b(\bar x_k^{\rm ref},Y_{m+1}^{\bar x_k^{\rm ref}}),
\end{equation*}
and
\begin{equation*}
\begin{aligned}
Y_{1,m+1}^{\bar x_k^{\rm ref}}
&=Y_{1,m}^{\bar x_k^{\rm ref}}+\left[-3.2Y_{1,m}^{\bar x_k^{\rm ref}}-0.7\tanh\left(Y_{2,m}^{\bar x_k^{\rm ref}}\right)+0.8\tanh(\bar x_k^{\rm ref})\right]\Delta_{2,\rm ref}+\Delta W^1_{m},
\\Y_{2,m+1}^{\bar x_k^{\rm ref}}
&=Y_{2,m}^{\bar x_k^{\rm ref}}+\left[-2.9Y_{2,m}^{\bar x_k^{\rm ref}}+0.6\tanh\left(Y_{1,m}^{\bar x_k^{\rm ref}}\right)+0.55\tanh(\bar x_k^{\rm ref})\right]\Delta_{2,\rm ref}+0.85\Delta W^2_{m}.
\end{aligned}
\end{equation*}

\begin{figure}[htbp]
 \centering
  \makebox[\textwidth][c]{%
    \includegraphics[width=1.15\textwidth]{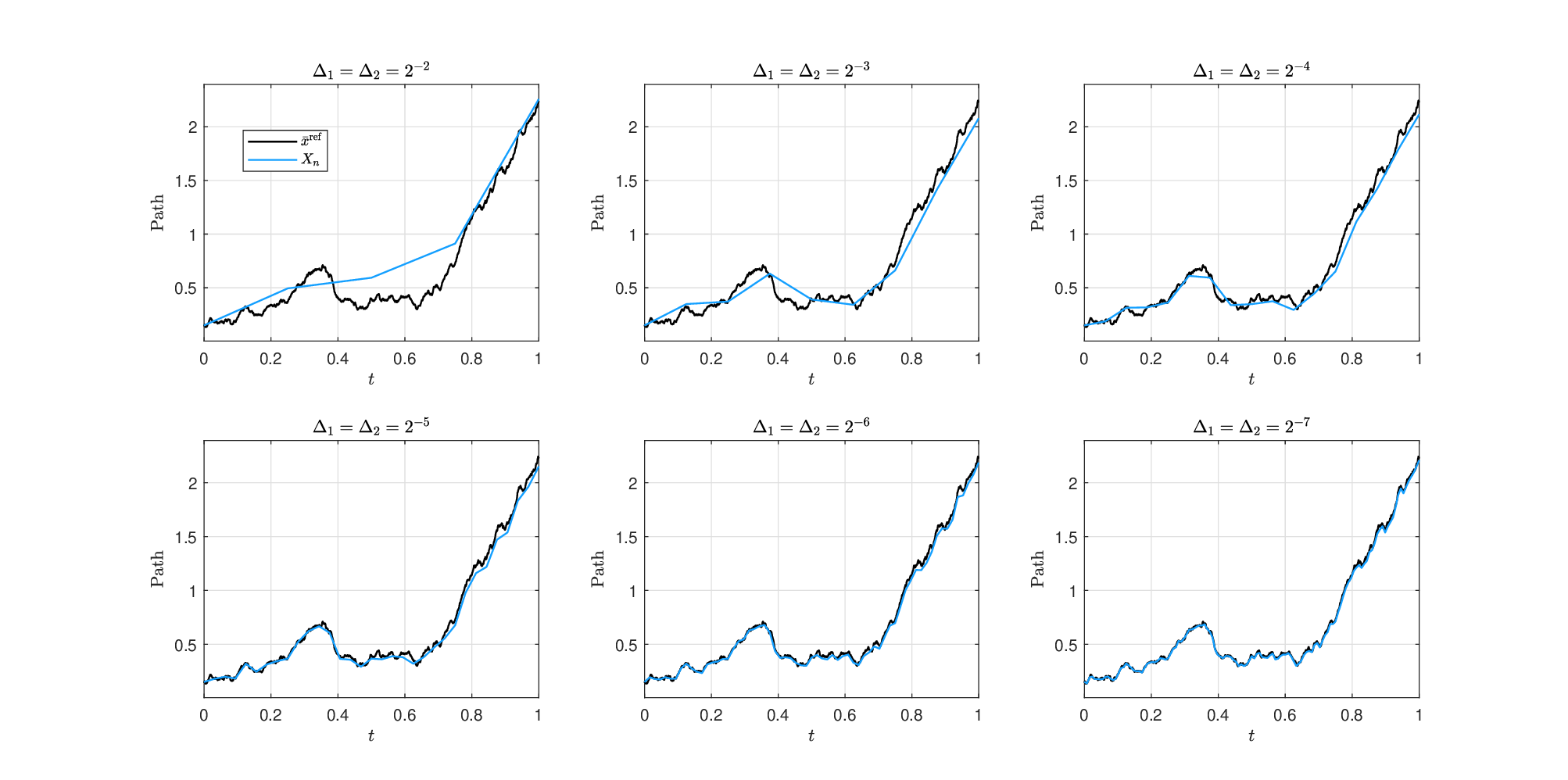}
 }
  \caption{Trajectories: averaged reference
 $\bar x^{\rm ref}(t)$ and HMM paths $X(t)$ for
  $\Delta=2^{-2}, 2^{-3}, 2^{-4}, 2^{-5}, 2^{-6}, 2^{-7}$ and $M=[\Delta^{-2}]$.}
 \label{fig:ex2-trajectory}
\end{figure}

Figure~\ref{fig:ex2-trajectory} compares the numerical reference path
$\bar x_{\mathrm{ref}}(t)$ with the HMM paths $X(t)$ for six
step sizes $\Delta_1=\Delta_2=\Delta\in\{2^{-2}, 2^{-3}, 2^{-4}, 2^{-5}, 2^{-6}, 2^{-7}\}$,
with $M=[\Delta^{-2}]$.  For $\Delta=2^{-2}$, the
HMM path differs visibly from the reference. As $\Delta$
decreases, the HMM paths follow the reference more closely.
At $\Delta=2^{-6}$ and $\Delta=2^{-7}$, the curves nearly overlap.

\begin{figure}[htbp]
  \centering
  \includegraphics[width=3.8in]{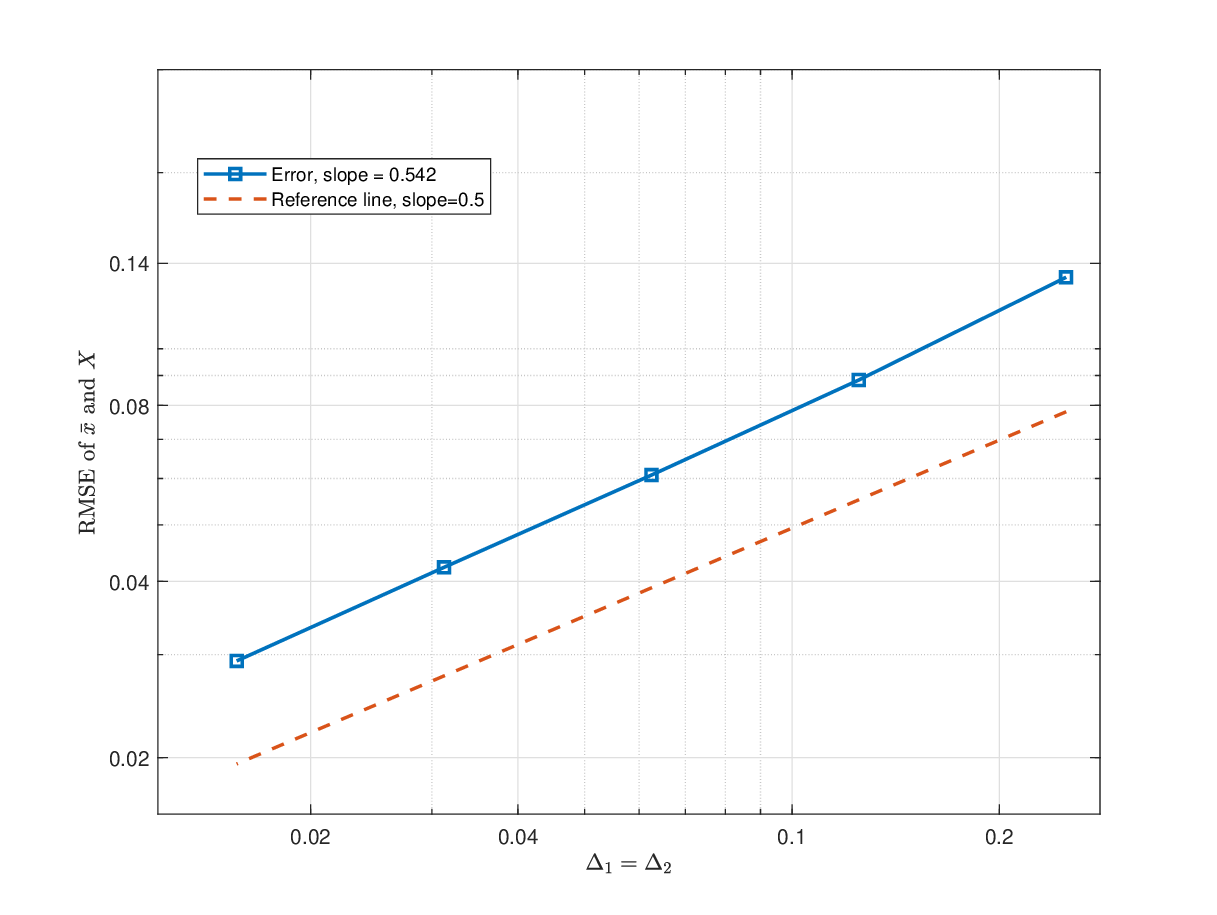}
  \caption{log--log plot of the strong error.}
  \label{fig:ex2-averaging}
 \end{figure}

To display the strong error, we use 500 sample paths and evaluate the terminal RMSE at $T=1$. We set $\Delta=\Delta_1=\Delta_2\in\{2^{-2},2^{-3},2^{-4},2^{-5},2^{-6}\}$ and $M=[\Delta^{-2}]$. 
Thus the rate is $\Delta^{2H-1}=\Delta^{0.5}$ by the Theorem \ref{numericalth}. Figure ~\ref{fig:ex2-averaging} shows that the slope of the log--log error curve is approximately $0.542$, which is close to the theoretical reference slope $0.5$.

\section*{Acknowledgements}
 The research of Jie He is supported by the General Project of Basic Science (Natural Science) Research of Higher Education Institutions in Jiangsu Province (No. 25KJD110001). The research of Wei Mao is supported by the Key Projects of Basic Scientific Research in Institutions of Higher Education in Jiangsu Province (No. 25KJA110001). The research of Xiaobin Sun is supported by the NSF of China (Nos. 12271219 and 12671173). The research of Yingchao Xie is supported by the NSF of China  (No 12471139) and the Priority Academic Program Development of Jiangsu Higher Education Institutions.

\section*{Declaration of Generative AI Use}

The authors began writing this paper in December 2025 and completed the first manuscript in September 2026. All main mathematical arguments were developed by the authors. During revision, GPT-6.2 Astra and Kimi 3.1 Pro were used for proofreading, correcting typos, and assisting in generating MATLAB code for numerical simulations. The authors take full responsibility for all content of this paper.

\bibliographystyle{plain}
\bibliography{cite}

\end{document}